\documentclass[poms]{informs3}

\renewcommand{\theARTICLETOP}{}
\RRHSecondLine{}
\LRHSecondLine{}

\usepackage{amsmath,amssymb}

\usepackage{booktabs,array,tabularx}
\usepackage{threeparttable}
\usepackage{siunitx}

\usepackage{float}
\usepackage{placeins}
\usepackage{enumitem}

\usepackage{graphicx}
\usepackage{xcolor}
\usepackage{tikz}
\usetikzlibrary{arrows.meta,calc,positioning}
\usepackage{pgfplots,pgfplotstable}
\pgfplotsset{compat=1.18}
\usepgfplotslibrary{groupplots}

\usepackage{algorithm}
\usepackage{algpseudocode}

\usepackage{natbib}
\bibpunct[, ]{(}{)}{,}{a}{}{,}%
\def\bibfont{\small}%
\def\TheoremsNumberedThrough{%

\newtheorem{example}{Example}
\newtheorem{finding}{Observation}}
\TheoremsNumberedThrough
\ECRepeatTheorems
\EquationsNumberedThrough

\usepackage[colorlinks=true, citecolor=blue, linkcolor=red, bookmarks=true, hypertexnames=true]{hyperref}
\begin{document}

\TITLE{The Value of Inspecting Fashion Returns: Scarce Capacity, Seasonality, and Imperfect Forecasts}

\RUNTITLE{The Value of Inspecting Fashion Returns}
\RUNAUTHOR{Naderivarandi et al.}

\ARTICLEAUTHORS{%
\AUTHOR{Khosroparviz Naderivarandi}
\AFF{Warwick Business School, University of Warwick, Coventry, United Kingdom\\  Khosroparviz.Naderivarandi@warwick.ac.uk}

\AUTHOR{Amin Ahmadi Digehsara}
\AFF{Faculty of Management, University of British Columbia, Kelowna, Canada\\ amin.ahmadidigehsara@ubc.ca}

\AUTHOR{Milad Elyasi}
\AFF{Department of Industrial Engineering, \"{O}zye\u{g}in University, Istanbul, Turkey\\ milad.elyasi@ozyegin.edu.tr}

\AUTHOR{Siamak Naderi}
\AFF{Warwick Business School, University of Warwick, Coventry, United Kingdom\\ Siamak.naderi@wbs.ac.uk}
}

\ABSTRACT{Fashion retailers receive large volumes of returns whose condition is uncertain on arrival and whose resale value erodes over the season. Inspection reveals condition but is costly and capacity-limited, and inspected and uninspected garments compete for the same recovery slots. We study which returns to inspect and how to allocate the whole batch across full-price resale, discounted resale, donation, recycling, and disposal. Each period the retailer selects an inspection set from record-based forecasts, observes only those grades, and allocates all garments under channel capacities. Allocation solves exactly as a minimum-cost flow, and inspection sets by sample average approximation with local search. When capacity binds, which garments are inspected matters more than how many: inspecting one frees or claims a slot for another, so ranking garments by stand-alone information value captures little of the attainable gain and can be worse than not inspecting at all. Late in the season, eroding resale values leave condition information worth less than its cost and inspection ceases. It also only partly substitutes for forecasts that ignore informative condition signals. Without inspection, unusable garments are routed to donation and counted as reuse, so reuse rates now subject to disclosure understate what an inspecting retailer recovers.}%


\maketitle
\section{Introduction}\label{sec:introduction}
Product returns are a large and growing part of fashion retail. A McKinsey survey of North American apparel retailers reported return rates of 25\% for e-commerce purchases and 20\% overall in its pre-pandemic sample \citep{mckinsey2021}, and at Zalando approximately 50\% of ordered items are returned across its markets \citep{zalando2026returns}. Many apparel returns arise from fit or style preferences rather than reported product faults \citep{mckinsey2021}. However, the reported reason does not establish a garment's physical condition or its suitability for a particular recovery channel. Inspecting every return uses scarce assessment capacity, whereas relying solely on return records leaves some condition differences unresolved. At large return volumes, these differences matter both for economic recovery and for where garments ultimately end up. McKinsey estimates that roughly 10\% of retail returns end in landfill, partly because disposing of damaged goods is cheaper and easier than finding another channel \citep{mckinsey2021}, and the European Commission has banned the destruction of unsold apparel and footwear by large companies from July 2026 and requires them to disclose the volumes they discard as waste \citep{ec2026espr}. Where a returned garment is sent is therefore becoming a reported outcome rather than only an internal cost.

Two features make this disposition decision difficult. First, the value of a return depends on both its condition and its remaining selling life. A garment returned early in the season may still sell at full price, whereas an otherwise identical garment returned near clearance may only support a discounted sale; in the McKinsey study, in-store processing could save up to 18 days relative to slower return paths and thereby increase the opportunity for full-price resale \citep{mckinsey2021}. This reinforces the established importance of time in commercial-return recovery \citep{blackburn2004,guide2006}. The alternatives to resale, namely donation, recycling, and disposal, differ in value and acceptance requirements \citep{farahani2022} and form a descending hierarchy in the circular-economy sense: resale keeps a garment in use in its original form, donation transfers it to another user, recycling recovers only the material, and disposal recovers nothing \citep{emf2017}. Second, condition is uncertain when a return arrives. Product and transaction records, return dates, and customer-reported reasons provide signals about condition but not verified grades, and physical inspection reveals the grade only at a cost and within limited processing capacity \citep{marriott2025}. The retailer must therefore decide which garments are worth inspecting, and then where to send all of them.

These two decisions are linked through shared recovery capacity, and this link is the focus of the paper. An inspection that reveals a garment to be in good condition is valuable only if the retailer can act on it, that is, only if a resale slot is available for that garment. When several garments compete for the same slots, evaluating their inspections separately counts each slot more than once. Conversely, inspecting a garment that is already likely to be resold can pay off, because a poor result frees its slot for another garment that is never inspected. The value of inspecting one garment therefore depends on the rest of the batch, even when garment conditions are statistically independent. This value also changes over the season: as resale values erode, an inspection may stop paying for itself even though the garment's condition forecast has not changed.

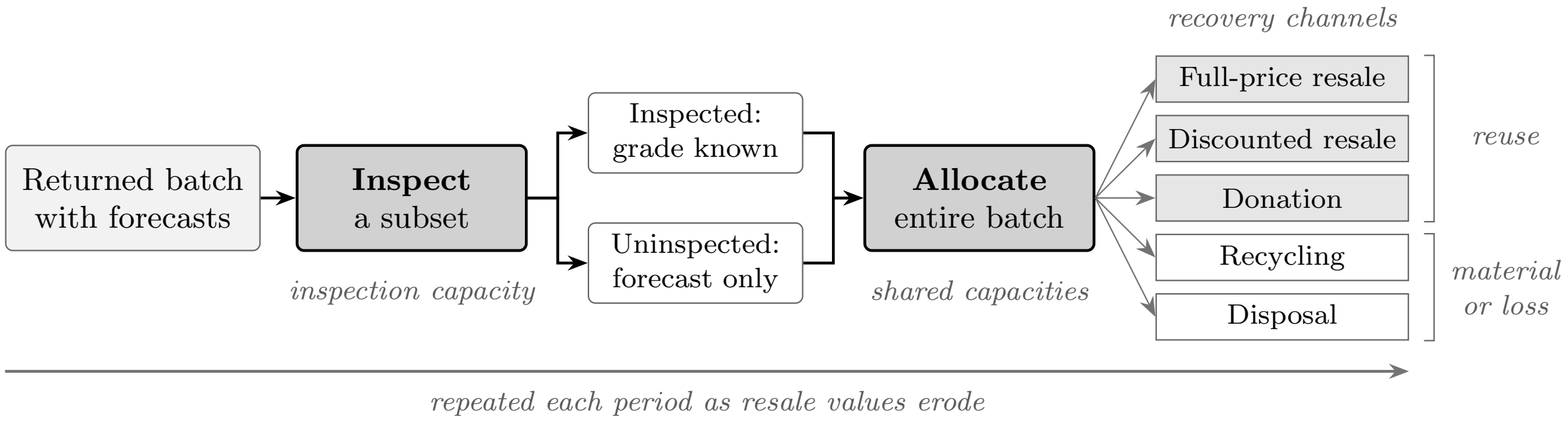
\begin{figure}
\centering
\begin{tikzpicture}[
  font=\footnotesize, >={Stealth[length=2mm]}, node distance=3.5mm,
  every node/.append style={execute at begin node={\hyphenpenalty=10000\setlength{\baselineskip}{1.15em}}},
  box/.style={draw=black!60, fill=black!5, rounded corners=2pt, align=center,
              text width=2.4cm, minimum height=1.05cm, inner sep=2pt},
  dec/.style={draw=black, thick, fill=black!18, rounded corners=2pt, align=center,
              text width=2.15cm, minimum height=1.05cm, inner sep=2pt},
  sub/.style={draw=black!60, fill=white, rounded corners=2pt, align=center,
              text width=2.0cm, minimum height=0.8cm, inner sep=2pt, font=\scriptsize},
  chn/.style={draw=black!60, fill=white, align=center, text width=2.45cm,
              minimum height=0.46cm, inner sep=1pt, font=\scriptsize},
  qch/.style={chn, fill=black!10},
  note/.style={font=\scriptsize\itshape, text=black!65, align=center}]
\node[box] (in) {Returned batch\\ with forecasts};
\node[dec, right=of in] (s1) {\textbf{Inspect}\\ a subset};
\node[sub, right=6mm of s1, yshift=6.5mm] (ins) {Inspected:\\ grade known};
\node[sub, right=6mm of s1, yshift=-6.5mm] (uni) {Uninspected:\\ forecast only};
\node[dec, anchor=west] (s2) at ([xshift=6mm]$(ins.east)!0.5!(uni.east)$) {\textbf{Allocate}\\ entire batch};
\draw[->, thick] (in) -- (s1);
\draw[->, thick] (s1.east) -- ++(3mm,0) |- (ins.west);
\draw[->, thick] (s1.east) -- ++(3mm,0) |- (uni.west);
\draw[->, thick] (ins.east) -- ++(3mm,0) |- (s2.west);
\draw[->, thick] (uni.east) -- ++(3mm,0) |- (s2.west);
\node[qch, right=6mm of s2, yshift=0mm] (d3) {Donation};
\node[qch, above=1.2mm of d3] (d2) {Discounted resale};
\node[qch, above=1.2mm of d2] (d1) {Full-price resale};
\node[chn, below=1.2mm of d3] (d4) {Recycling};
\node[chn, below=1.2mm of d4] (d5) {Disposal};
\foreach \i in {1,...,5} \draw[->, black!55] (s2.east) -- (d\i.west);
\draw[black!60] ([xshift=1.5mm]d1.north east) -- ++(1mm,0) |- ([xshift=1.5mm]d3.south east) node[pos=0.25, right, note, text width=1.15cm] {reuse};
\draw[black!60] ([xshift=1.5mm]d4.north east) -- ++(1mm,0) |- ([xshift=1.5mm]d5.south east) node[pos=0.25, right, note, text width=1.15cm] {material\\ or loss};
\node[note, above=1mm of d1] {recovery channels};
\node[note, below=1.5mm of s1] {inspection capacity};
\node[note, below=1.5mm of s2] {shared capacities};
\coordinate (L) at ([yshift=-12mm]in.south west);
\coordinate (R) at ([yshift=-12mm]in.south west -| d5.east);
\draw[->, black!55, line width=0.8pt] (L) -- (R)
  node[pos=0.5, below=0.5mm, note] {repeated each period as resale values erode};
\end{tikzpicture}
\caption{Inspection precedes joint disposition in each period. Only the grades of inspected garments are revealed; inspected and uninspected garments are then allocated together under the same channel capacities and eligibility requirements. Shaded channels are capacity-constrained.}
\label{fig:overview}
\end{figure}

We formulate a stochastic program for each arrival batch. The retailer first selects garments to inspect using their records, condition forecasts, current recovery values, and available capacities. It then observes only the selected grades and allocates the entire batch across full-price resale, discounted resale, donation, recycling, and disposal, subject to channel capacities and information-dependent eligibility requirements. Three policies clarify the role of coordination in this setting. \emph{No inspection} allocates the batch using record-based condition forecasts alone. The \emph{itemwise policy} ranks garments by their stand-alone value of condition information, computed as if capacity were unlimited, inspects the highest-ranked garments whose value exceeds the inspection cost, and then allocates the batch under the actual capacities. The \emph{joint policy} instead selects the inspection set by evaluating the constrained allocation of the whole batch under every possible inspection outcome, so its priorities reflect the opportunities available to all garments rather than a destination assumed for each garment individually. Figure~\ref{fig:overview} summarizes the information and decision sequence, and Example~\ref{ex:intro} illustrates how the policies differ.

\begin{example}[Coordinating inspection across the selling season]
\label{ex:intro}
\itshape
Three garments, A, B, and C, are independently good with probabilities 0.9, 0.6, and 0.5. One resale slot is available, and unconstrained recycling yields 2 per garment. At most two garments can be inspected at a cost of 2 each; uninspected resale is permitted. A good garment's net resale value declines from $\rho=50$ early in the season to 40 midway, 30 late, and 20 at clearance, while damaged resale yields $-10$. All other inputs remain fixed, and all scenarios precede resale expiry.

Without inspection, A is resold and the others recycled, yielding $0.9\rho+3$. The stand-alone gross inspection values of A, B, and C are 1.2, 4.8, and 6.0 and do not depend on $\rho$, so the itemwise policy inspects B and C in every period, yielding $0.98\rho-0.2$ net of inspection costs. Joint selection instead inspects only A or only B, yielding $0.96\rho+1.6$. For example, inspecting A preserves its resale opportunity when good and redirects the slot to uninspected B when A is damaged. Enumeration of all seven feasible inspection sets confirms that either singleton is optimal whenever inspection pays, that is, for $\rho>70/3\approx23.3$.
\begin{table}[H]
\centering\small
\caption{Expected recovery net of inspection costs in Example~\ref{ex:intro}. $^{*}$The joint policy inspects nothing at clearance.}
\label{tab:intro_example}
\begin{tabularx}{\linewidth}{@{}l l *{4}{>{\centering\arraybackslash}X}@{}}
\toprule
Policy & Inspected & Early ($\rho=50$) & Mid ($\rho=40$) & Late ($\rho=30$) & Clearance ($\rho=20$)\\
\midrule
No inspection & None & 48.0 & 39.0 & 30.0 & \textbf{21.0}\\
Itemwise & B and C & 48.8 & 39.0 & 29.2 & 19.4\\
Joint & A or B$^{*}$ & \textbf{49.6} & \textbf{40.0} & \textbf{30.4} & \textbf{21.0}\\
\bottomrule
\end{tabularx}
\end{table}

Table~\ref{tab:intro_example} shows that joint selection outperforms both alternatives. Its gain over no inspection falls from 1.6 to 0.4 as resale value erodes, while its gain over itemwise inspection rises from 0.8 to 1.2. At clearance, inspecting A would yield only $0.96\rho+1.6=20.8<21$, so the joint policy stops inspecting. The itemwise policy still inspects B and C and falls 1.6 below no inspection. Seasonal erosion therefore determines not only how much inspection is worth, but also when it should stop.
\end{example}

Inspection priorities therefore depend on shared recovery capacity and remaining selling life. Building on research on quality grading \citep{ferguson2009}, integrated acquisition and disposition \citep{lechner2020}, and time-based value erosion \citep{hwang2025}, we study information acquisition as a batch-level decision under shared capacity, seasonal value erosion, and imperfect record-based forecasts. We address the following \textit{research questions}:

\begin{enumerate}[leftmargin=3.1em,itemsep=4pt,topsep=4pt]
\item \label{RQ1} When recovery capacity is limited, which garments should be inspected, how should the entire batch be allocated once their grades are revealed, and when must inspection be coordinated with that allocation? (Section~\ref{sec:cs_capacity})
\item \label{RQ2} How does the value of inspection change over the selling season as resale values erode, and when does condition information cease to improve disposition? (Section~\ref{sec:cs_timing})
\item \label{RQ3} How does the information contained in record-based condition forecasts affect which garments are inspected and the value that inspection creates? (Section~\ref{sec:cs_forecast})
\end{enumerate}

\textbf{Contributions.} This paper makes three contributions. First, addressing Research Question~\ref{RQ1}, we develop a stochastic model that jointly selects inspections and allocates returns under shared capacity and eligibility constraints. Exact minimum-cost-flow allocation, inspection-set optimization, and a capacity-price upper bound support the evaluation of inspection policies, distinguishing the value of information from that of coordination. We also examine how these policies affect recovery value, destination-based reuse shares, and disposal. Second, addressing Research Question~\ref{RQ2}, we use numerical experiments and controlled comparisons to examine how seasonal value erosion changes the value of inspection and when inspection ceases to pay. Third, addressing Research Question~\ref{RQ3}, we link return reasons, physical grades, and observed signals through Bayesian condition posteriors. Comparing the full posterior with a calibrated forecast that ignores the condition signal allows us to quantify the recovery loss from discarding informative signals and the extent to which inspection compensates for that loss.

The remainder of this paper is organized as follows. Section~\ref{sec:literature} reviews the relevant literature and positions the study. Section~\ref{sec:problem} presents the problem setting and stochastic formulation. Section~\ref{sec:algorithm} develops the solution methodology. Section~\ref{sec:computational_study} describes the computational design and results, and Section~\ref{sec:conclusions} concludes.

\section{Literature Review}\label{sec:literature}

Research on product returns connects the commercial decisions that generate returns with the operational choices that recover their value. The review by \citet{ambilkar2022} brings together recovery, forecasting, consumer behavior, and return-policy research, highlighting the breadth of this decision environment. Recent studies examine online arbitrage \citep{geda2023}, livestream selling \citep{feng2025}, and return policies under vertical bargaining \citep{li2025}. In fashion, \citet{marriott2025} document return patterns and their operational complexity, while \citet{farahani2022} examine the role of charities and circular recovery. Once it arrives, its condition, remaining selling life, and feasible destinations jointly determine the value that can be recovered.

Condition heterogeneity makes quality assessment a natural starting point. \citet{galbreth2006} coordinate acquisition and sorting, and \citet{ferguson2009} quantify the benefits of grading in remanufacturing. \citet{yanikoglu2021} extend this stream to uncertain remanufacturing costs and resource requirements, showing that uncertainty and grading costs can substantially reduce grading value in capacitated and uncapacitated settings. We examine the selection of individual inspections from an observed batch, valuing each inspection set through the joint allocation of inspected and uninspected garments across capacity-limited recovery channels.

Quality assessment also interacts with broader recovery decisions. \citet{nenes2012} jointly optimize procurement, remanufacturing, stocking, and salvaging across periods and quality levels, while \citet{lechner2020} integrate acquisition, grading, and disposition. Related studies examine lot sizing with imperfect return-quality information \citep{panagiotidou2017}, sampling and screening policies \citep{yoo2012}, and classification errors interacting with refunds and customer return choices \citep{tang2021}. In our setting, record-based forecasts provide imperfect information, while inspection reveals the selected garments' true grades.

Information timing further connects assessment and recovery. \citet{zhou2024} study acquisition and remanufacturing with demand and quality information updating. We examine which grades to reveal before allocating an arrival batch. Under shared capacity, inspecting one garment can change the destination of another that is never inspected: identifying damage can release a resale slot for an uninspected garment. Inspection priorities therefore depend on the allocation opportunities of the entire batch, which our model evaluates using record-based forecasts and the grades revealed by selected inspections.

For fashion returns, those opportunities evolve during the selling season. \citet{guide2006} analyze the time value of commercial returns; \citet{difrancesco2018} connect return windows and refurbishment in online fashion retailing; and \citet{hwang2025} incorporate value erosion into reverse-channel selection. At a different planning level, \citet{lin2024} examine in-house and outsourced remanufacturing under lifecycle demand and returns. We connect remaining selling life specifically to information acquisition: learning condition may protect a valuable resale opportunity early in the season but offer a smaller allocation improvement near clearance.
\begin{table}
\centering
\footnotesize
\caption{Positioning of selected studies in the product-returns literature.
QA = quality assessment or inspection;
TV = time-dependent recovery value;
PI = predictive information;
SI = selective inspection with capacity-constrained batch disposition.
A check mark indicates explicit consideration; -- indicates otherwise.
Quality classes alone do not imply QA, nor do multiple periods imply TV.}
\label{tab:lit}

\setlength{\tabcolsep}{5pt}
\renewcommand{\arraystretch}{1.15}

\begin{tabularx}{\linewidth}{@{}
>{\raggedright\arraybackslash}p{3.5cm}
>{\centering\arraybackslash}p{0.8cm}
>{\raggedright\arraybackslash}X
*{4}{>{\centering\arraybackslash}p{0.55cm}}
@{}}

\toprule
\textbf{Study} & \textbf{Year} & \textbf{Topic / setting} &
\textbf{QA} & \textbf{TV} & \textbf{PI} & \textbf{SI} \\
\midrule

\citeauthor{galbreth2006} & \citeyear{galbreth2006}
& Acquisition and sorting
& \checkmark & -- & -- & -- \\

\citeauthor{guide2006} & \citeyear{guide2006}
& Time value of returns
& -- & \checkmark & -- & -- \\

\citeauthor{ferguson2009} & \citeyear{ferguson2009}
& Quality grading
& \checkmark & -- & -- & -- \\

\citeauthor{nenes2012} & \citeyear{nenes2012}
& Multi-period recovery planning
& -- & -- & -- & -- \\

\citeauthor{yoo2012} & \citeyear{yoo2012}
& Production and inspection
& \checkmark & -- & -- & -- \\

\citeauthor{panagiotidou2017} & \citeyear{panagiotidou2017}
& Quality information and lot sizing
& \checkmark & -- & \checkmark & -- \\

\citeauthor{difrancesco2018} & \citeyear{difrancesco2018}
& Fashion e-commerce
& -- & \checkmark & -- & -- \\

\citeauthor{lechner2020} & \citeyear{lechner2020}
& Acquisition, grading, and disposition
& \checkmark & -- & -- & -- \\

\citeauthor{yanikoglu2021} & \citeyear{yanikoglu2021}
& Grading under quality uncertainty
& \checkmark & -- & -- & -- \\

\citeauthor{tang2021} & \citeyear{tang2021}
& Classification errors and refunds
& \checkmark & -- & -- & -- \\

\citeauthor{elmachtoub2022} & \citeyear{elmachtoub2022}
& Predict-then-optimize
& -- & -- & \checkmark & -- \\

\citeauthor{hwang2025} & \citeyear{hwang2025}
& Value erosion and reverse channels
& -- & \checkmark & -- & -- \\

\citeauthor{kannan2025} & \citeyear{kannan2025}
& Covariate-based optimization
& -- & -- & \checkmark & -- \\

\midrule

\textbf{This paper} & --
& \textbf{Fashion returns}
& \checkmark & \checkmark & \checkmark & \checkmark \\

\bottomrule
\end{tabularx}
\end{table}

Evaluating these trade-offs requires an explicit link between return data and decisions. \citet{ketzenberg2020} use retail transaction data to analyze customer return behavior, demonstrating the relevance of operational records. More generally, \citet{bertsimas2020} connect predictive information to prescriptive decisions, \citet{elmachtoub2022} evaluate predictions through optimization loss, and \citet{kannan2025} integrate covariates into sample-average approximation. These approaches motivate evaluating condition forecasts through recovery outcomes rather than classification accuracy alone. Return-reason prediction \citep{farber2024} supplies a related signal, but reported reasons do not identify physical grades. Our joint data-generating model links reasons, grades, and signals to Bayesian condition posteriors, and lets us control the information content of the forecast directly. Choosing which grades to reveal also connects the formulation to decision-dependent information \citep{goel2006}.

Table~\ref{tab:lit} positions the study at the intersection of these streams. The contribution is the joint valuation of selective inspection, seasonal recovery opportunities, and record-based condition information under shared capacity. Each inspection set is assessed through the allocation it enables for the whole batch, making the value of information depend on both the remaining selling life and competition among returned garments.

\section{Problem Description}\label{sec:problem}
We consider a fashion retailer that processes returned garments over a selling season divided into periods $t\in\{1,\ldots,T\}$. In each period, the retailer decides which garments to inspect and how to assign all returns to a set of recovery channels $\mathcal K$. Inspection reveals a garment's condition at a cost $c^{\mathrm{ins}}\ge0$ per garment, and at most $g_t$ garments can be inspected in period $t$. Recovery channels are also capacity constrained: channel $k\in\mathcal K$ can accept at most $x_{t,k}$ garments from the period-$t$ batch. Return authorization, collection, prices, and network design are treated as exogenous. The objective is to maximize expected net recovery value over the season. Table~\ref{tab:notation} in Appendix~\ref{sec:ec_notation} summarizes the notation used in this section.

\textbf{Arrivals and condition.} At the decision epoch in period $t$, the retailer observes a batch of returns $\mathcal R_t=\{1,\ldots,N_t\}$ before selecting any inspections. Arrival counts are exogenous; in the baseline, $N_t\sim\operatorname{Poisson}(\Lambda_t)$, where $\Lambda_t$ is the expected number of arrivals in period $t$.

Each garment $r\in\mathcal R_t$ has an initially unobserved condition $q_{tr}\in\mathcal Q=\{1,\ldots,Q\}$, with grades ordered from best to worst. The baseline uses five grades: unworn, sound, lightly worn, damaged, and unusable. These grades describe physical condition rather than prescribing a destination. The return record may include the reported reason, product and transaction characteristics, time since purchase, return channel, and customer text. Let $\mathcal F_t^0$ denote the information available before inspection, including batch records and current capacities. The true conditional grade distribution, or posterior, of garment $r$ is
\begin{equation}
p_{tr}(q)=\Pr(q_{tr}=q\mid\mathcal F_t^0),
\qquad p_{tr}\in\Delta(\mathcal Q),
\label{eq:pd_posterior}
\end{equation}
where $\Delta(\mathcal Q)$ is the set of probability distributions over $\mathcal Q$. We assume grades are conditionally independent across garments given $\mathcal F_t^0$, so observing one garment's grade does not update the posterior of another.

\textbf{Record-based posteriors.} The posterior in \eqref{eq:pd_posterior} requires a joint law linking return records and condition. Let $a$ denote a reported reason with frequency $w_{ta}$ in period $t$, and let $M_t=[M_{taq}]$ be the reason--grade matrix with $M_{taq}=\Pr(q_{tr}=q\mid a,t)$. Let $s$ denote the remaining observed record, such as structured attributes, text, or both, with likelihood $L_t(s\mid q,a)$. For garment $r$ with reported reason $a_{tr}=a$ and record $s_{tr}=s$, Bayes' rule gives
\begin{equation}
 p_{tr}(q)=
 \frac{M_{taq}L_t(s\mid q,a)}{
 \sum_{j\in\mathcal Q}M_{taj}L_t(s\mid j,a)},
 \label{eq:info_bayes}
\end{equation}
for observations with positive probability. This factorization describes the joint law and is used to simulate it; it does not assume that stated reasons causally determine condition. Marginalizing over reasons yields the grade prior $\pi_t(q)=\sum_a w_{ta}M_{taq}$. A distribution of reported reasons therefore does not by itself identify a distribution of physical condition: published reason frequencies may inform $w_{ta}$, but $M_t$ and $L_t$ must be estimated from verified condition data or stated as scenario assumptions subject to sensitivity analysis. Because text availability is not assumed to be independent of condition, the presence or absence of text is part of $s$.

\textbf{Forecasts and forecast quality.} In practice, a forecasting procedure produces an estimate $\hat p_{tr}$ of $p_{tr}$. The analytical benchmark uses $p_{tr}$, whereas an implemented policy uses $\hat p_{tr}$. Two properties of $\hat p_{tr}$ must be distinguished. Distributional calibration requires $\Pr(q_{tr}=q\mid\hat p_{tr},t)=\hat p_{tr}(q)$ almost surely for every $q\in\mathcal Q$ \citep{vaicenavicius2019}; posterior accuracy requires $\hat p_{tr}$ to be close to $p_{tr}$. Let $m_t(z)=\Pr(q_{tr}=\cdot\mid\hat p_{tr}=z,t)$ denote the grade distribution among garments that receive forecast $z$, and define the posterior error and the calibration error as
\begin{equation}
 \epsilon_{\mathrm{post},t}=\mathbb E\|p_{tr}-\hat p_{tr}\|_1,
 \qquad
 \epsilon_{\mathrm{cal},t}=\mathbb E\|m_t(\hat p_{tr})-\hat p_{tr}\|_1.
 \label{eq:info_errors}
\end{equation}
By the triangle inequality,
\begin{equation}
 \epsilon_{\mathrm{post},t}
 \le \mathbb E\|p_{tr}-m_t(\hat p_{tr})\|_1+\epsilon_{\mathrm{cal},t}.
 \label{eq:info_decomposition}
\end{equation}
The first term can remain positive when $\epsilon_{\mathrm{cal},t}=0$; it measures information in the record that is discarded when the record is compressed into the forecast. Calibration alone therefore cannot guarantee decisions close to those based on the full record.

\textbf{Recovery channels, capacity, and timing.} The channel set $\mathcal K=\{1,\ldots,5\}$ comprises full-price resale, discounted resale, donation, material recycling, and disposal. Channel indices are labels and do not impose a universal ranking of net values. The capacities $x_{t,k}$ and $g_t$ are observed before decisions are taken, are specific to the period, and are not carried forward. Finite channel quotas and $g_t$ are nonnegative integers; an unconstrained channel has $x_{t,k}=\infty$. Resale capacity is an exogenous placement quota informed by downstream absorption; stochastic sales are not separately modeled. In the baseline, resale and donation have finite capacities, recycling is unconstrained, and disposal is always available and unconstrained.

All garments receive a disposition decision in their arrival period; there is no backlog. The retailer first selects an inspection set $I_t\subseteq\mathcal R_t$ with $|I_t|\le g_t$. For a generic candidate set $I\subseteq\mathcal R_t$, let $q_{t,I}=(q_{tr})_{r\in I}$ denote the vector of grades revealed by inspection. Each inspection incurs cost $c^{\mathrm{ins}}$ and, in the baseline, reveals the grade without error. All selected inspections are completed before any garment is irrevocably assigned. The retailer then allocates the entire batch jointly, using the revealed grades of inspected garments and the posteriors of uninspected garments. Inspection selection is not revised after results become available. This timing defines a decision problem with allocation as recourse: inspected garments enter the allocation with known grades and uninspected garments with their posteriors, and both compete for the same channel capacities (Figure~\ref{fig:overview}).

\textbf{Recovery values and seasonal effects.} The net recovery value of assigning a grade-$q$ garment to channel $k$ in period $t$ is
\begin{equation}
 v_{t,k}(q)=\delta_k(\tau_t)V_k(q)-c_k,
 \qquad
 \tau_t=\max\{T-t+1-\ell,0\},
 \label{eq:pd_payoff}
\end{equation}
where $V_k(q)$ is the base gross recovery value, $\delta_k(\tau)$ is the value retention factor of channel $k$ with remaining selling life $\tau$, $c_k$ is the channel processing cost, $\tau_t$ is the remaining selling life in period $t$, and $\ell$ is a fixed processing lag measured in periods. The baseline uses $\ell=1$, giving $\tau_t=T-t$. The lag is the same for inspected and uninspected garments and does not depend on congestion; inspection is completed within the available period capacity. Channel processing costs exclude the separately charged inspection cost $c^{\mathrm{ins}}$. All returns from an assignment, including any later recovery, are attributed to its decision period.

For resale channels, $0\le\delta_k(\tau)\le1$ is non-decreasing in $\tau$. The baseline imposes $\delta_1(\tau)\le\delta_2(\tau)$, with $\delta_1(0)=\delta_2(0)=0$ and $\delta_k(\tau)\to1$ as $\tau\to\infty$ for $k=1,2$. Donation, recycling, and disposal have $\delta_k\equiv1$. In particular, closing resale channels does not imply that condition information becomes worthless: the preferred remaining channel may still depend on grade.

\textbf{Feasibility and the allocation after inspection.} Conditional independence gives the post-inspection distributions
\begin{equation}
 \widetilde p_{tr}^{\,I,q_{t,I}}(q)=
 \begin{cases}
  \mathbf 1\{q=q_{tr}\}, & r\in I,\\
  p_{tr}(q), & r\notin I.
 \end{cases}
 \label{eq:pd_updated_posterior}
\end{equation}
Let $b_{tr,k}(I,q_{t,I})\in\{0,1\}$ indicate whether channel $k$ is permitted for garment $r$ under the information then available. These eligibility masks represent any mandatory inspection or grade-eligibility requirements. For an uninspected garment, eligibility cannot depend on its hidden realized grade. If a restriction must hold for every physically possible grade, permission requires compatibility with every grade in an externally justified possibility set; forecast confidence alone does not establish eligibility. In channels with no such restriction, $b_{tr,k}=1$. Disposal has $b_{tr,5}=1$ for all garments and outcomes.

Let the binary variable $y_{tr,k}$ equal 1 if garment $r$ is assigned to channel $k$ in period $t$. For every observed inspection outcome, let $\mathcal Y_t(I,q_{t,I})$ be the set of assignments satisfying
\begin{equation}
\begin{aligned}
 \sum_{k\in\mathcal K}y_{tr,k}&=1
 &&\forall r\in\mathcal R_t,\\
 \sum_{r\in\mathcal R_t}y_{tr,k}&\le x_{t,k}
 &&\forall k\in\mathcal K,\\
 y_{tr,k}&\le b_{tr,k}(I,q_{t,I})
 &&\forall r\in\mathcal R_t,\ k\in\mathcal K,\\
 y_{tr,k}&\in\{0,1\}
 &&\forall r\in\mathcal R_t,\ k\in\mathcal K.
\end{aligned}
 \label{eq:pd_feasible_set}
\end{equation}
Capacity constraints for unconstrained channels are omitted. The availability of disposal guarantees feasible recourse for every inspection outcome. An inspected garment uses one unit of inspection capacity and subsequently consumes one unit of its selected channel's capacity, in the same way as any other garment.

\textbf{Objective and interpretation.} The retailer is risk neutral. Given an inspection set and its observed outcome, the optimal conditional recovery value is
\begin{equation}
 H_t(I,q_{t,I};\mathcal F_t^0)
 =\max_{y\in\mathcal Y_t(I,q_{t,I})}
 \sum_{r\in\mathcal R_t}\sum_{k\in\mathcal K}
 y_{tr,k}\sum_{q\in\mathcal Q}
 \widetilde p_{tr}^{\,I,q_{t,I}}(q)v_{t,k}(q).
 \label{eq:pd_recourse}
\end{equation}
The optimal inspection decision therefore solves
\begin{equation}
 J_t(\mathcal F_t^0)
 =\max_{\substack{I\subseteq\mathcal R_t\\ |I|\le g_t}}
 \left\{-c^{\mathrm{ins}}|I|+
 \mathbb E\left[
 H_t(I,q_{t,I};\mathcal F_t^0)
 \mid\mathcal F_t^0
 \right]\right\}.
 \label{eq:pd_objective}
\end{equation}
For a fixed $I$, the expectation is over its revealed grades, whose conditional probability is $\prod_{r\in I}p_{tr}(q_{tr})$ in the baseline. Inspection is chosen before these outcomes are known. The allocation may depend on the observed outcomes but not on uninspected realized grades. The recourse problem allocates all garments together and enforces capacity for each possible inspection outcome, so scarce channel slots cannot be promised independently to multiple garments.

Arrival laws, channel economics, and forecasting models are fixed exogenously and are not learned or changed by within-season decisions. With period-specific capacities and no carried inventory, the season objective is $\sum_{t=1}^T\mathbb E[J_t(\mathcal F_t^0)]$. The problems vary over the season through arrival composition, capacity, and recovery values, but decisions are not coupled across periods.

The baseline uncertainty comprises arrival counts, return records, and condition. Recovery values, decay rates, processing costs, and the condition mappings $M_t$ and $L_t$ are treated as known within each problem instance; Section~\ref{sec:computational_study} varies the resale decay rates and, through the signal informativeness $\eta$, the likelihood $L_t$. An implementable policy substitutes $\hat p_{tr}$ for the unknown $p_{tr}$; its achieved value is evaluated under the true joint law in simulation or using independent observed outcomes. Any itemwise inspection or allocation rule derived from fixed capacity prices is an approximation to the joint problem unless exact equivalence is established.

\section{Solution Algorithm}\label{sec:algorithm}
The formulation in Section~\ref{sec:problem} separates across periods because capacities renew each period, all garments are assigned within their arrival period, and decisions do not affect future information or resources. The solution procedure therefore operates on each realized batch and has two components: selection of the inspection set and joint allocation after the selected grades have been observed. We use exact enumeration for small instances and a sample average approximation with local search for larger instances. The allocation is always solved exactly under the information available to the policy; the inspection search is a heuristic unless enumeration is completed.

\textbf{Planning probabilities and notation.} For a fixed period, we suppress the index $t$ and condition throughout on $\mathcal F_t^0$, writing $\mathcal R$, $\mathcal Y$, $x_k$, $g$, and $v_k(q)$ for $\mathcal R_t$, $\mathcal Y_t$, $x_{t,k}$, $g_t$, and $v_{t,k}(q)$. Let $\nu_r(q)$ be the probabilities supplied to the optimization: $\nu_r=p_{tr}$ for a benchmark with true posteriors and $\nu_r=\hat p_{tr}$ for an implemented policy. Let $n=N_t$ denote the batch size and $\bar g=\min\{g,n\}$. The feasible inspection sets are $\mathcal I=\{I\subseteq\mathcal R:|I|\le\bar g\}$. For $I\in\mathcal I$ and its observed grades $q_I$, define the allocation coefficients
\begin{equation}
 \bar v_{r,k}^{\nu}(I,q_I)=
 \begin{cases}
  v_k(q_r), & r\in I,\\
  \displaystyle\sum_{q\in\mathcal Q}\nu_r(q)v_k(q), & r\notin I.
 \end{cases}
 \label{eq:sa_coefficients}
\end{equation}
Eligibility masks remain governed by the operational requirements in Section~\ref{sec:problem} and are not relaxed by a small forecast probability of an incompatible grade. When $\nu\ne p$, optimizing the planning objective does not imply optimality under the true outcome distribution.

\textbf{Exact allocation after inspection.} For a fixed inspection set and observed result, solve
\begin{equation}
 H^{\nu}(I,q_I)=
 \max_{y\in\mathcal Y(I,q_I)}
 \sum_{r\in\mathcal R}\sum_{k\in\mathcal K}
 \bar v_{r,k}^{\nu}(I,q_I)y_{r,k}.
 \label{eq:sa_recourse}
\end{equation}
This is a capacitated bipartite assignment problem. Construct a network with one unit of supply for each garment, an arc to each permitted channel with cost $-\bar v_{r,k}^{\nu}$, and a channel-to-sink arc with capacity $x_k$, where unconstrained capacities are replaced by $n$. With integer capacities and unit supplies, the network-flow formulation has an integral optimum \citep{goemans2008}, so the binary allocation problem can be solved as a minimum-cost flow.

The allocation solver receives observed grades only for inspected garments and uses the conditional means in \eqref{eq:sa_coefficients} for all remaining garments. A fixed ordering of garment and channel identifiers resolves ties, so identical observed information produces the same allocation regardless of unobserved grades.

\textbf{Exact inspection benchmark.} Under conditional independence, the expected net value of a specified inspection set is
\begin{equation}
 F^{\nu}(I)=-c^{\mathrm{ins}}|I|+
 \sum_{q_I\in\mathcal Q^{|I|}}
 \left(\prod_{r\in I}\nu_r(q_r)\right)
 H^{\nu}(I,q_I).
 \label{eq:sa_exact_set_value}
\end{equation}
For the empty set, the sum contains the single no-inspection allocation, and zero-probability outcomes can be omitted. Enumerating every $I\in\mathcal I$ and its positive-probability outcomes yields
\begin{equation}
 J^{\nu}=\max_{I\in\mathcal I} F^{\nu}(I),
 \label{eq:sa_exact_optimum}
\end{equation}
which is exact under the supplied probability model, up to numerical solver tolerances. With $\nu=p$, $H^\nu$ and $J^\nu$ coincide with $H_t$ and $J_t$ in \eqref{eq:pd_recourse}--\eqref{eq:pd_objective}. The worst-case number of allocation solves is $\sum_{j=0}^{\bar g}\binom{n}{j}Q^j$, so exhaustive enumeration is restricted to small instances.

\textbf{Sample average approximation.} For larger instances, generate $S$ independent full grade vectors $q^{(1)},\ldots,q^{(S)}$ from the planning distribution $\prod_r\nu_r(q_r)$. The same scenario pool is used to compare all candidate inspection sets, whose values are approximated by
\begin{equation}
 \widehat F_S^{\nu}(I)=-c^{\mathrm{ins}}|I|+
 \frac{1}{S}\sum_{\omega=1}^S H^{\nu}(I,q_I^{(\omega)}).
 \label{eq:sa_saa}
\end{equation}
Only the projection $q_I^{(\omega)}$ is revealed to a candidate's allocation solve; the simulated grades of uninspected garments never enter its allocation coefficients, eligibility masks, or tie-breaking. Using all simulated grades would instead give an inadmissible perfect-information policy. Scenarios with identical projections share the same allocation solution and are cached, and the expectation over uninspected grades is already integrated analytically in \eqref{eq:sa_coefficients}. For any inspection set fixed independently of the scenario pool, $\widehat F_S^{\nu}(I)$ is an unbiased estimate of $F^{\nu}(I)$; because the search selects sets on this pool, its in-sample value is not used as a performance estimate \citep{ahmed2002}.

\textbf{Inspection search for larger batches.} The search starts with $I=\varnothing$. For each unselected garment, evaluate its net marginal value on the fixed scenario pool,
\begin{equation}
 \widehat\gamma_S(r\mid I)=
 \widehat F_S^{\nu}(I\cup\{r\})-\widehat F_S^{\nu}(I).
 \label{eq:sa_marginal}
\end{equation}
The garment with the largest marginal value is added when this value exceeds a pre-specified tolerance $\kappa>0$ and inspection capacity remains. Construction stops when no qualifying addition exists or $|I|=\bar g$. Inspection cost is already included in the marginal value.

The resulting set is then improved over its neighborhood $\mathcal N(I)$ of feasible single additions, single removals, and one-for-one exchanges. The best move is accepted if it improves the sample value by more than $\kappa$, and the process repeats until no such move remains or the computational budget is exhausted. Alternative starts include random feasible sets and a set derived from the capacity prices defined below. For every start and move, the entire batch is reallocated in every evaluated scenario, so a garment's marginal inspection value reflects its effect on the opportunities available to other garments. Algorithm~\ref{alg:saa_search} summarizes the complete procedure, which we refer to as the joint policy.

\begin{algorithm}[htbp]
\caption{Joint policy: SAA-based inspection selection and allocation}\label{alg:saa_search}
\small\linespread{1.08}\selectfont
\algrenewcommand\alglinenumber[1]{{\scriptsize #1}}
\algrenewcommand\algorithmiccomment[1]{\hfill{\footnotesize$\triangleright$~#1}}
\algrenewcommand\algorithmicrequire{\textbf{Input:}}
\algrenewcommand\algorithmicensure{\textbf{Output:}}
\newcommand{\algphase}[2]{\Statex\hspace*{-\algorithmicindent}\rule[0.6ex]{0pt}{1.8ex}\textbf{#1}\enspace\textit{#2}}
\begin{algorithmic}[1]
\Require $\mathcal R$, $\nu$, $v_k(q)$, $x_k$, $\bar g=\min\{g,|\mathcal R|\}$, $c^{\mathrm{ins}}$, $S$, $\kappa$, set budget $B$
\Ensure inspection set $I^\star$ and allocation $y^{\nu}$
\State Draw $q^{(1)},\ldots,q^{(S)}$ from $\prod_r\nu_r(q_r)$ once; use this pool for every evaluation
\algphase{Phase 1}{Greedy construction \hfill{\footnotesize(the greedy joint policy stops here)}}
\State $I\leftarrow\varnothing$
\While{$|I|<\bar g$ \textbf{and} $\max_{r\notin I}\widehat\gamma_S(r\mid I)>\kappa$} \Comment{Eq.~\eqref{eq:sa_marginal}}
    \State $I\leftarrow I\cup\{\arg\max_{r\notin I}\widehat\gamma_S(r\mid I)\}$
\EndWhile
\State $\mathcal S\leftarrow\{I,\,I^{\lambda}\}\cup\{\text{random feasible sets}\}$ \Comment{$I^{\lambda}$ from $d_r(\lambda^*)$, Eq.~\eqref{eq:sa_net_index}}
\algphase{Phase 2}{Local search from each starting set}
\For{each $I\in\mathcal S$}
    \While{some $J\in\mathcal N(I)$ has $\widehat F_S^{\nu}(J)>\widehat F_S^{\nu}(I)+\kappa$ \textbf{and} fewer than $B$ sets evaluated}
        \State $I\leftarrow\arg\max_{J\in\mathcal N(I)}\widehat F_S^{\nu}(J)$ \Comment{add, remove, or swap; Eq.~\eqref{eq:sa_saa}}
    \EndWhile
    \State $I^\star\leftarrow I$ \textbf{if} $\widehat F_S^{\nu}(I)$ is the best value so far
\EndFor
\algphase{Phase 3}{Execution}
\State Inspect $I^\star$, observe $q_{I^\star}$, and solve Eq.~\eqref{eq:sa_recourse} for $y^{\nu}$
\State \Return $(I^\star,y^{\nu})$
\end{algorithmic}
\end{algorithm}

The search returns a feasible inspection set without a global optimality guarantee or approximation ratio, and no submodularity assumption is imposed.

\textbf{Capacity prices and a valid upper bound.} Capacity prices provide a bound on the planning optimum and a starting set for the inspection search. Let $\mathcal C$ be the set of finite-capacity channels. Choose $\lambda_k\ge0$ for $k\in\mathcal C$ and set $\lambda_k=0$ otherwise. Relax the common channel capacities into the objective and, for this bound only, remove all grade-eligibility and mandatory-inspection masks. Define
\begin{align}
 D_r(\lambda)&=
 \max_{k\in\mathcal K}
 \left\{\sum_q\nu_r(q)v_k(q)-\lambda_k\right\},
 \label{eq:sa_direct_index}\\
 \Phi_r(\lambda)&=
 \sum_q\nu_r(q)\max_{k\in\mathcal K}
 \{v_k(q)-\lambda_k\},
 \label{eq:sa_inspected_index}\\
 d_r(\lambda)&=\Phi_r(\lambda)-D_r(\lambda)-c^{\mathrm{ins}}.
 \label{eq:sa_net_index}
\end{align}
Order the $d_r$ values from largest to smallest as $d_{(1)}\ge\cdots\ge d_{(n)}$, and write $[z]_+=\max\{z,0\}$. Then
\begin{equation}
 U^{\nu}(\lambda)=
 \sum_{k\in\mathcal C}\lambda_k x_k
 +\sum_{r\in\mathcal R}D_r(\lambda)
 +\sum_{j=1}^{\bar g}[d_{(j)}(\lambda)]_+
 \ \ge\ J^{\nu}.
 \label{eq:sa_upper_bound}
\end{equation}
To see this, note that any feasible allocation has priced resource consumption no greater than $\sum_k\lambda_kx_k$, and dropping the capacities and eligibility masks can only increase its best achievable value. The relaxed expected contribution is $D_r$ for an uninspected garment and $\Phi_r-c^{\mathrm{ins}}$ for an inspected garment, so selecting at most $\bar g$ inspections adds the largest positive $d_r$ values to the sum of the $D_r$ values.

Any nonnegative price vector gives a valid upper bound, and the smallest value over the price vectors evaluated remains valid without solving the price optimization exactly. The garments with the largest positive $d_r$ values also supply an initial inspection set for the search, which is then evaluated using the original capacity-constrained allocation problem~\eqref{eq:sa_recourse}. With $\lambda=0$, ranking garments by $d_r(0)$ and selecting up to $\bar g$ of those with positive values yields the itemwise policy of Section~\ref{sec:introduction}.

\textbf{Execution and optimality certificate.} For each realized batch, the selected set is locked before any inspection result is observed. The retailer inspects exactly that set and solves \eqref{eq:sa_recourse} once, using the observed grades and the supplied probabilities for uninspected garments, under the actual capacities and eligibility masks.

For small instances, the optimization loss of a candidate set is computed exactly as $J^\nu-F^\nu(I)$. For larger instances, we combine the upper bound \eqref{eq:sa_upper_bound} with a one-sided lower confidence bound on the value of the fixed candidate set. Let $\overline W$ be the mean net value over $E$ independent allocation evaluations of the set, and let $v_{\min}=\min_{k,q}v_k(q)$, $v_{\max}=\max_{k,q}v_k(q)$, and $B=n(v_{\max}-v_{\min})$. Since each evaluated net value lies in an interval of width $B$, Hoeffding's inequality \citep{hoeffding1963} gives
\begin{equation}
 \underline F^\nu=\overline W-
 B\sqrt{\frac{\log(1/\alpha)}{2E}},
 \qquad
 \Pr\{F^\nu(I)\ge \underline F^\nu\}\ge1-\alpha.
 \label{eq:sa_lower_confidence_bound}
\end{equation}
Hence $U^\nu-\underline F^\nu$ bounds the candidate's optimization loss with probability at least $1-\alpha$. These bounds hold under the planning distribution $\nu$; the loss caused by misspecified probabilities is assessed separately by evaluating the implemented policy under $p$ (Section~\ref{sec:experimental_design}).

\section{Computational Study}\label{sec:computational_study}
We evaluate the proposed policies on simulated selling seasons. Section~\ref{sec:experimental_design} describes the instances, policies, and evaluation protocol. The following three subsections examine the value of inspection from three perspectives, each addressing one research question: under limited recovery capacity (Section~\ref{sec:cs_capacity}, Research Question~\ref{RQ1}), over the selling season (Section~\ref{sec:cs_timing}, Research Question~\ref{RQ2}), and under imperfect condition forecasts (Section~\ref{sec:cs_forecast}, Research Question~\ref{RQ3}). Section~\ref{sec:cs_quality} assesses solution quality, and Appendices~\ref{sec:ec_capacity}--\ref{sec:ec_quality} report additional results.

\subsection{Experimental Design}\label{sec:experimental_design}

\textbf{Baseline environment.}
We study a 12-period selling season in which returned garments arrive over time and must be assigned to one of five recovery channels: full-price resale, discounted resale, donation, recycling, or disposal. Each returned garment is associated with a return reason $a$ and an unobserved condition grade $q\in\mathcal Q$. Return reasons occur with probabilities $w_a$, while condition grades follow the conditional distribution $M_{aq}=\Pr(q\mid a)$. Table~\ref{tab:cs_economics} reports the baseline economic inputs, including recovery values and processing costs. Values from resale decline as the season progresses, whereas donation, recycling, and disposal values remain unchanged over time. The return-reason weights and conditional grade distributions in Table~\ref{tab:cs_economics} are scenario assumptions rather than estimates calibrated to a particular retailer. The baseline places greater weight on quality-related return reasons than published clothing-return distributions \citep{farber2024}, providing a heterogeneous return stream for examining how inspection priorities interact with recovery capacity and channel values.

\begin{table} 
\centering
\small
\setlength{\tabcolsep}{5pt}
\renewcommand{\arraystretch}{1.05}
\caption{Condition Model and Channel Economics (Baseline Values, MU per Garment). Panel A: $w_a$ is the share of returns citing reason $a$, and $\pi_q=\sum_a w_a M_{aq}$. Panel B: $c_k$ is the unit processing cost; resale values are scaled by $\delta_k(\tau_t)=1-e^{-\beta_k\tau_t}$ for $k\in\{1,2\}$ ($\delta_k\equiv1$ otherwise), giving net recovery $v_{t,k}(q)=\delta_k(\tau_t)V_k(q)-c_k$.}
\label{tab:cs_economics}
\begin{tabular}{@{}lcc*{5}{c}@{}}
\toprule
 & & & \multicolumn{5}{c}{Condition grade $q$}\\
\cmidrule(l){4-8}
 & & & 1 & 2 & 3 & 4 & 5\\
 & & & \textit{Unworn} & \textit{Sound} & \textit{Lightly worn} & \textit{Damaged} & \textit{Unusable}\\
\midrule
\multicolumn{8}{@{}l}{\textit{Panel A. Return reasons and condition}}\\[1pt]
Return reason $a$ & $w_a$ & & \multicolumn{5}{c}{$M_{aq}=\Pr(q\mid a)$}\\
\cmidrule(r){1-3}\cmidrule(l){4-8}
\quad Fit or size           & 0.40 & & 0.70 & 0.20 & 0.07 & 0.02 & 0.01\\
\quad Changed mind          & 0.30 & & 0.55 & 0.25 & 0.12 & 0.06 & 0.02\\
\quad Reported defect       & 0.20 & & 0.05 & 0.10 & 0.20 & 0.40 & 0.25\\
\quad Other or wear-related & 0.10 & & 0.10 & 0.20 & 0.35 & 0.25 & 0.10\\
\cmidrule(l){2-8}
\quad Grade prior $\pi_q$   & 1.00 & & 0.465 & 0.195 & 0.139 & 0.131 & 0.070\\
\addlinespace[4pt]
\multicolumn{8}{@{}l}{\textit{Panel B. Recovery channels}}\\[1pt]
Channel $k$ & $c_k$ & $\beta_k$ & \multicolumn{5}{c}{Gross value $V_k(q)$}\\
\cmidrule(r){1-3}\cmidrule(l){4-8}
\quad Full-price resale & 12 & 0.18 & 100 & 75 & 40 &  5 & 0\\
\quad Discounted resale &  8 & 0.30 &  65 & 55 & 35 & 10 & 0\\
\quad Donation          &  2 & --   &  14 & 12 &  9 &  3 & 0\\
\quad Recycling         &  2 & --   &   5 &  5 &  5 &  5 & 0\\
\quad Disposal          &  1 & --   &   0 &  0 &  0 &  0 & 0\\
\bottomrule
\end{tabular}
\end{table}

\textbf{Condition information.}
Prior to inspection, the retailer observes the return reason and may also receive a noisy condition signal. We write this signal as $s=(h,\sigma)$, where $h\in\{0,1\}$ indicates whether condition information is available and, when $h=1$, $\sigma\in\mathcal Q$ denotes the reported grade. The reported grade need not coincide with the true condition, which becomes known only if the garment is inspected. Conditional on the true grade and return reason, the signal is generated according to
\begin{equation}
 L(s\mid q,a)=
 \begin{cases}
  1-\zeta_q, & h=0,\\
  \zeta_q\left[\eta\,\mathbf 1\{\sigma=q\}+(1-\eta)\phi_\sigma\right], & h=1,
 \end{cases}
 \label{eq:cs_signal}
\end{equation}
where $\zeta_q$ gives the probability that a grade-$q$ garment carries a condition signal, $\eta$ controls the reliability of that signal, and $\phi$ governs the noise distribution.

\textbf{Experimental factors.}
The baseline instance and all parameter levels varied in the computational study are summarized in Table~\ref{tab:cs_parameters}. Any input not explicitly varied in a given experiment is fixed at its baseline value. In the baseline setting, the expected number of arrivals is 20 garments per period, inspection capacity is five garments per period, the finite capacities of full-price resale, discounted resale, and donation are $(4,7,5)$, and the inspection cost is 2~MU per garment.

\begin{table} 
\centering
\small
\setlength{\tabcolsep}{5pt}
\renewcommand{\arraystretch}{1.08}
\caption{Experimental Factors: Baseline Values and Tested Alternatives. Quotas for full-price resale, discounted resale, and donation are $x_{t,k}=\lfloor\chi\mu s_k\rfloor$, with $\mu=20$ and $s=(0.20,0.35,0.25)$; a quota mix sets $x_t$ directly, and nonbinding means $x_{t,k}\ge N_t$. Signal noise $\phi$ is uniform on $\mathcal{Q}$.}
\label{tab:cs_parameters}
\begin{tabularx}{\textwidth}{@{}
  >{\raggedright\arraybackslash}p{0.24\textwidth}
  >{\raggedright\arraybackslash}p{0.07\textwidth}
  >{\raggedright\arraybackslash}p{0.2\textwidth}
  >{\raggedright\arraybackslash}X@{}}
\toprule
Factor & Symbol & Baseline & Alternatives tested\\
\midrule
\multicolumn{4}{@{}l}{\textit{Season and arrivals}}\\[1pt]
\quad Season length          & $T$          & 12 periods      & --\\
\quad Processing lag         & $\ell$       & 1 period        & --\\
\quad Arrival load           & $\Lambda_t$  & 20 per period   & --\\
\addlinespace[3pt]
\multicolumn{4}{@{}l}{\textit{Condition and information}}\\[1pt]
\quad Signal coverage        & $\zeta_q$    & Uniform (0.6)   & --\\
\quad Signal informativeness & $\eta$       & Moderate (0.5)  & Uninformative (0); highly informative (0.9); 0 to 1 in steps of 0.1 (Section~\ref{sec:cs_forecast})\\
\addlinespace[3pt]
\multicolumn{4}{@{}l}{\textit{Channel value}}\\[1pt]
\quad Resale value decay     & $\beta_k$   & Baseline ($\times1$) & Lower values ($\times0.5$); higher values ($\times2$)\\
\addlinespace[3pt]
\multicolumn{4}{@{}l}{\textit{Capacity and inspection}}\\[1pt]
\quad Quota scale            & $\chi$       & Baseline (1): $(4,7,5)$ & Tight (0.5): $(2,3,2)$; loose (2): $(8,14,10)$\\
\quad Quota mix              & $x_t$        & Baseline $(4,7,5)$ & Full-price bottleneck $(2,9,5)$; discount bottleneck $(6,5,5)$; nonbinding\\
\quad Inspection capacity    & $g_t$        & 5 per period & --\\
\quad Inspection cost (MU)   & $c^{\mathrm{ins}}$ & Baseline (2) & Free (0); high (8)\\
\bottomrule
\end{tabularx}
\end{table}

\textbf{Posterior condition probabilities.}
For each observed record $x=(a,s)$, the retailer combines the return reason and the condition signal through Bayes' rule in \eqref{eq:info_bayes} to obtain a posterior distribution over the true condition grade. With four return reasons and six possible signal realizations, comprising five reported grades and the no-signal outcome, there are 24 distinct records. Because this record space is finite, the forecast-error measures in \eqref{eq:info_errors} are calculated exactly rather than estimated through simulation.

\textbf{Eligibility.}
In all experiments, eligibility is unrestricted: every channel is permitted for every garment, so inspection affects the allocation only through the information it provides.

\textbf{Forecast specifications.}
Inspection decisions are based on a forecast $\nu=\hat p$ of the conditional grade distribution. We use three forecasts. F0 is the calibrated benchmark and uses the true posterior $p(q\mid x)$. F1, the reason-only forecast, uses only the return reason through $M_{a\cdot}$ and discards the condition signal; it is also calibrated, but it ignores the information in the signal (Section~\ref{sec:cs_forecast}).

F2 is used to study whether the direction of forecast error matters even when its magnitude is held fixed (Appendix~\ref{sec:cs_direction}). For each record $x$, let $p_x^{(1)}\ge p_x^{(2)}$ denote the two largest posterior probabilities and define
\begin{equation}
u_x=
\min\left\{
0.02,\,
\tfrac12\min_q p_x(q),\,
\tfrac14\bigl(p_x^{(1)}-p_x^{(2)}\bigr)
\right\}.
\label{eq:cs_shift}
\end{equation}
We then transfer probability mass $u_x$ between two adjacent grades in one of four directions. This construction preserves feasibility while generating forecasts with the same $\ell_1$ error, so differences in policy performance can be attributed to the direction rather than the size of the forecast error.

\textbf{Policies.}
All deployable policies use the same downstream allocation model in \eqref{eq:sa_recourse} once inspection outcomes are observed; the policies differ only in how they choose the inspection set. The no-inspection policy uses $I=\varnothing$. The itemwise policy ranks garments according to the stand-alone inspection value $d_r(0)$ and inspects the highest-ranked items subject to inspection capacity. The greedy joint policy uses the construction phase of Algorithm~\ref{alg:saa_search}, whereas the joint policy applies the full search. To obtain an additional starting set for this search, we compute capacity prices $\lambda^*$ that minimize the upper bound in \eqref{eq:sa_upper_bound} over $\lambda_k\in\{0,2,5,10,20,40,80,160\}$, $k=1,2,3$, refine them by one local step, and select the garments with the largest positive $d_r(\lambda^*)$. The same prices $\lambda^*$ are reported as capacity prices in Section~\ref{sec:cs_timing}. As a non-deployable upper reference, we also report a perfect-information benchmark in which all true grades are observed at zero inspection cost and eligibility restrictions are relaxed.

\textbf{Search settings.}
The greedy joint and joint policies evaluate inspection sets using $S=512$ scenarios and set $\kappa=10^{-8}$. The joint search considers at most 400 distinct inspection sets for each batch. These settings were selected on development instances separate from the test seasons: a benchmark on nine baseline batches compared $S\in\{32,128,512\}$ with budgets of 50, 200, and 400 sets, and a pilot with 30 simulated seasons under each of five operating conditions was used to check the policies and plan the number of test seasons. All settings were fixed before the test instances were evaluated.

\textbf{Policy evaluation.}
Policies compared within the same experiment are evaluated on common simulated seasons, so they face identical arrivals, true grades, and condition signals. A policy observes the true grade only for garments it selects for inspection. The realized net recovery value in test season $b$ is
\begin{equation}
 Z_b=
 \sum_{t=1}^{T}
 \left(
 \sum_{r\in\mathcal R_t}
 \sum_{k\in\mathcal K}
 y_{tr,k}\,v_{t,k}(q_{tr})
 -
 c^{\mathrm{ins}}|I_t|
 \right),
 \label{eq:cs_score}
\end{equation}
where $y_{tr,k}$ is the realized allocation decision, $q_{tr}$ is the true grade, and $I_t$ is the inspection set in period $t$. Each experimental condition is evaluated using $R=200$ independent test seasons. We report mean performance and paired policy differences with pointwise 95\% Student-$t$ confidence intervals.

\textbf{Implementation and validation.}
The experiments are implemented in Python~3.11 using NumPy and SciPy. The downstream allocation problem is solved as an assignment problem by replicating each capacity-constrained recovery channel according to its available capacity. We also validate the optimization components on 660 small instances using exact enumeration. These checks verify the upper bound in \eqref{eq:sa_upper_bound}, the optimality of the itemwise policy when capacities are nonbinding, and the ability of Algorithm~\ref{alg:saa_search} to recover an optimal inspection set when inspection-set values are computed exactly. A complete simulated season including all policies takes approximately 16~s on one core of an Apple M5 Pro with a 15-core CPU and 24~GB of memory.
\subsection{Value of Inspection under Limited Capacity}\label{sec:cs_capacity}
We first examine how limited recovery capacity shapes the value of inspection. Observations~\ref{find:coordination}--\ref{find:operating_conditions} show that coordinating inspection with the allocation of recovery capacity creates most of this value when quotas bind, that it does so by reassigning scarce slots, including those of garments that are never inspected, and how inspection cost, signal informativeness, and capacity scarcity determine when inspection pays and when it must be coordinated.

\begin{finding}[Capacity makes coordination pay.]\label{find:coordination}\normalfont
Table~\ref{tab:c1_policies} compares the policies across four capacity environments. Panel~A reports mean seasonal recovery and inspections per season, and Panel~B reports the paired advantage of the joint policy over each alternative. The nonbinding environment has no quotas, whereas per-period quotas for full-price resale, discounted resale, and donation are $(4,7,5)$ in the baseline, $(2,9,5)$ under the full-price bottleneck, and $(6,5,5)$ under the discount bottleneck. When quotas do not bind, the simple itemwise rule is optimal; when they bind, the value of inspecting a garment depends on the scarce slots it frees or claims for other garments, so the joint policy outperforms the itemwise policy.

\begin{table} 
\centering
\small
\setlength{\tabcolsep}{4pt}
\renewcommand{\arraystretch}{1.15}
\caption{Policy Performance by Capacity Environment. Recovery is the mean value recovered per season (MU), net of inspection costs; inspections is the mean number of garments inspected per season. Quotas are the per-period slots for full-price resale, discounted resale, and donation. Perfect information observes every grade at no cost and serves as an upper bound. Bold marks the best policy other than perfect information. Panel~B reports the joint policy's recovery minus that of each other policy, with 95\% confidence half-widths; $^{\dagger}$ marks differences not significant at the 5\% level. All results are over 200 test seasons.}
\label{tab:c1_policies}\label{tab:c1_contrasts}
\resizebox{\linewidth}{!}{%
\begin{tabular}{@{}l*{4}{cc}@{}}
\toprule
 & \multicolumn{2}{c}{Nonbinding} & \multicolumn{2}{c}{Baseline} & \multicolumn{2}{c}{Full-price bottleneck} & \multicolumn{2}{c}{Discount bottleneck}\\
\textit{Quotas} & \multicolumn{2}{c}{\textit{none}} & \multicolumn{2}{c}{$(4,7,5)$} & \multicolumn{2}{c}{$(2,9,5)$} & \multicolumn{2}{c}{$(6,5,5)$}\\
\cmidrule(lr){2-3}\cmidrule(lr){4-5}\cmidrule(lr){6-7}\cmidrule(l){8-9}
Policy & Recovery & Inspections & Recovery & Inspections & Recovery & Inspections & Recovery & Inspections\\
\midrule
\multicolumn{9}{@{}l}{\textbf{A.} Recovery (MU per season) and inspections per season}\\[2pt]
\quad No inspection & 7080.5 & -- & 5139.7 & -- & 5008.5 & -- & 5246.4 & --\\
\quad Itemwise & \textbf{7142.1} & 43.0 & 5154.0 & 43.0 & 5015.8 & 43.0 & 5266.8 & 43.0\\
\quad Joint (greedy) & 7134.9 & 44.8 & \textbf{5250.8} & 46.0 & 5095.3 & 44.5 & 5379.9 & 47.3\\
\quad Joint & 7134.9 & 44.8 & 5250.1 & 46.1 & \textbf{5096.2} & 44.5 & \textbf{5380.5} & 47.3\\
\quad \textit{Perfect information} & \textit{7398.6} & -- & \textit{5556.7} & -- & \textit{5387.9} & -- & \textit{5714.4} & --\\
\addlinespace[6pt]
\multicolumn{9}{@{}l}{\textbf{B.} Advantage of the joint policy (MU per season): mean $\pm$ 95\% half-width}\\[2pt]
\quad versus no inspection & \multicolumn{2}{c}{54.4 $\pm$ 3.9} & \multicolumn{2}{c}{110.5 $\pm$ 8.4} & \multicolumn{2}{c}{87.7 $\pm$ 7.7} & \multicolumn{2}{c}{134.1 $\pm$ 8.9}\\
\quad versus itemwise & \multicolumn{2}{c}{$-$7.2 $\pm$ 2.1} & \multicolumn{2}{c}{96.1 $\pm$ 7.6} & \multicolumn{2}{c}{80.4 $\pm$ 6.9} & \multicolumn{2}{c}{113.7 $\pm$ 8.9}\\
\quad versus joint (greedy) & \multicolumn{2}{c}{0.0 $\pm$ 0.0$^{\dagger}$} & \multicolumn{2}{c}{$-$0.7 $\pm$ 0.9$^{\dagger}$} & \multicolumn{2}{c}{0.8 $\pm$ 0.9$^{\dagger}$} & \multicolumn{2}{c}{0.6 $\pm$ 0.6$^{\dagger}$}\\
\bottomrule
\end{tabular}}
\end{table}

As we observe in Panel~A, without quotas the stand-alone ranking is exact because garments do not compete for slots, so the itemwise policy achieves the highest recovery. Once quotas bind, the ranking reverses, and the joint policy achieves higher recovery than the itemwise policy in every environment. Across the three binding environments, the joint policy exceeds the recovery of the itemwise policy by 1.6\% (full-price bottleneck) to 2.2\% (discount bottleneck), and its gain over no inspection is 6.6 (discount bottleneck) to 12.0 (full-price bottleneck) times that of the itemwise policy. Because both policies inspect a similar number of garments (43.0--47.3 per season), the gain comes from \emph{which} garments are inspected rather than \emph{how many}; for congested recovery channels, better targeting is thus more valuable than a larger inspection budget.

Panel~B confirms this pattern. Under nonbinding quotas, the joint policy trails the itemwise policy by $7.2\pm2.1$~MU per season, because sampling error in its scenario-based evaluation leads it to inspect 1.8 more garments per season without a corresponding gain. Under binding quotas, it significantly outperforms the itemwise policy by 80.4--113.7~MU per season. The joint policy is statistically indistinguishable from its greedy variant in every environment, so its value stems from evaluating inspection sets against the full allocation rather than from the local search, and the simpler greedy variant can be used without loss.

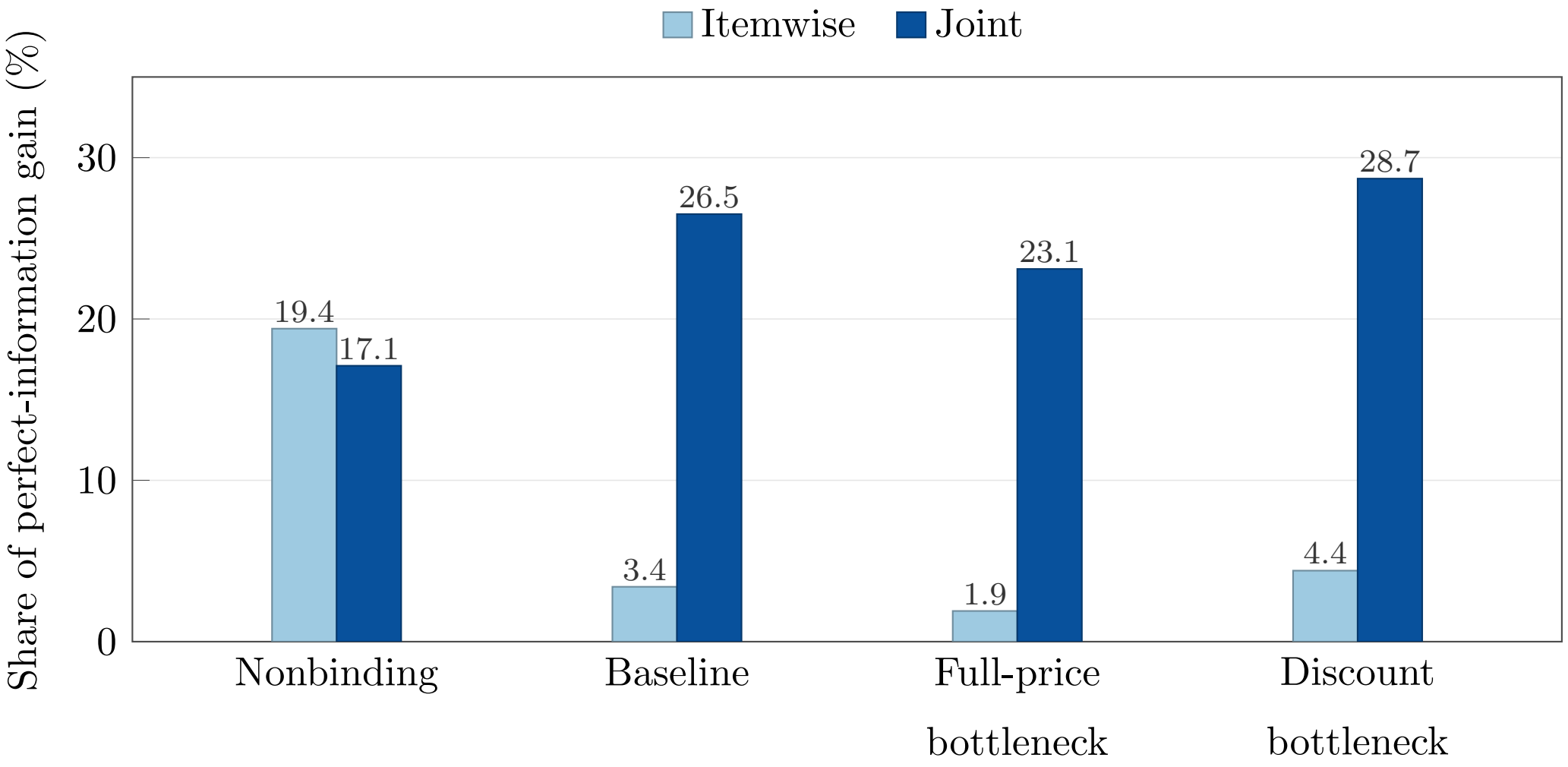
\begin{figure}[htbp]
\centering
\definecolor{cItem}{RGB}{158,202,225}
\definecolor{cJoint}{RGB}{8,81,156}
\begin{tikzpicture}
\begin{axis}[
  ybar=0pt, width=0.85\linewidth, height=6.5cm,
  bar width=16pt, enlarge x limits=0.2,
  ymin=0, ymax=35, ytick={0,10,20,30},
  ylabel={Share of perfect-information gain (\%)},
  symbolic x coords={Nonbinding,Baseline,Full-price bottleneck,Discount bottleneck},
  xtick=data, x tick label style={font=\small, align=center, text width=2.4cm},
  tick label style={font=\small}, label style={font=\small},
  axis line style={black!70}, tick style={black!70}, tick align=inside,
  xtick pos=bottom, ytick pos=left, major x tick style={draw=none},
  ymajorgrids, grid style={black!10, line width=0.3pt},
  legend style={at={(0.5,1.03)}, anchor=south, legend columns=2, draw=none, font=\small,
    /tikz/every even column/.append style={column sep=8pt}},
  legend image code/.code={\draw[#1] (0cm,-0.1cm) rectangle (0.25cm,0.12cm);},
  nodes near coords, every node near coord/.append style={font=\scriptsize, text=black!80, anchor=south, inner sep=1.5pt,
    /pgf/number format/.cd, fixed, fixed zerofill, precision=1},
]
\addplot[fill=cItem, draw=cItem!70!black, line width=0.4pt] coordinates {(Nonbinding,19.4) (Baseline,3.4) (Full-price bottleneck,1.9) (Discount bottleneck,4.4)};
\addplot[fill=cJoint, draw=cJoint!70!black, line width=0.4pt] coordinates {(Nonbinding,17.1) (Baseline,26.5) (Full-price bottleneck,23.1) (Discount bottleneck,28.7)};
\legend{Itemwise, Joint}
\end{axis}
\end{tikzpicture}
\caption{Share of the Perfect-Information Gain Captured by Each Policy. Each bar shows how much of the recovery gain that perfect information achieves over no inspection the policy attains, in percent. Higher bars mean the policy's inspections recover more of the value that full knowledge of garment condition would provide. Values are computed from the mean seasonal recovery in Table~\ref{tab:c1_policies}.}
\label{fig:c1_capture}
\end{figure}

To assess how much of the attainable value each policy captures, Figure~\ref{fig:c1_capture} reports each policy's gain over no inspection as a share of the gain under perfect information,
\[
\text{Share}_p=100\times\frac{\bar{Z}_p-\bar{Z}_{\text{NI}}}{\bar{Z}_{\text{PI}}-\bar{Z}_{\text{NI}}},
\]
where $\bar{Z}_p$, $\bar{Z}_{\text{NI}}$, and $\bar{Z}_{\text{PI}}$ denote the mean seasonal recovery under policy $p$, no inspection, and perfect information. Under nonbinding quotas, the two policies capture similar shares (19.4\% and 17.1\%), consistent with the absence of a coordination benefit. Under binding quotas, the itemwise policy captures only 1.9--4.4\% of this gain, compared with 23.1--28.7\% for the joint policy. Even the best deployable policy captures less than 30\% of the perfect-information gain, because inspection is costly and limited to five garments per period.
\end{finding}

\begin{finding}[Coordination targets the garments that compete for scarce slots.]\label{find:mechanism}\normalfont
Table~\ref{tab:c1_batch_match} reports how often each policy sends a garment to the same channel as perfect information, overall and by condition grade. Under binding quotas, the joint policy gets more of the valuable garments right, whereas the itemwise policy gets more of the low-grade garments right, whose misallocation costs little.

\begin{table} 
\centering
\small
\setlength{\tabcolsep}{4pt}
\renewcommand{\arraystretch}{1.15}
\caption{Agreement with Perfect Information. Share of garments (\%) sent to the same channel as under perfect information, overall and by condition grade. A garment counts as matched if perfect information sends a garment of the same grade in the same batch to the same channel. Quotas are the per-period slots for full-price resale, discounted resale, and donation. Bold marks the highest share in each row and environment; 200 test seasons.}
\label{tab:c1_batch_match}
\resizebox{\linewidth}{!}{%
\begin{tabular}{@{}l*{12}{c}@{}}
\toprule
 & \multicolumn{3}{c}{Nonbinding} & \multicolumn{3}{c}{Baseline} & \multicolumn{3}{c}{Full-price bottleneck} & \multicolumn{3}{c}{Discount bottleneck}\\
\textit{Quotas} & \multicolumn{3}{c}{\textit{none}} & \multicolumn{3}{c}{$(4,7,5)$} & \multicolumn{3}{c}{$(2,9,5)$} & \multicolumn{3}{c}{$(6,5,5)$}\\
\cmidrule(lr){2-4}\cmidrule(lr){5-7}\cmidrule(lr){8-10}\cmidrule(l){11-13}
Condition grade & \shortstack{No\\inspection} & Itemwise & Joint & \shortstack{No\\inspection} & Itemwise & Joint & \shortstack{No\\inspection} & Itemwise & Joint & \shortstack{No\\inspection} & Itemwise & Joint\\
\midrule
All garments & 69.5 & \textbf{82.0} & 81.7 & 68.9 & 76.9 & \textbf{78.0} & 69.8 & 77.6 & \textbf{78.5} & 67.5 & 75.7 & \textbf{77.0}\\
\midrule
Unworn       & 91.0 & 93.2 & \textbf{93.4} & 81.9 & 82.9 & \textbf{88.4} & 83.0 & 83.9 & \textbf{89.0} & 80.2 & 81.5 & \textbf{87.4}\\
Sound        & 82.2 & \textbf{88.5} & 88.3 & 63.8 & 68.0 & \textbf{74.8} & 66.0 & 69.8 & \textbf{76.0} & 61.1 & 65.7 & \textbf{73.0}\\
Lightly worn & 69.1 & 75.7 & \textbf{76.6} & 68.8 & 75.0 & \textbf{77.6} & 68.6 & 74.7 & \textbf{77.4} & 68.1 & 74.4 & \textbf{77.1}\\
Damaged      & 10.8 & \textbf{53.0} & 50.0 & 66.5 & \textbf{81.6} & 78.8 & 66.0 & \textbf{81.2} & 78.9 & 66.7 & \textbf{81.9} & 78.4\\
Unusable     & 0.0  & \textbf{55.7} & 53.4 & 0.0  & \textbf{55.7} & 15.4 & 0.0  & \textbf{55.7} & 15.9 & 0.0  & \textbf{55.7} & 15.0\\
\bottomrule
\end{tabular}}
\end{table}

Inspection raises overall agreement from 67.5--69.8\% under no inspection to 75.7--82.0\%. Without quotas, the itemwise policy agrees slightly more often (82.0\% versus 81.7\%); under binding quotas, the joint policy does (77.0--78.5\% versus 75.7--77.6\%). The difference comes from the high grades: the joint policy matches 87.4--89.0\% of unworn and 73.0--76.0\% of sound garments, compared with 81.5--83.9\% and 65.7--69.8\% under the itemwise policy. For these garments, the channel decides who receives a full-price or discounted-resale slot, so each correct assignment is worth up to about 20--35~MU early in the season (See Table~\ref{tab:cs_economics}).

For damaged and unusable garments, the pattern reverses: the itemwise policy matches 81.2--81.9\% and 55.7\%, compared with 78.4--78.9\% and 15.0--15.9\% under the joint policy. The itemwise ranking ignores capacity and assumes that any garment found to be good can be resold. It therefore favors uncertain garments, such as those with a reported defect, which mostly turn out to be damaged or unusable; it inspects 44.7\% and 55.7\% of these grades (See Table~\ref{tab:c1_destinations}). Routing them correctly, however, gains only 1--2~MU per garment, no more than the inspection cost. When quotas bind, the joint policy recognizes that a good result for such a garment cannot be used, because its resale slot goes to a better candidate, and inspects unusable garments in only about 15\% of cases, compared with 53.4\% without quotas. The itemwise policy thus gets more garments right, whereas the joint policy gets the valuable ones right; the value of coordination in Observation~\ref{find:coordination} comes from where inspection is directed, not from how much.

This also affects measured circularity. Without inspection, 24.9\% of unusable garments are donated and none are disposed of (See Table~\ref{tab:c1_destinations}); because donation counts as reuse, they inflate the reuse share without generating value. A retailer that inspects may therefore report lower reuse and higher disposal despite achieving higher recovery.
\end{finding}

\begin{finding}[Scarcity, not cost, drives coordination.]\label{find:operating_conditions}\normalfont
Figure~\ref{fig:coordination} varies three conditions: recovery capacity ($\chi$), the informativeness of pre-inspection signals ($\eta$), and inspection cost ($c^{\mathrm{ins}}$). Panel~(a) shows the gain of the itemwise policy over no inspection, Panel~(b) the gain of the joint policy over no inspection, and Panel~(c) the difference between the two, which is the value of coordination. Inspection cost and signal informativeness determine how much inspection is worth, whereas capacity scarcity determines whether inspection must be coordinated. Detailed values are reported in Table~\ref{tab:core_coordination} (Appendix~\ref{sec:ec_coordination}).

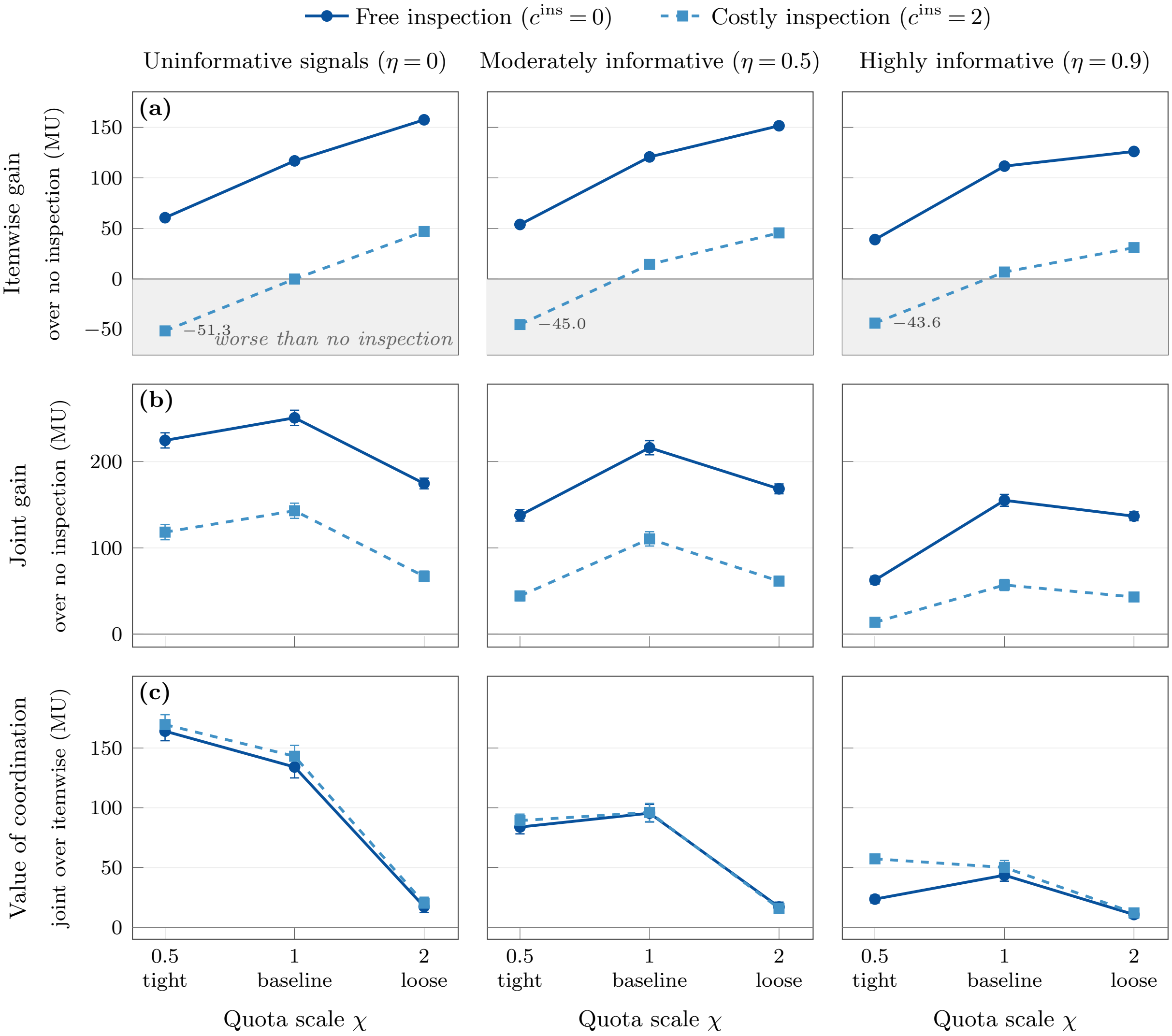
\begin{figure}[htbp]
\centering
\pgfplotstableread{
x    w0     g0    h0   d0    e0   w2     g2    h2   d2    e2
0.5  60.6   224.7 8.8  164.1 8.0  -51.3  118.3 8.8  169.6 8.3
1    116.8  250.9 8.8  134.1 9.1  0.0    143.1 8.8  143.1 9.1
2    157.4  174.7 6.2  17.3  4.9  46.9   67.1  6.1  20.2  5.0
}\etaA
\pgfplotstableread{
x    w0     g0    h0   d0    e0   w2     g2    h2   d2    e2
0.5  53.9   137.8 6.7  83.9  5.7  -45.0  44.3  5.7  89.3  5.4
1    120.7  216.2 8.2  95.5  7.4  14.4   110.5 8.3  96.1  7.6
2    151.5  168.5 5.7  17.0  4.1  45.6   61.5  5.6  15.9  4.1
}\etaB
\pgfplotstableread{
x    w0     g0    h0   d0    e0   w2     g2    h2   d2    e2
0.5  39.0   62.6  4.6  23.6  3.2  -43.6  13.7  3.4  57.3  3.5
1    111.6  155.2 6.9  43.6  5.0  6.9    57.0  6.4  50.1  5.8
2    126.1  136.8 5.2  10.7  3.1  31.0   43.1  4.7  12.1  3.1
}\etaC
\definecolor{cFree}{RGB}{8,81,156}
\definecolor{cCost}{RGB}{66,146,198}
\tikzset{
  c0/.style={cFree, line width=1.1pt, mark=*, mark size=1.7pt},
  c2/.style={cCost, line width=1.1pt, dashed, mark=square*, mark size=1.6pt, mark options={solid}},
  plab/.style={anchor=north west, font=\footnotesize\bfseries, inner sep=2pt},
  vlab/.style={font=\tiny, text=black!75, anchor=west}}
\pgfplotsset{eb/.style={error bars/.cd, y dir=both, y explicit,
  error bar style={line width=0.5pt, solid}, error mark options={rotate=90, mark size=1.8pt, line width=0.5pt}}}
\begin{tikzpicture}[font=\footnotesize]
\begin{groupplot}[
  group style={group size=3 by 3, horizontal sep=4mm, vertical sep=4mm,
               xlabels at=edge bottom, xticklabels at=edge bottom,
               ylabels at=edge left, yticklabels at=edge left},
  scale only axis, width=0.27\linewidth, height=3.6cm,
  xmode=log, log basis x=2, xmin=0.42, xmax=2.4,
  xtick={0.5,1,2}, xticklabels={{0.5\\tight},{1\\baseline},{2\\loose}}, xticklabel style={align=center},
  xlabel={Quota scale $\chi$},
  tick label style={font=\scriptsize}, label style={font=\footnotesize},
  ylabel style={align=center},
  title style={font=\footnotesize, yshift=-1mm},
  axis line style={black!70}, tick style={black!70}, tick align=inside,
  xtick pos=bottom, ytick pos=left,
  ymajorgrids, grid style={black!8, line width=0.3pt},
]
\nextgroupplot[title={Uninformative signals ($\eta=0$)}, ylabel={Itemwise gain\\{\scriptsize over no inspection (MU)}}, ymin=-75, ymax=185, ytick={-50,0,50,100,150}]
\fill[black!6] (axis cs:0.42,-75) rectangle (axis cs:2.4,0);
\draw[black!50, thin] (axis cs:0.42,0) -- (axis cs:2.4,0);
\addplot[c0] table[x=x, y=w0] {\etaA};
\addplot[c2] table[x=x, y=w2] {\etaA};
\node[plab] at (rel axis cs:0,1) {(a)};
\node[font=\scriptsize\itshape, text=black!60, anchor=south east, inner sep=2pt] at (rel axis cs:1,0) {worse than no inspection};
\node[vlab] at (axis cs:0.52,-51.3) {$-51.3$};
\nextgroupplot[title={Moderately informative ($\eta=0.5$)}, ymin=-75, ymax=185, ytick={-50,0,50,100,150}]
\fill[black!6] (axis cs:0.42,-75) rectangle (axis cs:2.4,0);
\draw[black!50, thin] (axis cs:0.42,0) -- (axis cs:2.4,0);
\addplot[c0] table[x=x, y=w0] {\etaB};
\addplot[c2] table[x=x, y=w2] {\etaB};
\node[vlab] at (axis cs:0.52,-45.0) {$-45.0$};
\nextgroupplot[title={Highly informative ($\eta=0.9$)}, ymin=-75, ymax=185, ytick={-50,0,50,100,150},
  legend to name=coordleg, legend columns=2,
  legend style={draw=none, font=\footnotesize, /tikz/every even column/.append style={column sep=16pt}}]
\fill[black!6] (axis cs:0.42,-75) rectangle (axis cs:2.4,0);
\draw[black!50, thin] (axis cs:0.42,0) -- (axis cs:2.4,0);
\addplot[c0] table[x=x, y=w0] {\etaC};
\addlegendentry{Free inspection ($c^{\mathrm{ins}}=0$)}
\addplot[c2] table[x=x, y=w2] {\etaC};
\addlegendentry{Costly inspection ($c^{\mathrm{ins}}=2$)}
\node[vlab] at (axis cs:0.52,-43.6) {$-43.6$};
\nextgroupplot[ylabel={Joint gain\\{\scriptsize over no inspection (MU)}}, ymin=-15, ymax=290, ytick={0,100,200}]
\draw[black!50, thin] (axis cs:0.42,0) -- (axis cs:2.4,0);
\addplot[c0, eb] table[x=x, y=g0, y error=h0] {\etaA};
\addplot[c2, eb] table[x=x, y=g2, y error=h2] {\etaA};
\node[plab] at (rel axis cs:0,1) {(b)};
\nextgroupplot[ymin=-15, ymax=290, ytick={0,100,200}]
\draw[black!50, thin] (axis cs:0.42,0) -- (axis cs:2.4,0);
\addplot[c0, eb] table[x=x, y=g0, y error=h0] {\etaB};
\addplot[c2, eb] table[x=x, y=g2, y error=h2] {\etaB};
\nextgroupplot[ymin=-15, ymax=290, ytick={0,100,200}]
\draw[black!50, thin] (axis cs:0.42,0) -- (axis cs:2.4,0);
\addplot[c0, eb] table[x=x, y=g0, y error=h0] {\etaC};
\addplot[c2, eb] table[x=x, y=g2, y error=h2] {\etaC};
\nextgroupplot[ylabel={Value of coordination\\{\scriptsize joint over itemwise (MU)}}, ymin=-10, ymax=210, ytick={0,50,100,150}]
\draw[black!50, thin] (axis cs:0.42,0) -- (axis cs:2.4,0);
\addplot[c0, eb] table[x=x, y=d0, y error=e0] {\etaA};
\addplot[c2, eb] table[x=x, y=d2, y error=e2] {\etaA};
\node[plab] at (rel axis cs:0,1) {(c)};
\nextgroupplot[ymin=-10, ymax=210, ytick={0,50,100,150}]
\draw[black!50, thin] (axis cs:0.42,0) -- (axis cs:2.4,0);
\addplot[c0, eb] table[x=x, y=d0, y error=e0] {\etaB};
\addplot[c2, eb] table[x=x, y=d2, y error=e2] {\etaB};
\nextgroupplot[ymin=-10, ymax=210, ytick={0,50,100,150}]
\draw[black!50, thin] (axis cs:0.42,0) -- (axis cs:2.4,0);
\addplot[c0, eb] table[x=x, y=d0, y error=e0] {\etaC};
\addplot[c2, eb] table[x=x, y=d2, y error=e2] {\etaC};
\end{groupplot}
\node[anchor=south] at ([yshift=6mm]group c2r1.north) {\pgfplotslegendfromname{coordleg}};
\end{tikzpicture}
\caption{Value of Inspection and of Coordination across Operating Conditions. Each panel shows a difference in recovery (MU per season) as the quota scale $\chi$ varies (columns: signal informativeness $\eta$). Row~(a): itemwise policy minus no inspection; the shaded area marks a loss from inspecting. Row~(b): joint policy minus no inspection. Row~(c): joint minus itemwise, the value of coordination. Quotas for full-price resale, discounted resale, and donation are $(2,3,2)$ at $\chi=0.5$, $(4,7,5)$ at $\chi=1$, and $(8,14,10)$ at $\chi=2$. Bars are 95\% confidence intervals; row~(a) equals (b) minus (c). Results for $c^{\mathrm{ins}}=8$ are within $\pm1.3$~MU of zero and omitted.}
\label{fig:coordination}
\end{figure}

\emph{Inspection cost.} A higher cost lowers the value of inspection under every combination of capacity and signal informativeness: in Panels~(a) and~(b), the costly-inspection line lies below the free-inspection line throughout, because each inspection must recover its cost. At $c^{\mathrm{ins}}=8$, the joint policy inspects at most 1.8 garments per season and all differences are within $\pm1.3$~MU of zero, so we omit this cost level from the figure.

\emph{Uncoordinated inspection can lose value (Panel~(a)).} When capacity is tight and inspection is costly ($\chi=0.5$, $c^{\mathrm{ins}}=2$), the itemwise policy earns 43.6--51.3~MU less than no inspection. It inspects garments as if every good one could be resold, but with only two full-price and three discounted-resale slots per period, most of what it learns cannot be used. Even with free inspection, its gain is only 39.0--60.6~MU under tight capacity, compared with 126.1--157.4~MU under loose capacity, which is too small to cover an inspection cost of 2~MU.

\emph{Coordinated inspection always adds value (Panel~(b)).} The joint policy gains over no inspection in every cell with $c^{\mathrm{ins}}\in\{0,2\}$, because it inspects only garments whose result can be acted on. Its gain falls as signals become more informative, since the records already reveal more of each garment's condition: at $\chi=1$ and $c^{\mathrm{ins}}=2$, it drops from 143.1 to 110.5 and 57.0~MU as $\eta$ rises from 0 to 0.5 and 0.9. The gain is largest at baseline capacity. Under tight capacity, few slots are available to act on what inspection reveals; under loose capacity, most garments already reach a good channel without inspection, so there is less to correct.

\emph{Coordination matters most when capacity is scarce (Panel~(c)).} The joint policy's advantage over the itemwise policy reaches 169.6~MU under tight capacity but only 10.7--20.2~MU under loose capacity. Under tight capacity, this advantage is also larger when inspection is costly: with free inspection, both policies use all inspection capacity and differ only in which garments they inspect, whereas with costly inspection the joint policy also skips inspections whose results cannot be used, while the itemwise policy still pays for them.
\end{finding}

\subsection{Value of Inspection over the Selling Season}\label{sec:cs_timing}\label{sec:value_inspection}
We next examine how the value of inspection evolves as resale values erode over the selling season, why inspection eventually ceases, and how the destinations of returned garments shift as it does. To separate the passage of time from value erosion, we use two controls: the first holds resale values at their period-1 levels, and the second, with free inspection ($c^{\mathrm{ins}}=0$), sets donation and recycling gross values to zero in the final period (terminal control).

\begin{finding}[Erosion, not time, ends inspection.]\label{find:seasonal}\normalfont
Figure~\ref{fig:seasonal} tracks the value of inspection over the selling season. Panel~(a) reports $M_t^{\max}$, the largest amount that perfect condition information about a single garment can be worth in period~$t$, maximized over all grade distributions when every channel is available and capacity is not priced ($\lambda=0$). If $M_t^{\max}\le c^{\mathrm{ins}}$, no garment is worth inspecting. Panels~(b) and~(c) report the joint policy's inspections and its gain over no inspection per period. The results show that inspection ceases when eroding recovery values leave condition information unable to change the preferred recovery channel, not because the season is ending. The detailed values of Figure~\ref{fig:seasonal} are reported in Table~\ref{tab:c2_periods} (Appendix~\ref{sec:ec_seasonal}).

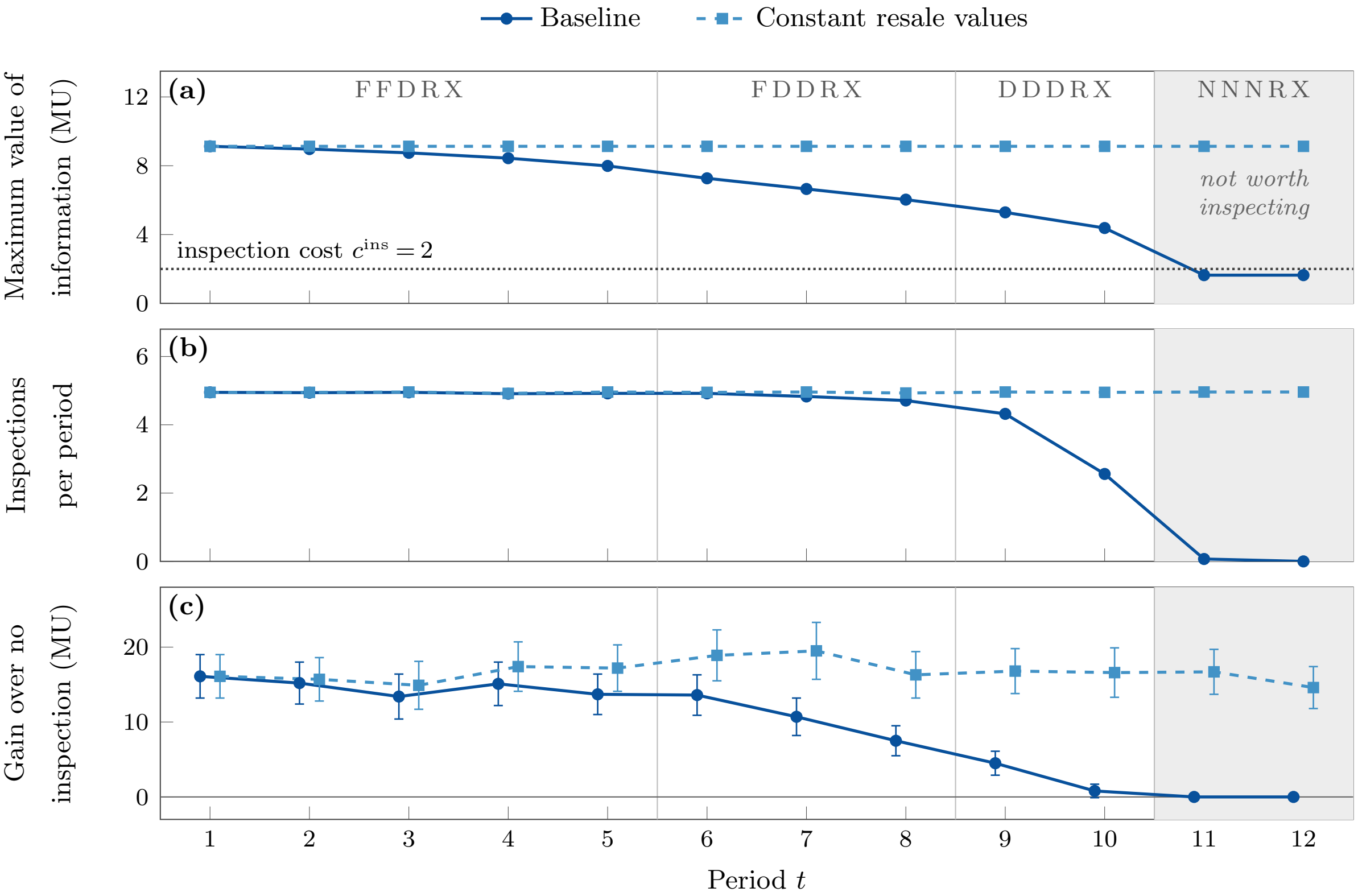
\begin{figure}[htbp]
\centering
\pgfplotstableread{
t  M     insB  gB    hB   insC  gC    hC
1  9.13  4.95  16.1  2.9  4.95  16.1  2.9
2  8.97  4.94  15.2  2.8  4.95  15.7  2.9
3  8.75  4.95  13.4  3.0  4.96  14.9  3.2
4  8.44  4.91  15.1  2.9  4.92  17.4  3.3
5  7.99  4.92  13.7  2.7  4.96  17.2  3.1
6  7.27  4.92  13.6  2.7  4.95  18.9  3.4
7  6.65  4.83  10.7  2.5  4.96  19.5  3.8
8  6.03  4.71  7.5   2.0  4.93  16.3  3.1
9  5.29  4.32  4.5   1.6  4.96  16.8  3.0
10 4.38  2.56  0.8   0.9  4.95  16.6  3.3
11 1.64  0.07  0.0   0.1  4.96  16.7  3.0
12 1.64  0.00  0.0   0.0  4.96  14.6  2.8
}\seasontab
\definecolor{cA}{RGB}{8,81,156}
\definecolor{cB}{RGB}{66,146,198}
\tikzset{
  sbase/.style={cA, line width=1pt, mark=*, mark size=1.5pt},
  sconst/.style={cB, line width=1pt, dashed, mark=square*, mark size=1.4pt, mark options={solid}},
  plab/.style={anchor=north west, font=\footnotesize\bfseries, inner sep=2pt},
  rlab/.style={font=\scriptsize, text=black!65, anchor=south}}
\pgfplotsset{sebar/.style={error bars/.cd, y dir=both, y explicit,
  error bar style={line width=0.5pt, solid}, error mark options={rotate=90, mark size=1.5pt, line width=0.5pt}}}
\begin{tikzpicture}[font=\footnotesize]
\begin{groupplot}[
  group style={group size=1 by 3, vertical sep=3mm,
               xlabels at=edge bottom, xticklabels at=edge bottom},
  scale only axis, width=0.84\linewidth, height=2.7cm,
  xmin=0.5, xmax=12.5, xtick={1,...,12}, xlabel={Period $t$},
  tick label style={font=\scriptsize}, label style={font=\footnotesize},
  ylabel style={align=center, font=\footnotesize, at={(axis description cs:-0.06,0.5)}, anchor=south},
  axis line style={black!70}, tick style={black!70}, tick align=inside,
  xtick pos=bottom, ytick pos=left,
  set layers,
  execute at begin axis={
    \begin{pgfonlayer}{axis background}
    \fill[black!7] (axis cs:10.5,\pgfkeysvalueof{/pgfplots/ymin}) rectangle (axis cs:12.5,\pgfkeysvalueof{/pgfplots/ymax});
    \draw[black!25, thin] (axis cs:5.5,\pgfkeysvalueof{/pgfplots/ymin}) -- (axis cs:5.5,\pgfkeysvalueof{/pgfplots/ymax});
    \draw[black!25, thin] (axis cs:8.5,\pgfkeysvalueof{/pgfplots/ymin}) -- (axis cs:8.5,\pgfkeysvalueof{/pgfplots/ymax});
    \draw[black!25, thin] (axis cs:10.5,\pgfkeysvalueof{/pgfplots/ymin}) -- (axis cs:10.5,\pgfkeysvalueof{/pgfplots/ymax});
    \end{pgfonlayer}},
]
\nextgroupplot[ylabel={Maximum value of\\information (MU)}, ymin=0, ymax=13.5, ytick={0,4,8,12},
  legend to name=seasonleg, legend columns=2,
  legend style={draw=none, font=\footnotesize, /tikz/every even column/.append style={column sep=16pt}}]
\addplot[sbase]  table[x=t, y=M] {\seasontab};
\addlegendentry{Baseline}
\addplot[sconst] coordinates {(1,9.13) (2,9.13) (3,9.13) (4,9.13) (5,9.13) (6,9.13) (7,9.13) (8,9.13) (9,9.13) (10,9.13) (11,9.13) (12,9.13)};
\addlegendentry{Constant resale values}
\draw[black!75, densely dotted, line width=0.8pt] (axis cs:0.5,2) -- (axis cs:12.5,2);
\node[anchor=south west, font=\scriptsize, inner sep=2pt] at (axis cs:0.6,2) {inspection cost $c^{\mathrm{ins}}=2$};
\node[plab] at (rel axis cs:0,1) {(a)};
\node[rlab] at (axis cs:3,11.3)    {F\,F\,D\,R\,X};
\node[rlab] at (axis cs:7,11.3)    {F\,D\,D\,R\,X};
\node[rlab] at (axis cs:9.5,11.3)  {D\,D\,D\,R\,X};
\node[rlab] at (axis cs:11.5,11.3) {N\,N\,N\,R\,X};
\node[font=\scriptsize\itshape, text=black!60, align=center, anchor=south] at (axis cs:11.5,4.2) {not worth\\inspecting};
\nextgroupplot[ylabel={Inspections\\per period}, ymin=0, ymax=6.8, ytick={0,2,4,6}]
\addplot[sbase]  table[x=t, y=insB] {\seasontab};
\addplot[sconst] table[x=t, y=insC] {\seasontab};
\node[plab] at (rel axis cs:0,1) {(b)};
\nextgroupplot[ylabel={Gain over no\\inspection (MU)}, ymin=-3, ymax=28, ytick={0,10,20}]
\draw[black!60, thin] (axis cs:0.5,0) -- (axis cs:12.5,0);
\addplot[sbase, sebar]  table[x expr=\thisrow{t}-0.1, y=gB, y error=hB] {\seasontab};
\addplot[sconst, sebar] table[x expr=\thisrow{t}+0.1, y=gC, y error=hC] {\seasontab};
\node[plab] at (rel axis cs:0,1) {(c)};
\end{groupplot}
\node[anchor=south] at ([yshift=2mm]group c1r1.north) {\pgfplotslegendfromname{seasonleg}};
\end{tikzpicture}
\caption{Value of Inspection over the Selling Season. Panel~(a) shows $M_t^{\max}$, the most that knowing one garment's condition can be worth in period~$t$, taken over all possible condition forecasts when every channel is available and capacity is unlimited; no garment is worth inspecting when $M_t^{\max}$ falls below the inspection cost (dotted line, shaded periods). The letters above give the best channel for grades 1 to 5 in order (F full-price resale, D discounted resale, N donation, R recycling, X disposal), and thin vertical lines mark where this assignment changes. Panels~(b) and~(c) show the joint policy's inspections per period and its gain in recovery over no inspection (MU per period, with 95\% confidence intervals). The baseline is compared with a control in which resale values stay at their period-1 levels. All results are over the 200 test seasons of Table~\ref{tab:c1_policies}; detailed values are in Table~\ref{tab:c2_periods}.}
\label{fig:seasonal}
\end{figure}

As we observe in Panel~(a), $M_t^{\max}$ falls from 9.13~MU in period~1 to 4.38~MU in period~10 and drops below the inspection cost in periods~11--12 (1.64~MU), once full-price and discounted resale are no longer the best channel for any grade (shaded region). The joint policy follows this decline closely: it inspects close to its capacity of five garments per period through period~8, but its inspections fall to 4.32 in period~9 and 2.56 in period~10 and essentially disappear in the shaded periods (Panel~(b)). Its gain over no inspection declines accordingly, from $16.1\pm2.9$~MU per period in period~1 to $4.5\pm1.6$~MU in period~9, and is indistinguishable from zero from period~10 onward (Panel~(c)).

Two controls show that this decline is driven by value erosion rather than by the passage of time. First, when resale values are held at their period-1 levels, the joint policy inspects about five garments in every period and gains 14.6--19.5~MU per period, including at the end of the season. Second, the disappearance of resale alone does not remove the value of inspection. With free inspection, the joint policy still inspects five garments in period~12 and gains $2.1\pm0.4$~MU, because donation, recycling, and disposal remain valued differently across grades. Only when these remaining differences are also removed (terminal control) does $M_{12}^{\max}$ fall to zero and inspection disappear (Panel~A of Table~\ref{tab:c2_periods} in Appendix~\ref{sec:ec_seasonal}). Inspection therefore stops when condition information can no longer change the preferred recovery action.
\end{finding}

\begin{finding}[Garments leave resale abruptly once its capacity is no longer scarce.]\label{find:switch}\normalfont
Figure~\ref{fig:c1_seasonal} shows how channel values, capacity prices, and recovered value evolve over the season in the baseline. Panels~(a) and~(b) give the net value of an unworn and a lightly worn garment in each channel, Panel~(c) the capacity price of each quota-limited channel, and Panel~(d) the value the joint policy recovers in each channel. Although resale values erode steadily, garments do not leave resale gradually: the resale quotas stay full as long as a resale slot is worth more than the next-best channel, and garments then move to donation and recycling within one or two periods. Detailed values are reported in Table~\ref{tab:c1_seasonal} (Appendix~\ref{sec:ec_destinations}).

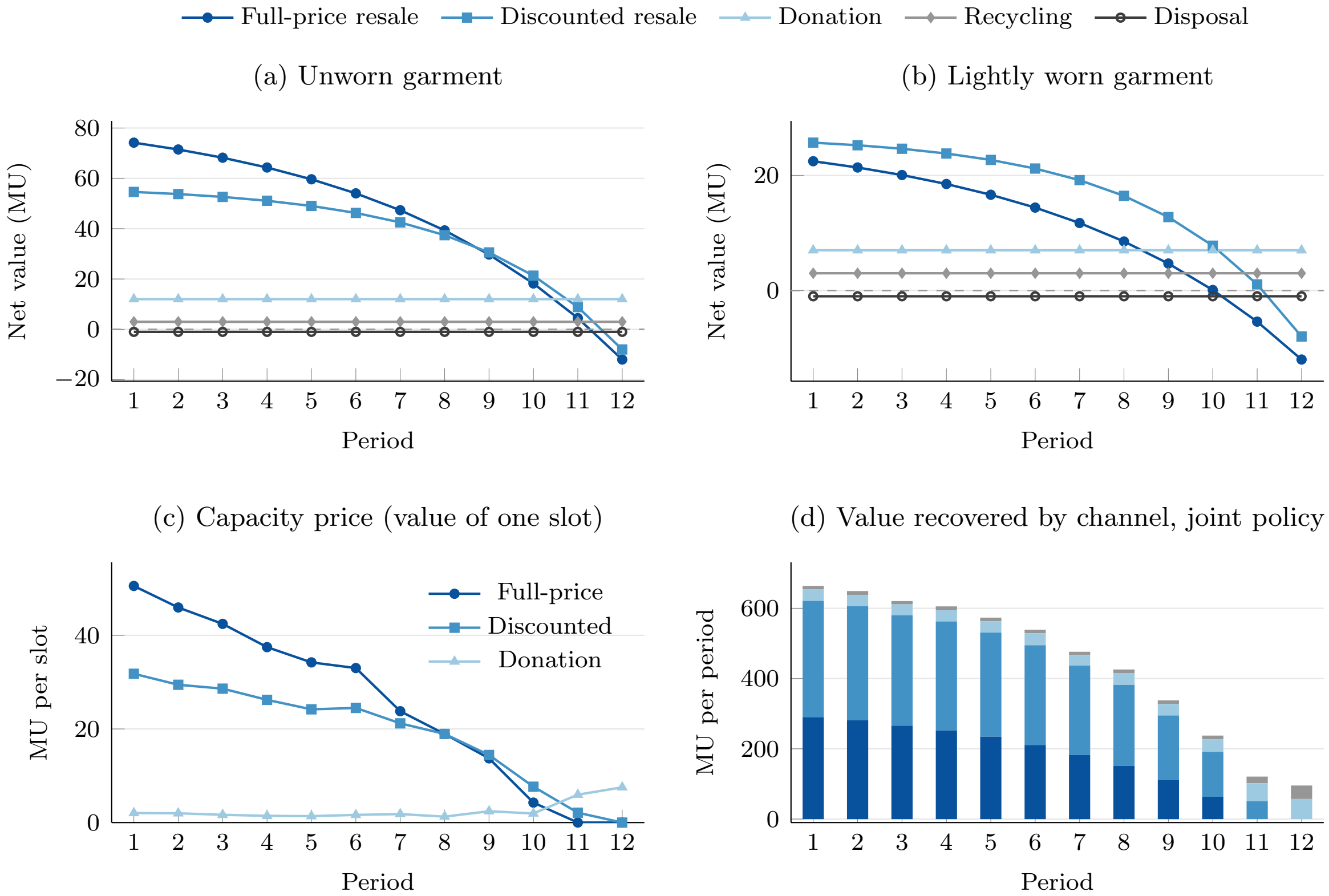
\begin{figure}
\centering
\definecolor{ch1}{RGB}{8,81,156}
\definecolor{ch2}{RGB}{66,146,198}
\definecolor{ch3}{RGB}{158,202,225}
\definecolor{ch4}{RGB}{150,150,150}
\definecolor{ch5}{RGB}{60,60,60}
\begin{tikzpicture}[font=\footnotesize]
\begin{groupplot}[
  group style={group size=2 by 2, horizontal sep=17mm, vertical sep=21mm},
  width=0.47\linewidth, height=4.6cm, xmin=0.5, xmax=12.5, xtick={1,...,12}, xlabel={Period},
  axis x line*=bottom, axis y line*=left, ymajorgrids, grid style={gray!20},
  tick label style={font=\scriptsize}, label style={font=\scriptsize},
  every axis plot/.append style={line width=0.8pt, mark size=1.3pt},
  legend style={draw=none, font=\scriptsize, fill=none},
]
\nextgroupplot[title={(a) Unworn garment}, title style={font=\footnotesize}, ylabel={Net value (MU)}, legend to name=chleg, legend columns=5, legend style={/tikz/every even column/.append style={column sep=5pt}}]
\addplot[ch1, mark=*] coordinates {(1,74.19) (2,71.47) (3,68.21) (4,64.31) (5,59.63) (6,54.04) (7,47.34) (8,39.32) (9,29.73) (10,18.23) (11,4.47) (12,-12.00)};
\addplot[ch2, mark=square*] coordinates {(1,54.60) (2,53.76) (3,52.63) (4,51.10) (5,49.04) (6,46.26) (7,42.50) (8,37.42) (9,30.57) (10,21.33) (11,8.85) (12,-8.00)};
\addplot[ch3, mark=triangle*] coordinates {(1,12.00) (2,12.00) (3,12.00) (4,12.00) (5,12.00) (6,12.00) (7,12.00) (8,12.00) (9,12.00) (10,12.00) (11,12.00) (12,12.00)};
\addplot[ch4, mark=diamond*] coordinates {(1,3.00) (2,3.00) (3,3.00) (4,3.00) (5,3.00) (6,3.00) (7,3.00) (8,3.00) (9,3.00) (10,3.00) (11,3.00) (12,3.00)};
\addplot[ch5, mark=o] coordinates {(1,-1.00) (2,-1.00) (3,-1.00) (4,-1.00) (5,-1.00) (6,-1.00) (7,-1.00) (8,-1.00) (9,-1.00) (10,-1.00) (11,-1.00) (12,-1.00)};
\addplot[black!40, dashed, line width=0.5pt, forget plot] coordinates {(0.5,0) (12.5,0)};
\legend{Full-price resale, Discounted resale, Donation, Recycling, Disposal}
\nextgroupplot[title={(b) Lightly worn garment}, title style={font=\footnotesize}, ylabel={Net value (MU)}]
\addplot[ch1, mark=*] coordinates {(1,22.48) (2,21.39) (3,20.08) (4,18.52) (5,16.65) (6,14.42) (7,11.74) (8,8.53) (9,4.69) (10,0.09) (11,-5.41) (12,-12.00)};
\addplot[ch2, mark=square*] coordinates {(1,25.71) (2,25.26) (3,24.65) (4,23.82) (5,22.71) (6,21.21) (7,19.19) (8,16.46) (9,12.77) (10,7.79) (11,1.07) (12,-8.00)};
\addplot[ch3, mark=triangle*] coordinates {(1,7.00) (2,7.00) (3,7.00) (4,7.00) (5,7.00) (6,7.00) (7,7.00) (8,7.00) (9,7.00) (10,7.00) (11,7.00) (12,7.00)};
\addplot[ch4, mark=diamond*] coordinates {(1,3.00) (2,3.00) (3,3.00) (4,3.00) (5,3.00) (6,3.00) (7,3.00) (8,3.00) (9,3.00) (10,3.00) (11,3.00) (12,3.00)};
\addplot[ch5, mark=o] coordinates {(1,-1.00) (2,-1.00) (3,-1.00) (4,-1.00) (5,-1.00) (6,-1.00) (7,-1.00) (8,-1.00) (9,-1.00) (10,-1.00) (11,-1.00) (12,-1.00)};
\addplot[black!40, dashed, line width=0.5pt, forget plot] coordinates {(0.5,0) (12.5,0)};
\nextgroupplot[title={(c) Capacity price (value of one slot)}, title style={font=\footnotesize}, ylabel={MU per slot}, ymin=0, legend pos=north east]
\addplot[ch1, mark=*] coordinates {(1,50.55) (2,45.95) (3,42.45) (4,37.48) (5,34.22) (6,33.01) (7,23.79) (8,18.93) (9,13.72) (10,4.26) (11,0.00) (12,0.00)};
\addplot[ch2, mark=square*] coordinates {(1,31.79) (2,29.44) (3,28.61) (4,26.22) (5,24.19) (6,24.49) (7,21.20) (8,18.93) (9,14.44) (10,7.66) (11,2.11) (12,0.00)};
\addplot[ch3, mark=triangle*] coordinates {(1,2.04) (2,1.98) (3,1.66) (4,1.43) (5,1.37) (6,1.64) (7,1.81) (8,1.27) (9,2.42) (10,1.94) (11,5.96) (12,7.53)};
\legend{Full-price, Discounted, Donation}
\nextgroupplot[title={(d) Value recovered by channel, joint policy}, title style={font=\footnotesize}, ylabel={MU per period}, ybar stacked, /pgf/bar width=7pt, ymin=-10]
\addplot[fill=ch1, draw=none] coordinates {(1,290.20) (2,280.97) (3,265.88) (4,252.27) (5,234.51) (6,210.83) (7,182.50) (8,151.47) (9,111.39) (10,63.52) (11,0.06) (12,0.00)};
\addplot[fill=ch2, draw=none] coordinates {(1,330.88) (2,325.19) (3,314.33) (4,310.37) (5,296.27) (6,283.98) (7,254.24) (8,230.35) (9,183.55) (10,127.84) (11,50.71) (12,0.00)};
\addplot[fill=ch3, draw=none] coordinates {(1,32.56) (2,31.95) (3,30.98) (4,31.68) (5,32.24) (6,34.23) (7,30.69) (8,33.92) (9,32.88) (10,35.31) (11,51.18) (12,57.15)};
\addplot[fill=ch4, draw=none] coordinates {(1,9.95) (2,11.03) (3,9.40) (4,11.12) (5,10.37) (6,9.93) (7,8.83) (8,10.04) (9,9.95) (10,10.95) (11,18.93) (12,38.30)};
\addplot[fill=ch5, draw=none] coordinates {(1,-0.28) (2,-0.29) (3,-0.27) (4,-0.20) (5,-0.23) (6,-0.23) (7,-0.38) (8,-0.23) (9,-0.24) (10,-0.17) (11,-0.01) (12,0.00)};
\end{groupplot}
\node[anchor=south] at ([yshift=8mm]$(group c1r1.north)!0.5!(group c2r1.north)$) {\pgfplotslegendfromname{chleg}};
\end{tikzpicture}
\caption{Value Erosion over the Season in the Baseline. Panels~(a) and~(b) show the net value of an unworn and a lightly worn garment in each channel, $v_{t,k}(q)=\delta_k(\tau_t)V_k(q)-c_k$, where $V_k(q)$ and $c_k$ are the gross value and processing cost in Table~\ref{tab:cs_economics}, and $\delta_k(\tau_t)=1-e^{-\beta_k\tau_t}$ is the share of resale value retained with $\tau_t=12-t$ periods of selling life left ($\delta_k\equiv1$ for donation, recycling, and disposal). Panel~(c) shows the capacity price $\lambda^*_k$, the value of one additional slot in each quota-limited channel; a price of zero means the quota is no longer scarce. Panel~(d) shows the mean value recovered per period in each channel under the joint policy, before inspection costs. Panels~(c) and~(d) are averages over the 200 test seasons of Table~\ref{tab:c1_policies}; detailed values are in Table~\ref{tab:c1_seasonal}.}
\label{fig:c1_seasonal}
\end{figure}

Each value in Panels~(a) and~(b) is computed from Table~\ref{tab:cs_economics} as the remaining share of the gross resale value minus the processing cost. Because the processing cost is paid even when little selling life remains, resale values decline toward zero and become negative at the end of the season, reaching $-12$ and $-8$~MU in period~12. The full-price value of an unworn garment, for example, falls from 74.2~MU in period~1 to 18.2~MU in period~10 and 4.5~MU in period~11, below its donation value of 12.0~MU. Despite this erosion, the full-price quota is filled in at least 93\% of periods through period~9, and the discounted quota in at least 95\% through period~10.

The erosion is absorbed instead by the capacity price $\lambda^*_k$, which measures how much one additional slot in channel~$k$ is worth: it is the price on the channel's quota that gives the tightest upper bound~\eqref{eq:sa_upper_bound}, and it is zero when the quota no longer limits the allocation. As Panel~(c) shows, the price of a full-price slot falls from 50.5~MU in period~1 to 4.3~MU in period~10 and zero thereafter, and that of a discounted slot from 31.8~MU to 2.1~MU in period~11 and zero in period~12. Meanwhile, donation becomes the scarce channel, and its price rises to 6.0 and 7.5~MU in the last two periods. Accordingly, resale provides 93.6\% of the value recovered by the joint policy in period~1 and 80.6\% in period~10, but only 42.0\% in period~11 and none in period~12 (Panel~(d)).

This switch coincides with the end of inspection in Observation~\ref{find:seasonal}. Condition information is most valuable while resale slots are scarce, because it decides which garments claim them; once a resale slot is worth no more than its alternative, knowing a garment's grade rarely changes where it is sent. The speed of erosion sets the timing of the switch: with lower resale values (decay scale $\times0.5$), garments leave full-price resale one period earlier, and with higher values ($\times2$), one period later (Figure~\ref{fig:eb_decay_timing} in Appendix~\ref{sec:ec_destinations}). In practice, a retailer can use capacity prices to plan the season, keeping resale capacity full while its price is positive and securing donation and recycling capacity for the last periods, when the value recovered through recycling rises from about 10~MU to 38~MU per period. Appendix~\ref{sec:ec_destinations} also reports where garments of each grade are sent under each policy (Table~\ref{tab:c1_destinations} and Figure~\ref{fig:c1_destinations}).
\end{finding}

\subsection{Value of Inspection When the Condition Signal Is Ignored}\label{sec:cs_forecast}

We examine how the information contained in condition forecasts affects which garments are inspected and the value obtained from inspection. We vary the signal informativeness $\eta$ from 0 to 1 in steps of 0.1 and cross it with $\chi\in\{0.5,1,2\}$, with $c^{\mathrm{ins}}=2$. We compare the true posterior, which combines the return reason with the condition signal, with the reason-only forecast F1, which is calibrated but discards the signal. Because F1 ignores the signal, its probabilities and decisions do not depend on $\eta$, and at $\eta=0$ the two forecasts coincide.

\begin{finding}[Inspection substitutes for the condition signal, but only partially.]\label{find:forecast}\normalfont
Table~\ref{tab:d1_forecasts} reports how many garments the joint policy inspects under the true posterior and how much net recovery is lost when the policy plans with the reason-only forecast instead. Figure~\ref{fig:forecast_offset} shows how much of that loss inspection offsets. The loss from ignoring the signal grows with its informativeness, and inspection recovers a substantial part of it when capacity is tight, because inspected grades supply the information that the forecast discards. Detailed values are reported in Tables~\ref{tab:ec_forecasts_loss} and~\ref{tab:ec_forecasts} (See Appendix~\ref{sec:ec_forecasts}).

\begin{table} 
\centering
\footnotesize
\setlength{\tabcolsep}{3pt}
\renewcommand{\arraystretch}{1.1}
\caption{Inspections and Loss of the Reason-Only Forecast. The reason-only forecast (F1) uses the return reason but ignores the condition signal; its loss is the reduction in the joint policy's seasonal net recovery relative to planning with the true posterior, reported as mean $\pm$ 95\% half-width ($^{\dagger}$: interval includes zero). Because it ignores the signal, its inspections per season (48.0, 48.4, 46.9) do not depend on $\eta$; at $\eta=0$ it coincides with the true posterior. Capacity scale: Tight $\chi=0.5$, Baseline $\chi=1$, Loose $\chi=2$. All cells use $c^{\mathrm{ins}}=2$ and the same 200 test seasons.}
\label{tab:d1_forecasts}
\begin{tabular*}{\linewidth}{@{\extracolsep{\fill}}c ccc ccc@{}}
\toprule
 & \multicolumn{3}{c}{True posterior:} & \multicolumn{3}{c}{Reason-only forecast:}\\
 & \multicolumn{3}{c}{inspections per season} & \multicolumn{3}{c}{loss (MU per season)}\\
\cmidrule(lr){2-4}\cmidrule(l){5-7}
$\eta$ & Tight & Baseline & Loose & Tight & Baseline & Loose\\
\midrule
0 & 48.0 & 48.4 & 46.9 & $-$0.3\,$\pm$\,0.5$^{\dagger}$ & 0.0\,$\pm$\,0.1$^{\dagger}$ & 0.0\,$\pm$\,0.0$^{\dagger}$\\
0.1 & 47.5 & 48.2 & 46.7 & 11.9\,$\pm$\,5.8 & 16.9\,$\pm$\,5.5 & 10.3\,$\pm$\,4.3\\
0.2 & 46.5 & 47.9 & 46.7 & 24.4\,$\pm$\,6.0 & 34.1\,$\pm$\,6.3 & 22.0\,$\pm$\,5.1\\
0.3 & 43.0 & 47.4 & 46.4 & 38.3\,$\pm$\,6.6 & 61.7\,$\pm$\,7.0 & 43.1\,$\pm$\,5.6\\
0.4 & 37.5 & 46.9 & 46.1 & 55.1\,$\pm$\,6.5 & 92.3\,$\pm$\,7.4 & 65.8\,$\pm$\,5.8\\
0.5 & 30.8 & 46.1 & 45.7 & 73.7\,$\pm$\,6.9 & 122.8\,$\pm$\,7.8 & 89.5\,$\pm$\,5.6\\
0.6 & 23.6 & 45.0 & 44.9 & 93.5\,$\pm$\,6.7 & 154.1\,$\pm$\,8.3 & 114.2\,$\pm$\,5.9\\
0.7 & 16.6 & 43.2 & 42.9 & 116.3\,$\pm$\,6.8 & 186.2\,$\pm$\,8.8 & 141.2\,$\pm$\,6.6\\
0.8 & 12.8 & 40.9 & 39.7 & 137.0\,$\pm$\,6.2 & 218.4\,$\pm$\,8.7 & 171.3\,$\pm$\,6.9\\
0.9 & 9.6 & 36.7 & 35.4 & 157.5\,$\pm$\,5.9 & 255.6\,$\pm$\,8.7 & 210.1\,$\pm$\,7.2\\
1 & 6.5 & 29.3 & 27.4 & 182.4\,$\pm$\,5.8 & 302.5\,$\pm$\,9.1 & 266.6\,$\pm$\,7.3\\
\bottomrule
\end{tabular*}
\end{table}

As we observe in Table~\ref{tab:d1_forecasts}, a more informative signal allows the true posterior to resolve the condition of more garments without inspection, so the joint policy inspects fewer garments as $\eta$ increases: from 48.0 garments per season at $\eta=0$ to 6.5 at $\eta=1$ under tight capacity, and from 48.4 to 29.3 under baseline capacity. The reason-only forecast cannot exploit the signal. It keeps inspecting about 48 garments per season at every $\eta$ and allocates the remaining garments on the basis of the return reason alone. Its loss therefore increases monotonically in $\eta$ at every capacity level, from $16.9\pm5.5$~MU per season at $\eta=0.1$ to $302.5\pm9.1$~MU at $\eta=1$ under baseline capacity. Ignoring an informative signal is costly even when inspection is available.

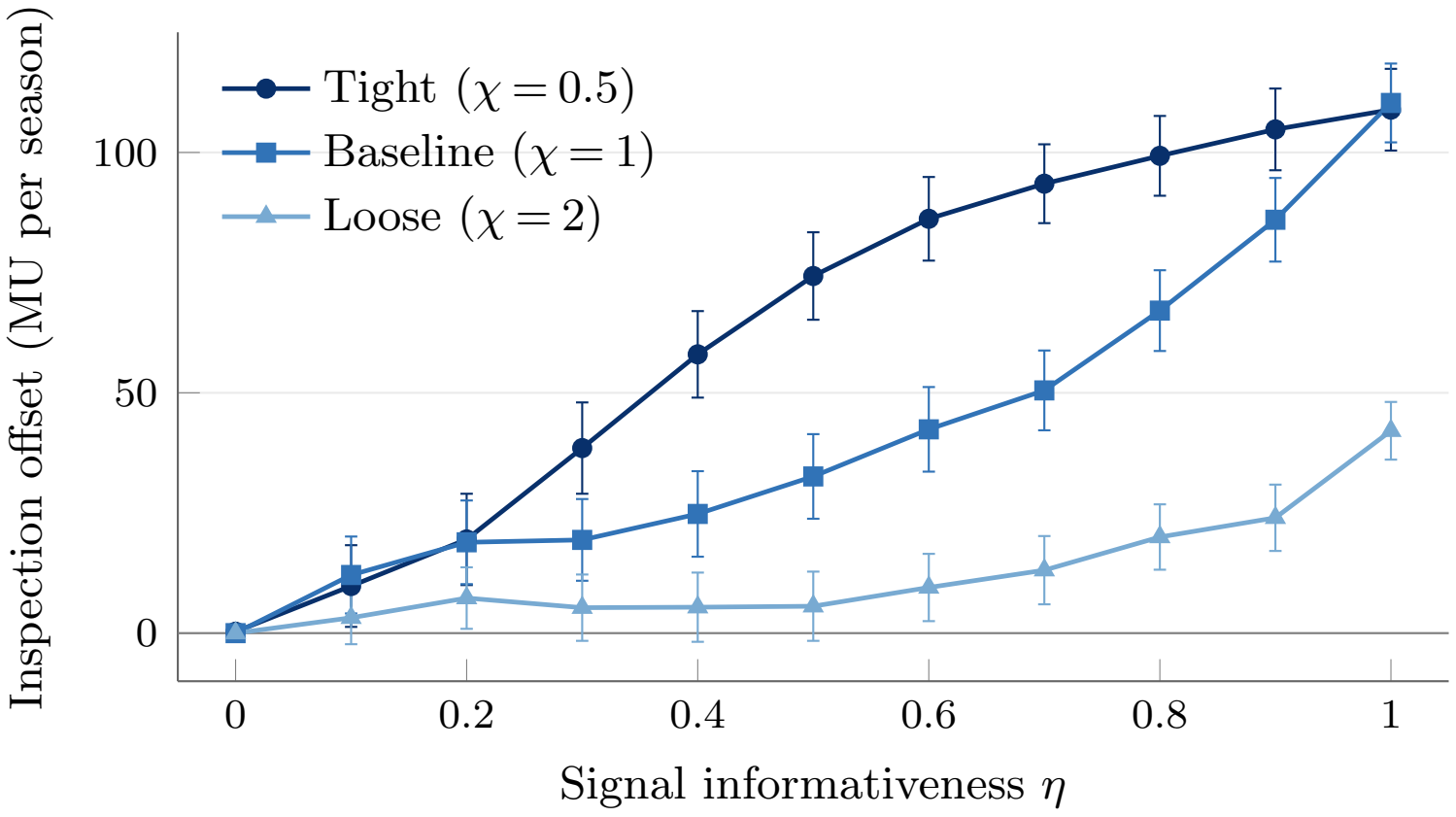
\begin{figure}
\centering
\definecolor{k1}{RGB}{8,48,107}
\definecolor{k2}{RGB}{49,115,183}
\definecolor{k3}{RGB}{120,170,210}
\begin{tikzpicture}[font=\footnotesize]
\begin{axis}[
  width=0.62\linewidth, height=6cm,
  xmin=-0.05, xmax=1.05, ymin=-10, ymax=125,
  xtick={0,0.2,0.4,0.6,0.8,1},
  xlabel={Signal informativeness $\eta$},
  ylabel={Inspection offset (MU per season)},
  tick label style={font=\scriptsize}, label style={font=\footnotesize},
  axis line style={black!60}, axis x line*=bottom, axis y line*=left,
  ymajorgrids, grid style={black!8},
  every axis plot/.append style={line width=0.9pt, mark size=1.5pt},
  error bars/error bar style={line width=0.4pt},
  error bars/error mark options={rotate=90, mark size=1.2pt},
  legend style={draw=none, font=\footnotesize, at={(0.02,0.98)}, anchor=north west, fill=none},
  legend cell align=left]
\draw[black!50] (axis cs:-0.05,0) -- (axis cs:1.05,0);
\addplot[k1, mark=*, error bars/.cd, y dir=both, y explicit] coordinates {(0,0.3) +- (0,0.5) (0.1,9.8) +- (0,8.5) (0.2,19.5) +- (0,9.5) (0.3,38.5) +- (0,9.5) (0.4,58.0) +- (0,9.0) (0.5,74.3) +- (0,9.1) (0.6,86.2) +- (0,8.7) (0.7,93.5) +- (0,8.2) (0.8,99.3) +- (0,8.3) (0.9,104.8) +- (0,8.5) (1,108.9) +- (0,8.5)};
\addlegendentry{Tight ($\chi=0.5$)}
\addplot[k2, mark=square*, error bars/.cd, y dir=both, y explicit] coordinates {(0,0.0) +- (0,0.1) (0.1,12.1) +- (0,8.0) (0.2,18.9) +- (0,8.7) (0.3,19.4) +- (0,8.5) (0.4,24.8) +- (0,8.9) (0.5,32.6) +- (0,8.8) (0.6,42.4) +- (0,8.8) (0.7,50.5) +- (0,8.3) (0.8,67.1) +- (0,8.4) (0.9,86.0) +- (0,8.7) (1,110.3) +- (0,8.2)};
\addlegendentry{Baseline ($\chi=1$)}
\addplot[k3, mark=triangle*, error bars/.cd, y dir=both, y explicit] coordinates {(0,0.0) +- (0,0.0) (0.1,3.2) +- (0,5.5) (0.2,7.3) +- (0,6.4) (0.3,5.3) +- (0,6.9) (0.4,5.4) +- (0,7.2) (0.5,5.6) +- (0,7.2) (0.6,9.5) +- (0,7.0) (0.7,13.1) +- (0,7.1) (0.8,20.0) +- (0,6.8) (0.9,24.0) +- (0,6.9) (1,42.1) +- (0,6.0)};
\addlegendentry{Loose ($\chi=2$)}
\end{axis}
\end{tikzpicture}
\caption{Inspection Offset of the Reason-Only Forecast across Signal Informativeness. Each point is the loss of the reason-only forecast without inspection minus its loss under the joint policy (MU per season), with 95\% confidence intervals; positive values mean that inspection reduces the loss from ignoring the condition signal. At $\eta=0$ the reason-only forecast coincides with the true posterior. Values are reported in Table~\ref{tab:ec_forecasts_loss}, Panel~A. All results are over the same 200 test seasons.}
\label{fig:forecast_offset}
\end{figure}

Figure~\ref{fig:forecast_offset} shows that inspection reduces this loss; the underlying values are reported in Table~\ref{tab:ec_forecasts_loss}, Panel~A (Appendix~\ref{sec:ec_forecasts}). The offset, defined as the loss without inspection minus the loss under the joint policy, is positive at every $\eta>0$ and every capacity level, and it is significant in 26 of the 30 cells. By construction, the offset also equals the value of inspection under the reason-only forecast minus that under the true posterior (Table~\ref{tab:voi_data}). As $\eta$ increases, the signal already reveals much of what inspection would reveal, so inspection is worth less to the true posterior but retains its full value to a policy that ignores the signal. The offset is largest when capacity binds. At $\eta=0.5$, inspection recovers about half of the loss under tight capacity ($74.3\pm9.1$ of $148.0\pm10.8$~MU), about one fifth under baseline capacity ($32.6\pm8.8$ of $155.3\pm9.6$~MU), and an insignificant $5.6\pm7.2$~MU under loose capacity, where inspection matters less (Table~\ref{tab:ec_forecasts_loss}, Panel~A). Exact planning on small batches, free of sampling and search error, confirms that inspection reduces the reason-only loss under tight and baseline capacity, whereas under loose and nonbinding capacity it reduces the loss only when the signal is strong (Table~\ref{tab:a4_forecasts}, Appendix~\ref{sec:ec_quality}). Inspection can therefore substitute for a missing condition signal, but only partially: even under tight capacity, the joint policy with the reason-only forecast still loses $182.4\pm5.8$~MU per season at $\eta=1$ (Table~\ref{tab:d1_forecasts}). When an informative signal is available, incorporating it into the forecast is worth more than relying on inspection to compensate for its absence. Appendix~\ref{sec:cs_direction} shows that small forecast errors that differ only in direction leave the joint policy's net recovery essentially unchanged, whereas the itemwise policy loses more from optimistic than from pessimistic errors when capacity binds (Table~\ref{tab:d2_directions} and Figure~\ref{fig:d2_directions}).
\end{finding}

\subsection{Solution Quality}\label{sec:cs_quality}
Finally, we assess Algorithm~\ref{alg:saa_search} on 900 small batches that can be solved exactly and on 120 normal-size test batches (Appendix~\ref{sec:ec_quality}). On the small batches, the joint policy loses only 0.6--1.0\% of the value of inspection when quotas bind and selects an optimal inspection set in 71--88\% of them, whereas the itemwise policy loses 92.8--239.8\% of this value and almost never selects an optimal set (Table~\ref{tab:a4_quality}, Panel~A, and Figure~\ref{fig:a4_quality}). Under loose and nonbinding quotas, the joint policy's relative loss rises to about 9.5\%, but this amounts to only about 0.3~MU per batch because the value of inspection itself is small. When exact set values replace the scenario estimates, the search recovers an optimal set in all 900 batches, so the remaining loss stems from sampling error rather than from the search, and the greedy variant performs within 0.1 percentage points of the full search. On the normal-size batches, the gap between the upper bound~\eqref{eq:sa_upper_bound} and the joint policy's estimated value is 7.9--12.9~MU per batch under binding quotas, at most 2.5\% of the bound (Table~\ref{tab:a4_quality}, Panel~B). The results are also insensitive to the search settings: raising the limit from 400 to 800 evaluated sets changes no selected set, and doubling the number of scenarios from 512 to 1024 improves the value by only $0.16\pm0.10$~MU per batch while raising runtime from 1.40 to 2.04~s (Figure~\ref{fig:a4_search}). Exact planning on small batches also confirms the forecast results of Observation~\ref{find:forecast} without sampling or search error (Table~\ref{tab:a4_forecasts}).

\section{Conclusions}\label{sec:conclusions}

This paper studies which returned garments a fashion retailer should inspect and how the entire batch should then be allocated across recovery channels when capacity is limited, resale values erode, and condition forecasts are imperfect. We formulate a stochastic program in each period, solve the allocation exactly as a minimum-cost flow, and select inspection sets by sample average approximation with local search. A capacity-price upper bound provides a benchmark for assessing solution quality.

Three insights emerge. First, when recovery capacity is scarce, inspection priorities must reflect the allocation opportunities of the entire batch. Inspecting one garment can change the destination of another that is never inspected, so ranking garments by their stand-alone value of information captures little of the attainable gain and can perform worse than not inspecting. Second, seasonal value erosion reduces the economic benefit of condition information, eventually making inspection unprofitable at a positive inspection cost. Inspection can remain valuable after resale opportunities disappear if knowing condition still improves allocation among donation, recycling, and disposal. Third, inspection partly compensates for forecasts that ignore informative condition signals, particularly when capacity is tight, but does not eliminate the resulting recovery loss.

These findings suggest that retailers should coordinate inspection with available recovery capacity and adjust inspection effort as channel values change over the season. In our experiments, the greedy joint policy achieves essentially the same recovery as the full search, offering a simpler implementation. Capacity prices also indicate when resale capacity ceases to be scarce and when donation capacity becomes more valuable. Finally, in the baseline experiments, coordinated inspection reduces the share of unusable garments sent to donation and increases the share sent to disposal while improving overall net recovery. Because destination-based reuse measures count garments routed to donation regardless of their usability, these measures alone can misrepresent policy performance.

Several directions remain open. Incorporating disposal or reuse targets into the optimization would reveal their economic cost and their effect on inspection incentives. Estimating condition distributions and signal likelihoods from return records matched to verified grades would strengthen the empirical basis of the analysis. Noisy inspection would require treating inspection outcomes as additional signals, while correlated garment conditions could allow one inspection to inform decisions about other returns. Allowing garments to be held across periods would further connect inspection and allocation decisions through future recovery opportunities.

\color{black}
\section*{Author Contributions Statement}
All authors contributed to the conception and design of the study, the analysis and interpretation of the results, and the drafting and critical revision of the manuscript. All authors approved the final version to be published and agree to be accountable for all aspects of the work.

\section*{Data Availability Statement}
The data that support the findings of this study are available from the corresponding author, Siamak Naderi, upon reasonable request.

\section*{Declaration of Generative AI Use}

During the preparation of this work, the authors used Claude (Anthropic) to review the flow of writing. After using this tool, the authors reviewed and edited the content as needed and take full responsibility for the content of the published article.
\newpage
\bibliographystyle{ormsv080}
\bibliography{Ref}
%
%
%

\clearpage

\setcounter{section}{0}
\setcounter{subsection}{0}
\setcounter{table}{0}
\setcounter{figure}{0}
\setcounter{finding}{0}
\setcounter{proposition}{0}
\setcounter{algorithm}{0}
\setcounter{equation}{0}
\setcounter{page}{1}

\renewcommand{\thetable}{EC \arabic{table}}
\renewcommand{\thefigure}{EC \arabic{figure}}
\renewcommand{\thesubsection}{EC \arabic{subsection}}
\renewcommand{\thefinding}{EC \arabic{finding}}
\renewcommand{\theproposition}{EC \arabic{proposition}}
\renewcommand{\thealgorithm}{EC \arabic{algorithm}}
\renewcommand{\theequation}{EC \arabic{equation}}

\renewcommand{\topfraction}{0.95}
\renewcommand{\bottomfraction}{0.9}
\renewcommand{\textfraction}{0.05}
\renewcommand{\floatpagefraction}{0.8}
\setcounter{topnumber}{3}
\setcounter{bottomnumber}{2}
\setcounter{totalnumber}{5}

\begin{center}
{\Large Online Appendices for:
``The Value of Inspecting Fashion Returns:
Scarce Capacity, Seasonality, and Imperfect Forecasts''\par}
\medskip
Khosroparviz Naderivarandi, Amin Ahmadi Digehsara, Milad Elyasi, Siamak Naderi
\end{center}

\section*{Appendices}

These appendices support the computational study in Section~\ref{sec:computational_study}; each one extends a specific result of the main text. Appendix~\ref{sec:ec_notation} summarizes the notation of Section~\ref{sec:problem}. Appendices~\ref{sec:ec_capacity}--\ref{sec:ec_destinations} complement the capacity and seasonal results: capacity use and capacity prices by environment (Observation~\ref{find:mechanism}), the value of inspection and coordination across operating conditions (Observation~\ref{find:operating_conditions}), the value of inspection period by period (Observation~\ref{find:seasonal}), and the destinations of returned garments over the season (Observation~\ref{find:switch}). Appendices~\ref{sec:ec_forecasts} and~\ref{sec:cs_direction} extend the forecast study of Observation~\ref{find:forecast}, reporting forecast quality, the loss from ignoring the condition signal, and the effect of the direction of forecast errors. Appendix~\ref{sec:ec_quality} assesses the solution quality and computational performance of Algorithm~\ref{alg:saa_search} against exact optima and upper bounds. Unless stated otherwise, all results use the baseline of Table~\ref{tab:cs_parameters} and the same 200 test seasons.
\subsection{\texorpdfstring{\textsc{Notation}
(Section~\ref{sec:problem})}{Notation}}
\label{sec:ec_notation}

Table~\ref{tab:notation} summarizes the notation used in the problem
formulation of Section~\ref{sec:problem}.

\begin{table}
\centering
\small
\caption{List of notations for the problem formulation in Section~\ref{sec:problem}. }
\begin{tabular}{l >{\raggedright}p{12cm}}
\hline
Symbol & \multicolumn{1}{c}{Description} \tabularnewline
\hline
\multicolumn{2}{l}{\textbf{Sets and indices}} \tabularnewline
$t,\ T$ & : Period index and number of periods in the selling season, \tabularnewline
$\mathcal{R}_t$ & : Batch of returned garments in period $t$, indexed by $r$, with $N_t=|\mathcal{R}_t|$, \tabularnewline
$\mathcal{Q}$ & : Set of condition grades $\{1,\ldots,Q\}$, ordered from best to worst, indexed by $q$, \tabularnewline
$\Delta(\mathcal{Q})$ & : Set of probability distributions over $\mathcal{Q}$, \tabularnewline
$\mathcal{K}$ & : Set of recovery channels, indexed by $k$, \tabularnewline
$\mathcal{Y}_t(I,q_{t,I})$ & : Set of feasible assignments given inspection set $I$ and observed grades $q_{t,I}$, \tabularnewline
\addlinespace
\multicolumn{2}{l}{\textbf{Arrivals, condition, and information}} \tabularnewline
$\Lambda_t$ & : Expected number of arrivals in period $t$, \tabularnewline
$q_{tr}$ & : Unobserved condition grade of garment $r$ in period $t$, \tabularnewline
$q_{t,I}$ & : Vector of grades revealed by inspecting set $I$, \tabularnewline
$\mathcal{F}_t^0$ & : Information available before inspection in period $t$, \tabularnewline
$p_{tr}(q)$ & : True posterior probability that garment $r$ has grade $q$, \tabularnewline
$\widetilde p_{tr}^{\,I,q_{t,I}}(q)$ & : Post-inspection grade distribution of garment $r$, \tabularnewline
$a,\ w_{ta}$ & : Reported return reason and its frequency in period $t$, \tabularnewline
$M_{taq}$ & : Probability of grade $q$ given reason $a$ in period $t$ (reason--grade matrix $M_t$), \tabularnewline
$\pi_t(q)$ & : Prior probability of grade $q$ in period $t$, \tabularnewline
$s,\ L_t(s\mid q,a)$ & : Remaining observed record and its likelihood given grade $q$ and reason $a$, \tabularnewline
\addlinespace
\multicolumn{2}{l}{\textbf{Forecasts}} \tabularnewline
$\hat p_{tr}(q)$ & : Forecast of $p_{tr}(q)$ used by an implemented policy, \tabularnewline
$m_t(z)$ & : Grade distribution among garments receiving forecast $z$ in period $t$, \tabularnewline
$\epsilon_{\mathrm{post},t},\ \epsilon_{\mathrm{cal},t}$ & : Posterior error and calibration error of the forecast in period $t$, \tabularnewline
\addlinespace
\multicolumn{2}{l}{\textbf{Capacities, costs, and values}} \tabularnewline
$x_{t,k}$ & : Capacity of channel $k$ in period $t$, \tabularnewline
$g_t$ & : Inspection capacity in period $t$, \tabularnewline
$c^{\mathrm{ins}}$ & : Cost per inspection, \tabularnewline
$c_k$ & : Processing cost of channel $k$, \tabularnewline
$V_k(q)$ & : Base gross recovery value of a grade-$q$ garment in channel $k$, \tabularnewline
$\delta_k(\tau)$ & : Value retention factor of channel $k$ with remaining selling life $\tau$, \tabularnewline
$\tau_t$ & : Remaining selling life in period $t$, \tabularnewline
$\ell$ & : Processing lag (in periods), \tabularnewline
$v_{t,k}(q)$ & : Net recovery value of a grade-$q$ garment in channel $k$ in period $t$, \tabularnewline
$b_{tr,k}$ & : Eligibility mask indicating whether channel $k$ is permitted for garment $r$, \tabularnewline
\addlinespace
\multicolumn{2}{l}{\textbf{Decision variables}} \tabularnewline
$I_t$ & : Set of garments selected for inspection in period $t$ ($I$ denotes a generic candidate set), \tabularnewline
$y_{tr,k}$ & : Binary variable indicating assignment of garment $r$ to channel $k$ in period $t$, \tabularnewline
\addlinespace
\multicolumn{2}{l}{\textbf{Value functions}} \tabularnewline
$H_t(I,q_{t,I};\mathcal{F}_t^0)$ & : Optimal recovery value after the outcome $q_{t,I}$ of inspection set $I$ is observed, \tabularnewline
$J_t(\mathcal{F}_t^0)$ & : Optimal expected net recovery value of the period-$t$ batch. \tabularnewline
\hline
\end{tabular}
\label{tab:notation}
\end{table}

\subsection{\texorpdfstring{\textsc{Capacity Use and Capacity Prices}
(Observation~\ref{find:mechanism})}{Capacity Use and Capacity Prices}}
\label{sec:ec_capacity}

Table~\ref{tab:c1_capacity} complements
Observation~\ref{find:mechanism}. For each capacity environment of
Table~\ref{tab:c1_policies}, it reports the share of periods in which
each quota is filled and the capacity prices $\lambda^*_k$.

\begin{table}[htbp]
\centering
\small
\setlength{\tabcolsep}{5pt}
\renewcommand{\arraystretch}{1.15}
\caption{Capacity Use and Capacity Prices by Capacity Environment. Share of periods filled is the fraction of periods in which each quota is fully used, given as a range across the no-inspection, itemwise, and joint policies; a single value means all three coincide. Capacity price is the mean value of one additional slot in each channel, $\lambda^*_k$ (MU); a price of zero means the quota does not limit the allocation. Quotas are the per-period slots for full-price resale, discounted resale, and donation. All results are over the 200 test seasons of Table~\ref{tab:c1_policies}.}
\label{tab:c1_capacity}
\resizebox{\linewidth}{!}{%
\begin{tabular}{@{}l c ccc @{\hspace{14pt}} ccc@{}}
\toprule
 & & \multicolumn{3}{c}{Share of periods filled} & \multicolumn{3}{c}{Capacity price (MU)}\\
\cmidrule(lr){3-5}\cmidrule(l){6-8}
Environment & Quotas & Full-price & Discounted & Donation & Full-price & Discounted & Donation\\
\midrule
Nonbinding            & \textit{none} & 0.00       & 0.01--0.02 & 0.08       & 0.0  & 0.0  & 0.0\\
Baseline              & $(4,7,5)$     & 0.81       & 0.88--0.89 & 0.71--0.84 & 25.4 & 19.1 & 2.6\\
Full-price bottleneck & $(2,9,5)$     & 0.81--0.82 & 0.86--0.87 & 0.70--0.84 & 27.7 & 19.8 & 2.8\\
Discount bottleneck   & $(6,5,5)$     & 0.81       & 0.89--0.90 & 0.71--0.85 & 24.0 & 19.0 & 2.6\\
\bottomrule
\end{tabular}}
\end{table}

\subsection{\texorpdfstring{\textsc{Value of Coordination across Operating Conditions}
(Observation~\ref{find:operating_conditions})}{Value of Coordination across Operating Conditions}}
\label{sec:ec_coordination}

Table~\ref{tab:core_coordination} reports the values plotted in Figure~\ref{fig:coordination} (Observation~\ref{find:operating_conditions}), together with the joint policy's inspections per season and the results for inspection cost $c^{\mathrm{ins}}=8$, which are omitted from the figure. At $c^{\mathrm{ins}}=8$, the itemwise policy inspects no garments, so its recovery equals that of no inspection and the last two column groups coincide.

\begin{table}[htbp]
\centering
\small
\setlength{\tabcolsep}{4pt}
\renewcommand{\arraystretch}{1.15}
\caption{Value of Inspection and of Coordination across Operating Conditions. Each row combines a level of signal informativeness $\eta$ and an inspection cost $c^{\mathrm{ins}}$ (MU per garment), and each column a quota scale $\chi$; quotas for full-price resale, discounted resale, and donation are $(2,3,2)$ at $\chi=0.5$, $(4,7,5)$ at $\chi=1$, and $(8,14,10)$ at $\chi=2$. Inspections is the joint policy's mean number of inspected garments per season. The other entries are differences in recovery (MU per season) with 95\% confidence half-widths; positive values favor the joint policy, and $^{\dagger}$ marks differences not significant at the 5\% level. All other inputs keep their baseline values (Table~\ref{tab:cs_parameters}); the row with $\eta=0.5$ and $c^{\mathrm{ins}}=2$ at $\chi=1$ is the baseline of Table~\ref{tab:c1_policies}. All results are over 200 test seasons.}
\label{tab:core_coordination}
\resizebox{\linewidth}{!}{%
\begin{tabular}{@{}ll ccc ccc ccc@{}}
\toprule
 & & \multicolumn{3}{c}{Inspections per season} & \multicolumn{3}{c}{Joint $-$ no inspection} & \multicolumn{3}{c}{Joint $-$ itemwise}\\
\cmidrule(lr){3-5}\cmidrule(lr){6-8}\cmidrule(l){9-11}
Signal & Inspection cost & $\chi=0.5$ & $\chi=1$ & $\chi=2$ & $\chi=0.5$ & $\chi=1$ & $\chi=2$ & $\chi=0.5$ & $\chi=1$ & $\chi=2$\\
\midrule
Uninformative & Free (0)        & 60.0 & 60.0 & 60.0 & 224.7 $\pm$ 8.8 & 250.9 $\pm$ 8.8 & 174.7 $\pm$ 6.2 & 164.1 $\pm$ 8.0 & 134.1 $\pm$ 9.1 & 17.3 $\pm$ 4.9\\
($\eta=0$)    & Costly (2)      & 48.0 & 48.4 & 46.9 & 118.3 $\pm$ 8.8 & 143.1 $\pm$ 8.8 & 67.1 $\pm$ 6.1 & 169.6 $\pm$ 8.3 & 143.1 $\pm$ 9.1 & 20.2 $\pm$ 5.0\\
              & Prohibitive (8) & 0.4  & 1.8  & 0.9  & 0.7 $\pm$ 1.2$^{\dagger}$ & $-$1.3 $\pm$ 2.3$^{\dagger}$ & $-$0.5 $\pm$ 1.4$^{\dagger}$ & 0.7 $\pm$ 1.2$^{\dagger}$ & $-$1.3 $\pm$ 2.3$^{\dagger}$ & $-$0.5 $\pm$ 1.4$^{\dagger}$\\
\addlinespace[3pt]
Moderately informative & Free (0) & 60.0 & 60.0 & 60.0 & 137.8 $\pm$ 6.7 & 216.2 $\pm$ 8.2 & 168.5 $\pm$ 5.7 & 83.9 $\pm$ 5.7 & 95.5 $\pm$ 7.4 & 17.0 $\pm$ 4.1\\
($\eta=0.5$)  & Costly (2)      & 30.8 & 46.1 & 45.7 & 44.3 $\pm$ 5.7 & 110.5 $\pm$ 8.3 & 61.5 $\pm$ 5.6 & 89.3 $\pm$ 5.4 & 96.1 $\pm$ 7.6 & 15.9 $\pm$ 4.1\\
              & Prohibitive (8) & 0.2  & 1.4  & 0.5  & 0.7 $\pm$ 1.1$^{\dagger}$ & $-$1.2 $\pm$ 2.0$^{\dagger}$ & $-$0.3 $\pm$ 1.3$^{\dagger}$ & 0.7 $\pm$ 1.1$^{\dagger}$ & $-$1.2 $\pm$ 2.0$^{\dagger}$ & $-$0.3 $\pm$ 1.3$^{\dagger}$\\
\addlinespace[3pt]
Highly informative & Free (0)   & 60.0 & 60.0 & 60.0 & 62.6 $\pm$ 4.6 & 155.2 $\pm$ 6.9 & 136.8 $\pm$ 5.2 & 23.6 $\pm$ 3.2 & 43.6 $\pm$ 5.0 & 10.7 $\pm$ 3.1\\
($\eta=0.9$)  & Costly (2)      & 9.6  & 36.7 & 35.4 & 13.7 $\pm$ 3.4 & 57.0 $\pm$ 6.4 & 43.1 $\pm$ 4.7 & 57.3 $\pm$ 3.5 & 50.1 $\pm$ 5.8 & 12.1 $\pm$ 3.1\\
              & Prohibitive (8) & 0.0  & 0.6  & 0.4  & $-$0.2 $\pm$ 0.3$^{\dagger}$ & 0.5 $\pm$ 1.3$^{\dagger}$ & 0.5 $\pm$ 1.3$^{\dagger}$ & $-$0.2 $\pm$ 0.3$^{\dagger}$ & 0.5 $\pm$ 1.3$^{\dagger}$ & 0.5 $\pm$ 1.3$^{\dagger}$\\
\bottomrule
\end{tabular}}
\end{table}

\subsection{\texorpdfstring{\textsc{Value of Inspection over the Season}
(Observation~\ref{find:seasonal})}{Value of Inspection over the Season}}
\label{sec:ec_seasonal}

Table~\ref{tab:c2_periods} reports the values plotted in
Figure~\ref{fig:seasonal}
(Observation~\ref{find:seasonal}). Panel~A also includes the period-12
results with free inspection and under the terminal control.
Panel~B reports the last period with inspection in each cell of the factorial design.

\begin{table}
\centering
\small
\setlength{\tabcolsep}{4pt}
\renewcommand{\arraystretch}{1.15}
\caption{Value of Inspection over the Season and When It Stops. Panel~A reports, for each period, the best channel for grades 1 to 5 in order (F full-price resale, D discounted resale, N donation, R recycling, X disposal); $M_t^{\max}$, the most that knowing one garment's condition can be worth, with every channel available and capacity unlimited; the share of garments worth inspecting under the same assumptions; and the joint policy's inspections and gain in recovery over no inspection (MU per period), in the baseline and with resale values held at their period-1 levels. Panel~B reports the last period with at least 0.5 inspections per period on average, as predicted by the threshold $M_t^{\max}>c^{\mathrm{ins}}$ and as observed for the joint policy in each combination of signal informativeness $\eta$ and quota scale $\chi$; -- means no such period. Gains are means $\pm$ 95\% confidence half-widths; $^{\dagger}$ marks differences not significant at the 5\% level. All results are over 200 test seasons.}
\label{tab:c2_periods}\label{tab:c2_cessation}
\resizebox{\linewidth}{!}{%
\begin{tabular}{@{}l c c c c c c c@{}}
\toprule
\multicolumn{8}{@{}l}{\textbf{A.} Value of inspection by period}\\[2pt]
 & & & & \multicolumn{2}{c}{Baseline} & \multicolumn{2}{c}{Constant resale values}\\
\cmidrule(lr){5-6}\cmidrule(l){7-8}
 & Best channel & & Worth & & Joint $-$ & & Joint $-$\\
Period & (grades 1--5) & $M_t^{\max}$ & inspecting (\%) & Inspections & no inspection & Inspections & no inspection\\
\midrule
1  & F\,F\,D\,R\,X & 9.13 & 31.4 & 4.95 & 16.1 $\pm$ 2.9 & 4.95 & 16.1 $\pm$ 2.9\\
2  & F\,F\,D\,R\,X & 8.97 & 33.4 & 4.94 & 15.2 $\pm$ 2.8 & 4.95 & 15.7 $\pm$ 2.9\\
3  & F\,F\,D\,R\,X & 8.75 & 33.2 & 4.95 & 13.4 $\pm$ 3.0 & 4.96 & 14.9 $\pm$ 3.2\\
4  & F\,F\,D\,R\,X & 8.44 & 34.3 & 4.91 & 15.1 $\pm$ 2.9 & 4.92 & 17.4 $\pm$ 3.3\\
5  & F\,F\,D\,R\,X & 7.99 & 37.3 & 4.92 & 13.7 $\pm$ 2.7 & 4.96 & 17.2 $\pm$ 3.1\\
6  & F\,D\,D\,R\,X & 7.27 & 33.9 & 4.92 & 13.6 $\pm$ 2.7 & 4.95 & 18.9 $\pm$ 3.4\\
7  & F\,D\,D\,R\,X & 6.65 & 42.4 & 4.83 & 10.7 $\pm$ 2.5 & 4.96 & 19.5 $\pm$ 3.8\\
8  & F\,D\,D\,R\,X & 6.03 & 21.8 & 4.71 & 7.5 $\pm$ 2.0  & 4.93 & 16.3 $\pm$ 3.1\\
9  & D\,D\,D\,R\,X & 5.29 & 16.8 & 4.32 & 4.5 $\pm$ 1.6  & 4.96 & 16.8 $\pm$ 3.0\\
10 & D\,D\,D\,R\,X & 4.38 & 16.7 & 2.56 & 0.8 $\pm$ 0.9$^{\dagger}$ & 4.95 & 16.6 $\pm$ 3.3\\
11 & N\,N\,N\,R\,X & 1.64 & 0.0  & 0.07 & 0.0 $\pm$ 0.1$^{\dagger}$ & 4.96 & 16.7 $\pm$ 3.0\\
12 & N\,N\,N\,R\,X & 1.64 & 0.0  & 0.00 & 0.0 $\pm$ 0.0$^{\dagger}$ & 4.96 & 14.6 $\pm$ 2.8\\
\addlinespace[4pt]
\multicolumn{8}{@{}l}{\textit{Period 12 with free inspection} ($c^{\mathrm{ins}}=0$)}\\[2pt]
\quad Baseline         & N\,N\,N\,R\,X & 1.64 & 100.0 & 5.00 & 2.1 $\pm$ 0.4 & -- & --\\
\quad Terminal control & X\,X\,X\,X\,X & 0.00 & 0.0   & 0.00 & 0.0 $\pm$ 0.0$^{\dagger}$ & -- & --\\
\bottomrule
\end{tabular}}

\bigskip

\resizebox{\linewidth}{!}{%
\begin{tabular}{@{}l c ccc ccc ccc@{}}
\toprule
\multicolumn{11}{@{}l}{\textbf{B.} Last period with inspection: threshold versus joint policy}\\[2pt]
 & & \multicolumn{9}{c}{Joint policy}\\
\cmidrule(l){3-11}
 & Threshold & \multicolumn{3}{c}{Uninformative ($\eta=0$)} & \multicolumn{3}{c}{Moderately informative ($\eta=0.5$)} & \multicolumn{3}{c}{Highly informative ($\eta=0.9$)}\\
\cmidrule(lr){3-5}\cmidrule(lr){6-8}\cmidrule(l){9-11}
Inspection cost & $M_t^{\max}>c^{\mathrm{ins}}$ & $\chi=0.5$ & $\chi=1$ & $\chi=2$ & $\chi=0.5$ & $\chi=1$ & $\chi=2$ & $\chi=0.5$ & $\chi=1$ & $\chi=2$\\
\midrule
Free (0)        & 12 & 12 & 12 & 12 & 12 & 12 & 12 & 12 & 12 & 12\\
Costly (2)      & 10 & 10 & 10 & 10 & 10 & 10 & 10 & 9  & 10 & 10\\
Prohibitive (8) & 4  & -- & 2  & -- & -- & -- & -- & -- & -- & --\\
\bottomrule
\end{tabular}}
\end{table}

\FloatBarrier
\subsection{\texorpdfstring{\textsc{Garment Destinations over the Season}
(Observation~\ref{find:switch})}{Garment Destinations over the Season}}
\label{sec:ec_destinations}

This appendix complements Observations~\ref{find:mechanism}
and~\ref{find:switch} with the destinations of returned garments in
the baseline capacity environment, with quotas $(4,7,5)$, over the
200 test seasons of Table~\ref{tab:c1_policies}.

\paragraph{Seasonal capacity use and resale values.}

Table~\ref{tab:c1_seasonal} reports the values plotted in
Figure~\ref{fig:c1_seasonal}: capacity prices, quota fill shares,
and the resale value per garment in each period.

\begin{table}[htbp]
\centering
\small
\setlength{\tabcolsep}{4pt}
\renewcommand{\arraystretch}{1.15}
\caption{Capacity Prices, Quota Use, and Resale Value by Period in the Baseline. Capacity price is the mean value of one additional slot in each channel, $\lambda^*_k$ (MU); a price of zero means the quota is no longer scarce. Share of periods filled is the fraction of test seasons in which the quota is fully used under the joint policy. Value per garment is the mean net value $v_{t,k}(q)$ of the garments the joint policy sends to each resale channel (MU); -- means no garment is sent. Quotas for full-price resale, discounted resale, and donation are $(4,7,5)$. All results are over the 200 test seasons of Table~\ref{tab:c1_policies}.}
\label{tab:c1_seasonal}
\resizebox{\linewidth}{!}{%
\begin{tabular}{@{}c ccc ccc cc@{}}
\toprule
 & \multicolumn{3}{c}{Capacity price (MU)} & \multicolumn{3}{c}{Share of periods filled} & \multicolumn{2}{c}{Value per garment (MU)}\\
\cmidrule(lr){2-4}\cmidrule(lr){5-7}\cmidrule(l){8-9}
Period & Full-price & Discounted & Donation & Full-price & Discounted & Donation & Full-price & Discounted\\
\midrule
1  & 50.5 & 31.8 & 2.0 & 1.00 & 0.97 & 0.73 & 72.6 & 47.7\\
2  & 46.0 & 29.4 & 2.0 & 0.99 & 0.97 & 0.70 & 70.3 & 46.9\\
3  & 42.5 & 28.6 & 1.7 & 1.00 & 0.98 & 0.69 & 66.5 & 45.1\\
4  & 37.5 & 26.2 & 1.4 & 1.00 & 0.96 & 0.72 & 63.1 & 44.8\\
5  & 34.2 & 24.2 & 1.4 & 1.00 & 0.97 & 0.74 & 58.6 & 42.7\\
6  & 33.0 & 24.5 & 1.6 & 1.00 & 0.97 & 0.74 & 52.7 & 40.8\\
7  & 23.8 & 21.2 & 1.8 & 0.99 & 0.95 & 0.67 & 45.7 & 36.8\\
8  & 18.9 & 18.9 & 1.3 & 0.98 & 0.99 & 0.80 & 38.2 & 33.0\\
9  & 13.7 & 14.4 & 2.4 & 0.93 & 0.99 & 0.76 & 28.9 & 26.2\\
10 & 4.3  & 7.7  & 1.9 & 0.82 & 1.00 & 0.79 & 17.4 & 18.3\\
11 & 0.0  & 2.1  & 6.0 & 0.00 & 0.79 & 1.00 & 2.5  & 7.8\\
12 & 0.0  & 0.0  & 7.5 & 0.00 & 0.00 & 1.00 & --   & --\\
\bottomrule
\end{tabular}}
\end{table}

\paragraph{Destinations by condition grade.}

Table~\ref{tab:c1_destinations} reports the share of each condition
grade sent to each channel over the season and the share inspected.
Inspection moves garments of each grade toward their
perfect-information channel. The joint policy keeps 76.1\% of unworn
garments in full-price or discounted resale, compared with 70.1\%
under no inspection and 84.5\% under perfect information. It sends
78.8\% of damaged garments to recycling, compared with 66.5\% and
100\%, respectively.

Without inspection, no unusable garment is disposed of: 64.2\%
are recycled and 24.9\% donated. The joint policy disposes of every
unusable garment it inspects, representing 15.4\% of that grade.
The itemwise policy disposes of more unusable garments (55.7\%)
because it concentrates its inspections on damaged and unusable
garments, inspecting 44.7\% and 55.7\% of those grades, respectively.
The joint policy spreads inspections across all grades
(15.4--20.4\%) and inspects the garments whose information frees
or claims scarce resale slots.

\begin{table}
\centering
\small
\setlength{\tabcolsep}{4pt}
\renewcommand{\arraystretch}{1.15}
\caption{Destinations of Returned Garments by Condition Grade in the Baseline. For each grade and policy, the share of garments (\%) inspected and the share sent to each channel over the season; channel shares in each row sum to 100\%. The number of garments per season is given next to each grade. Perfect information observes every grade at no cost and is shown in italics as the benchmark. All results are over the 200 test seasons of Table~\ref{tab:c1_policies}.}
\label{tab:c1_destinations}
\resizebox{\linewidth}{!}{%
\begin{tabular}{@{}l r rrrrr@{}}
\toprule
 & & \multicolumn{2}{c}{Resale} & & & \\
\cmidrule(lr){3-4}
Grade and policy & Inspected & Full-price & Discounted & Donation & Recycling & Disposal\\
\midrule
\multicolumn{7}{@{}l}{\textbf{Unworn} (111.8 per season)}\\
\quad No inspection        & --   & 30.6 & 39.5 & 19.2 & 10.6 & 0.0\\
\quad Itemwise             & 5.1  & 31.6 & 39.2 & 19.5 & 9.7  & 0.0\\
\quad Joint                & 20.4 & 33.6 & 42.5 & 14.7 & 9.1  & 0.0\\
\quad \emph{Perfect information} & -- & \emph{35.3} & \emph{49.2} & \emph{11.4} & \emph{4.1} & \emph{0.0}\\
\addlinespace[3pt]
\multicolumn{7}{@{}l}{\textbf{Sound} (46.7 per season)}\\
\quad No inspection        & --   & 7.0 & 44.4 & 25.7 & 22.9 & 0.0\\
\quad Itemwise             & 13.0 & 5.6 & 48.7 & 24.9 & 20.8 & 0.0\\
\quad Joint                & 20.0 & 2.6 & 43.2 & 32.0 & 22.2 & 0.0\\
\quad \emph{Perfect information} & -- & \emph{0.3} & \emph{36.7} & \emph{41.0} & \emph{21.9} & \emph{0.0}\\
\addlinespace[3pt]
\multicolumn{7}{@{}l}{\textbf{Lightly worn} (33.5 per season)}\\
\quad No inspection        & --   & 3.9 & 20.7 & 32.9 & 42.4 & 0.0\\
\quad Itemwise             & 24.2 & 3.0 & 18.9 & 35.3 & 42.8 & 0.0\\
\quad Joint                & 18.1 & 1.3 & 18.0 & 38.3 & 42.4 & 0.0\\
\quad \emph{Perfect information} & -- & \emph{0.0} & \emph{10.2} & \emph{42.5} & \emph{47.4} & \emph{0.0}\\
\addlinespace[3pt]
\multicolumn{7}{@{}l}{\textbf{Damaged} (31.2 per season)}\\
\quad No inspection        & --   & 1.7 & 9.6 & 22.3 & 66.5 & 0.0\\
\quad Itemwise             & 44.7 & 1.3 & 6.6 & 10.5 & 81.6 & 0.0\\
\quad Joint                & 17.4 & 0.5 & 5.3 & 15.4 & 78.8 & 0.0\\
\quad \emph{Perfect information} & -- & \emph{0.0} & \emph{0.0} & \emph{0.0} & \emph{100.0} & \emph{0.0}\\
\addlinespace[3pt]
\multicolumn{7}{@{}l}{\textbf{Unusable} (16.5 per season)}\\
\quad No inspection        & --   & 1.5 & 9.5 & 24.9 & 64.2 & 0.0\\
\quad Itemwise             & 55.7 & 1.2 & 6.4 & 9.4  & 27.3 & 55.7\\
\quad Joint                & 15.4 & 0.5 & 4.6 & 20.9 & 58.6 & 15.4\\
\quad \emph{Perfect information} & -- & \emph{0.0} & \emph{0.0} & \emph{0.0} & \emph{0.0} & \emph{100.0}\\
\bottomrule
\end{tabular}}
\end{table}

\paragraph{Changes in destinations over the season.}

Figure~\ref{fig:c1_destinations} reports the destination shares by
period. These shares are nearly constant through period~10 and
change abruptly in periods~11--12, when resale capacity is no
longer scarce (Observation~\ref{find:switch}).

\input{Figure_EC_01}

\paragraph{Timing under different resale value decay rates.}

Figure~\ref{fig:eb_decay_timing} shows when garments leave resale
under lower and higher resale values (decay scales $\times0.5$ and $\times2$).

\begin{figure}
\centering
\definecolor{ch1}{RGB}{8,81,156}
\definecolor{ch2}{RGB}{66,146,198}
\definecolor{ch3}{RGB}{158,202,225}
\definecolor{ch4}{RGB}{189,189,189}
\definecolor{ch5}{RGB}{82,82,82}
\begin{tikzpicture}[font=\footnotesize]
\begin{groupplot}[
  group style={group size=3 by 1, horizontal sep=4mm, yticklabels at=edge left},
  width=0.36\linewidth, height=4.6cm, ybar stacked, /pgf/bar width=5pt, ymin=0, ymax=21,
  xmin=0.3, xmax=12.7, xtick={1,...,12}, xlabel={Period}, enlarge x limits=false,
  axis x line*=bottom, axis y line*=left, tick label style={font=\scriptsize}, label style={font=\scriptsize},
  ymajorgrids, grid style={black!8, line width=0.3pt},
  legend style={draw=none, font=\scriptsize, legend columns=5, /tikz/every even column/.append style={column sep=5pt}},
  legend image code/.code={\draw[#1] (0cm,-0.08cm) rectangle (0.22cm,0.1cm);},
]
\nextgroupplot[title={Lower resale values (decay scale $\times0.5$)}, title style={font=\footnotesize}, ylabel={Garments per period}, legend to name=decleg]
\addplot[fill=ch1, draw=none] coordinates {(1,4.00) (2,3.99) (3,4.00) (4,3.95) (5,3.94) (6,3.94) (7,3.83) (8,3.77) (9,2.84) (10,0.03) (11,0.00) (12,0.00)};
\addplot[fill=ch2, draw=none] coordinates {(1,6.93) (2,6.88) (3,6.92) (4,6.96) (5,6.99) (6,7.00) (7,7.00) (8,7.00) (9,6.98) (10,6.46) (11,0.00) (12,0.00)};
\addplot[fill=ch3, draw=none] coordinates {(1,4.14) (2,4.09) (3,4.06) (4,4.17) (5,4.25) (6,4.43) (7,4.22) (8,4.67) (9,4.96) (10,5.00) (11,5.00) (12,5.00)};
\addplot[fill=ch4, draw=none] coordinates {(1,4.52) (2,4.70) (3,4.21) (4,4.80) (5,4.64) (6,4.66) (7,4.05) (8,4.46) (9,5.17) (10,8.71) (11,14.98) (12,15.15)};
\addplot[fill=ch5, draw=none] coordinates {(1,0.28) (2,0.34) (3,0.30) (4,0.24) (5,0.23) (6,0.20) (7,0.28) (8,0.13) (9,0.10) (10,0.00) (11,0.00) (12,0.00)};
\legend{Full-price resale, Discounted resale, Donation, Recycling, Disposal}
\nextgroupplot[title={Baseline (decay scale $\times1$)}, title style={font=\footnotesize}]
\addplot[fill=ch1, draw=none] coordinates {(1,4.00) (2,4.00) (3,4.00) (4,4.00) (5,4.00) (6,4.00) (7,4.00) (8,3.97) (9,3.85) (10,3.64) (11,0.03) (12,0.00)};
\addplot[fill=ch2, draw=none] coordinates {(1,6.94) (2,6.93) (3,6.97) (4,6.93) (5,6.94) (6,6.96) (7,6.92) (8,6.99) (9,7.00) (10,7.00) (11,6.54) (12,0.00)};
\addplot[fill=ch3, draw=none] coordinates {(1,4.19) (2,4.09) (3,4.08) (4,4.17) (5,4.25) (6,4.38) (7,4.01) (8,4.42) (9,4.32) (10,4.57) (11,5.00) (12,5.00)};
\addplot[fill=ch4, draw=none] coordinates {(1,4.47) (2,4.70) (3,4.18) (4,4.83) (5,4.63) (6,4.65) (7,4.08) (8,4.43) (9,4.64) (10,4.82) (11,8.42) (12,15.15)};
\addplot[fill=ch5, draw=none] coordinates {(1,0.28) (2,0.29) (3,0.27) (4,0.20) (5,0.23) (6,0.23) (7,0.38) (8,0.23) (9,0.24) (10,0.17) (11,0.01) (12,0.00)};
\nextgroupplot[title={Higher resale values (decay scale $\times2$)}, title style={font=\footnotesize}]
\addplot[fill=ch1, draw=none] coordinates {(1,4.00) (2,4.00) (3,4.00) (4,4.00) (5,4.00) (6,4.00) (7,4.00) (8,4.00) (9,4.00) (10,3.96) (11,3.70) (12,0.00)};
\addplot[fill=ch2, draw=none] coordinates {(1,6.94) (2,6.94) (3,6.98) (4,6.94) (5,6.96) (6,6.97) (7,6.95) (8,6.96) (9,6.89) (10,6.99) (11,7.00) (12,0.00)};
\addplot[fill=ch3, draw=none] coordinates {(1,4.21) (2,4.12) (3,4.09) (4,4.18) (5,4.28) (6,4.39) (7,4.00) (8,4.38) (9,4.29) (10,4.11) (11,4.64) (12,5.00)};
\addplot[fill=ch4, draw=none] coordinates {(1,4.46) (2,4.67) (3,4.17) (4,4.80) (5,4.59) (6,4.66) (7,4.09) (8,4.43) (9,4.61) (10,4.83) (11,4.50) (12,15.15)};
\addplot[fill=ch5, draw=none] coordinates {(1,0.27) (2,0.28) (3,0.26) (4,0.20) (5,0.23) (6,0.20) (7,0.35) (8,0.25) (9,0.26) (10,0.30) (11,0.15) (12,0.00)};
\end{groupplot}
\node[anchor=south] at ([yshift=7mm]group c2r1.north) {\pgfplotslegendfromname{decleg}};
\end{tikzpicture}
\caption{Timing of the Switch out of Resale under Different Resale Decay Scales. Each bar shows the mean number of garments the joint policy sends to each channel in one period. The decay scale multiplies both resale decay rates $\beta_k$ in $\delta_k(\tau_t)=1-e^{-\beta_k\tau_t}$ (Table~\ref{tab:cs_economics}): a smaller scale lowers the retained share of resale value and moves the switch from resale to donation and recycling earlier, and a larger scale moves it later. Garments leave full-price resale after period~9 under the lower scale, after period~10 in the baseline, and after period~11 under the higher scale. All results are averages over the 200 test seasons of Table~\ref{tab:c1_policies}.}
\label{fig:eb_decay_timing}
\end{figure}

\subsection{\texorpdfstring{\textsc{Forecast Quality and Forecast Loss}
(Observation~\ref{find:forecast})}{Forecast Quality and Forecast Loss}}
\label{sec:ec_forecasts}

This section extends Table~\ref{tab:d1_forecasts} and
Figure~\ref{fig:forecast_offset} (Observation~\ref{find:forecast}).
We vary $\eta$ from 0 to 1 in steps of 0.1, cross it with
$\chi\in\{0.5,1,2\}$ at $c^{\mathrm{ins}}=2$, and compare the true
posterior with the reason-only forecast F1. Because F1 ignores the
signal, its probabilities and every decision based on them do not
depend on $\eta$; at $\eta=0$ the two forecasts coincide.

\paragraph{Forecast quality and inspections.}

Table~\ref{tab:ec_forecasts} reports the Brier score and log loss of
the true posterior and the joint policy's inspections. As $\eta$
increases, the Brier score of the true posterior falls from 0.590 to
0.235 and its log loss from 1.137 to 0.454, while the reason-only
forecast keeps the values at $\eta=0$. Its distance from the true
posterior, $\epsilon_{\mathrm{post}}$, therefore increases linearly
in $\eta$, from 0.071 to 0.710. Both forecasts are calibrated, with
$\epsilon_{\mathrm{cal}}=0$ at every $\eta$, so the reason-only
forecast differs from the true posterior only in the information it
uses. Under the true posterior, the joint policy inspects fewer
garments as the signal becomes more informative, from 48.0 to 6.5
garments per season under tight capacity, whereas under the
reason-only forecast it inspects 48.0, 48.4, and 46.9 garments per
season at every $\eta$.

\begin{table}[htbp]
\centering
\footnotesize
\setlength{\tabcolsep}{3pt}
\renewcommand{\arraystretch}{1.1}
\caption{Forecast Quality and Inspections across Signal Informativeness. Brier score and log loss are averaged over all generated garments; inspections are the joint policy's mean number of inspected garments per season; $\epsilon_{\mathrm{post}}$ is computed exactly over the 24 records and is zero for the true posterior. The reason-only forecast (F1) has Brier score 0.590, log loss 1.137, and 48.0, 48.4, and 46.9 inspections per season at every $\eta$. The calibration error $\epsilon_{\mathrm{cal}}$ is zero for both forecasts at every $\eta$. All cells use $c^{\mathrm{ins}}=2$ and the same 200 test seasons.}
\label{tab:ec_forecasts}
\begin{tabular*}{\linewidth}{@{\extracolsep{\fill}}c cc ccc c@{}}
\toprule
 & \multicolumn{5}{c}{True posterior} & Reason-only\\
\cmidrule(lr){2-6}\cmidrule(l){7-7}
 & \multicolumn{2}{c}{Predictive performance} & \multicolumn{3}{c}{Inspections per season} & forecast error\\
\cmidrule(lr){2-3}\cmidrule(lr){4-6}\cmidrule(l){7-7}
$\eta$ & Brier & Log loss & Tight & Baseline & Loose & $\epsilon_{\mathrm{post}}$\\
\midrule
0 & 0.590 & 1.137 & 48.0 & 48.4 & 46.9 & 0\\
0.1 & 0.586 & 1.129 & 47.5 & 48.2 & 46.7 & 0.071\\
0.2 & 0.574 & 1.107 & 46.5 & 47.9 & 46.7 & 0.142\\
0.3 & 0.557 & 1.075 & 43.0 & 47.4 & 46.4 & 0.213\\
0.4 & 0.532 & 1.030 & 37.5 & 46.9 & 46.1 & 0.284\\
0.5 & 0.502 & 0.976 & 30.8 & 46.1 & 45.7 & 0.355\\
0.6 & 0.466 & 0.910 & 23.6 & 45.0 & 44.9 & 0.426\\
0.7 & 0.424 & 0.834 & 16.6 & 43.2 & 42.9 & 0.497\\
0.8 & 0.375 & 0.744 & 12.8 & 40.9 & 39.7 & 0.568\\
0.9 & 0.314 & 0.629 & 9.6 & 36.7 & 35.4 & 0.639\\
1 & 0.235 & 0.454 & 6.5 & 29.3 & 27.4 & 0.710\\
\bottomrule
\end{tabular*}
\end{table}

\paragraph{Forecast loss and the effects of inspection and capacity.}

Table~\ref{tab:ec_forecasts_loss}, Panel~A, reports the loss of the
reason-only forecast relative to the true posterior, without
inspection and under the joint policy, together with the inspection
offset plotted in Figure~\ref{fig:forecast_offset}. The loss increases
monotonically in $\eta$ under every capacity level and is smaller
under the joint policy at every $\eta>0$. The offset is positive at
every $\eta>0$ and significant in 26 of the 30 cells; the four
insignificant cells occur under loose capacity at
$\eta\in\{0.1,0.3,0.4,0.5\}$. Panel~B reports the capacity effect, the
loss under tight capacity minus that under loose capacity. Without
inspection, it is positive and significant for $0.2\le\eta\le0.9$, so
ignoring the signal costs more when capacity is tight. Under the joint
policy, it is negative and significant from $\eta=0.4$ onward,
reaching $-84.2\pm7.7$~MU per season at $\eta=1$. Inspection therefore
reverses the effect of capacity on the loss from ignoring the signal.

\begin{table} 
\centering
\footnotesize
\setlength{\tabcolsep}{1.5pt}
\renewcommand{\arraystretch}{1.15}
\setlength{\heavyrulewidth}{0.05em}
\setlength{\lightrulewidth}{0.05em}
\setlength{\cmidrulewidth}{0.03em}
\caption{Loss of the Reason-Only Forecast across Signal Informativeness. Reduction in seasonal net recovery relative to planning with the true posterior under the same policy and seasons (MU per season, mean $\pm$ 95\% half-width; positive = loss); $^{\dagger}$ marks intervals that include zero. Panel~A: loss without inspection, loss under the joint policy, and the inspection offset, defined as the former minus the latter (positive = inspection reduces the loss; plotted in Figure~\ref{fig:forecast_offset}). Panel~B: capacity effect, defined as the loss under Tight capacity ($\chi=0.5$) minus that under Loose capacity ($\chi=2$). All cells use $c^{\mathrm{ins}}=2$ and the same 200 test seasons.}
\label{tab:ec_forecasts_loss}\label{tab:ec_forecasts_effects}\label{tab:fig6_data}
\begin{tabular*}{\linewidth}{@{\extracolsep{\fill}}l@{\hspace{8pt}}ccc ccc ccc@{}}
\toprule
\multicolumn{10}{@{}l}{\textbf{A.} Loss and inspection offset}\\[2pt]
 & \multicolumn{3}{c}{Tight ($\chi=0.5$)} & \multicolumn{3}{c}{Baseline ($\chi=1$)} & \multicolumn{3}{c}{Loose ($\chi=2$)}\\
\cmidrule(lr){2-4}\cmidrule(lr){5-7}\cmidrule(l){8-10}
$\eta$ & No insp. & Joint & Offset & No insp. & Joint & Offset & No insp. & Joint & Offset\\
\midrule
0 & 0.0$\pm$0.0$^{\dagger}$ & $-$0.3$\pm$0.5$^{\dagger}$ & 0.3$\pm$0.5$^{\dagger}$ & 0.0$\pm$0.0$^{\dagger}$ & 0.0$\pm$0.1$^{\dagger}$ & 0.0$\pm$0.1$^{\dagger}$ & 0.0$\pm$0.0$^{\dagger}$ & 0.0$\pm$0.0$^{\dagger}$ & 0.0$\pm$0.0$^{\dagger}$\\
0.1 & 21.7$\pm$8.6 & 11.9$\pm$5.8 & 9.8$\pm$8.5 & 29.0$\pm$7.8 & 16.9$\pm$5.5 & 12.1$\pm$8.0 & 13.5$\pm$5.4 & 10.3$\pm$4.3 & 3.2$\pm$5.5$^{\dagger}$\\
0.2 & 44.0$\pm$9.8 & 24.4$\pm$6.0 & 19.5$\pm$9.5 & 53.0$\pm$9.1 & 34.1$\pm$6.3 & 18.9$\pm$8.7 & 29.4$\pm$6.6 & 22.0$\pm$5.1 & 7.3$\pm$6.4\\
0.3 & 76.8$\pm$10.9 & 38.3$\pm$6.6 & 38.5$\pm$9.5 & 81.2$\pm$9.3 & 61.7$\pm$7.0 & 19.4$\pm$8.5 & 48.3$\pm$6.7 & 43.1$\pm$5.6 & 5.3$\pm$6.9$^{\dagger}$\\
0.4 & 113.1$\pm$10.5 & 55.1$\pm$6.5 & 58.0$\pm$9.0 & 117.2$\pm$9.4 & 92.3$\pm$7.4 & 24.8$\pm$8.9 & 71.2$\pm$7.5 & 65.8$\pm$5.8 & 5.4$\pm$7.2$^{\dagger}$\\
0.5 & 148.0$\pm$10.8 & 73.7$\pm$6.9 & 74.3$\pm$9.1 & 155.3$\pm$9.6 & 122.8$\pm$7.8 & 32.6$\pm$8.8 & 95.1$\pm$7.6 & 89.5$\pm$5.6 & 5.6$\pm$7.2$^{\dagger}$\\
0.6 & 179.7$\pm$10.7 & 93.5$\pm$6.7 & 86.2$\pm$8.7 & 196.5$\pm$9.5 & 154.1$\pm$8.3 & 42.4$\pm$8.8 & 123.7$\pm$7.7 & 114.2$\pm$5.9 & 9.5$\pm$7.0\\
0.7 & 209.8$\pm$10.8 & 116.3$\pm$6.8 & 93.5$\pm$8.2 & 236.7$\pm$10.1 & 186.2$\pm$8.8 & 50.5$\pm$8.3 & 154.2$\pm$8.5 & 141.2$\pm$6.6 & 13.1$\pm$7.1\\
0.8 & 236.3$\pm$10.6 & 137.0$\pm$6.2 & 99.3$\pm$8.3 & 285.5$\pm$10.4 & 218.4$\pm$8.7 & 67.1$\pm$8.4 & 191.2$\pm$8.7 & 171.3$\pm$6.9 & 20.0$\pm$6.8\\
0.9 & 262.4$\pm$10.5 & 157.5$\pm$5.9 & 104.8$\pm$8.5 & 341.6$\pm$11.2 & 255.6$\pm$8.7 & 86.0$\pm$8.7 & 234.1$\pm$9.1 & 210.1$\pm$7.2 & 24.0$\pm$6.9\\
1 & 291.4$\pm$10.5 & 182.4$\pm$5.8 & 108.9$\pm$8.5 & 412.9$\pm$11.4 & 302.5$\pm$9.1 & 110.3$\pm$8.2 & 308.7$\pm$8.8 & 266.6$\pm$7.3 & 42.1$\pm$6.0\\
\bottomrule
\end{tabular*}

\vspace{14pt}

\setlength{\tabcolsep}{6pt}
\begin{tabular*}{0.55\linewidth}{@{\extracolsep{\fill}}l cc@{}}
\toprule
\multicolumn{3}{@{}l}{\textbf{B.} Capacity effect: loss under Tight $-$ loss under Loose}\\[2pt]
$\eta$ & No inspection & Joint policy\\
\midrule
0 & 0.0$\pm$0.0$^{\dagger}$ & $-$0.3$\pm$0.5$^{\dagger}$\\
0.1 & 8.2$\pm$8.6$^{\dagger}$ & 1.6$\pm$6.7$^{\dagger}$\\
0.2 & 14.6$\pm$9.4 & 2.4$\pm$7.1$^{\dagger}$\\
0.3 & 28.4$\pm$9.9 & $-$4.7$\pm$7.7$^{\dagger}$\\
0.4 & 41.9$\pm$9.8 & $-$10.6$\pm$7.6\\
0.5 & 52.9$\pm$10.3 & $-$15.8$\pm$7.8\\
0.6 & 56.1$\pm$10.3 & $-$20.7$\pm$7.4\\
0.7 & 55.6$\pm$10.4 & $-$24.9$\pm$7.9\\
0.8 & 45.1$\pm$11.0 & $-$34.2$\pm$7.9\\
0.9 & 28.2$\pm$11.1 & $-$52.6$\pm$7.5\\
1 & $-$17.4$\pm$10.3 & $-$84.2$\pm$7.7\\
\bottomrule
\end{tabular*}
\end{table}

\paragraph{Value of inspection and of coordination.}

Table~\ref{tab:voi_data} and Figures~\ref{fig:voi_eta}
and~\ref{fig:voi_itemwise_eta} report the gains of the joint and
itemwise policies over no inspection and of the joint policy over the
itemwise policy, when all policies plan with the same forecast. Under
the true posterior, the value of inspection declines as the signal
becomes more informative, from $118.3\pm8.8$ to $9.6\pm2.8$~MU per
season under tight capacity, whereas under the reason-only forecast it
remains at $118.6\pm8.8$~MU. The inspection offset in
Table~\ref{tab:ec_forecasts_loss} equals the value of inspection under
the reason-only forecast minus that under the true posterior, so
inspection is worth most to a policy that leaves the signal unused.
The itemwise policy performs worse than no inspection under tight
capacity at every $\eta$, and the value of coordination under tight
capacity declines from $169.6\pm8.3$ to $45.8\pm3.1$~MU as $\eta$
increases.

\begin{table} 
\centering
\footnotesize
\setlength{\tabcolsep}{1.5pt}
\renewcommand{\arraystretch}{1.15}
\setlength{\heavyrulewidth}{0.05em}
\setlength{\lightrulewidth}{0.05em}
\setlength{\cmidrulewidth}{0.03em}
\caption{Value of Inspection and of Coordination across Signal Informativeness. Gain in seasonal net recovery (MU per season, mean $\pm$ 95\% half-width) when all policies plan with the same forecast, under Tight ($\chi=0.5$), Baseline ($\chi=1$), and Loose ($\chi=2$) capacity. Rows $\eta=0,\dots,1$ use the true posterior; the reason-only forecast ignores the signal, so its values do not depend on $\eta$. All results are over the same 200 test seasons. Data for Figures~\ref{fig:voi_eta} and~\ref{fig:voi_itemwise_eta}.}
\label{tab:voi_data}\label{tab:coord_data}
\begin{tabular*}{\linewidth}{@{\extracolsep{\fill}}l ccc ccc ccc@{}}
\toprule
 & \multicolumn{3}{c}{Value of inspection} & \multicolumn{3}{c}{Itemwise inspection} & \multicolumn{3}{c}{Value of coordination}\\
 & \multicolumn{3}{c}{(joint $-$ no inspection)} & \multicolumn{3}{c}{(itemwise $-$ no inspection)} & \multicolumn{3}{c}{(joint $-$ itemwise)}\\
\cmidrule(lr){2-4}\cmidrule(lr){5-7}\cmidrule(l){8-10}
$\eta$ & Tight & Baseline & Loose & Tight & Baseline & Loose & Tight & Baseline & Loose\\
\midrule
0 & 118.3$\pm$8.8 & 143.1$\pm$8.8 & 67.1$\pm$6.1 & $-$51.3$\pm$3.4 & 0.0$\pm$5.7 & 46.9$\pm$5.0 & 169.6$\pm$8.3 & 143.1$\pm$9.1 & 20.2$\pm$5.0\\
0.1 & 108.8$\pm$8.5 & 131.0$\pm$8.5 & 63.9$\pm$5.6 & $-$49.6$\pm$3.2 & 0.4$\pm$5.8 & 46.0$\pm$5.1 & 158.4$\pm$8.2 & 130.6$\pm$8.3 & 17.9$\pm$4.5\\
0.2 & 99.0$\pm$8.4 & 124.1$\pm$8.5 & 59.7$\pm$5.2 & $-$48.0$\pm$3.3 & 4.5$\pm$5.4 & 46.6$\pm$5.0 & 147.1$\pm$8.2 & 119.6$\pm$8.2 & 13.2$\pm$4.6\\
0.3 & 80.1$\pm$7.7 & 123.6$\pm$8.1 & 61.8$\pm$5.2 & $-$48.4$\pm$3.5 & 8.6$\pm$5.5 & 48.1$\pm$5.0 & 128.5$\pm$7.5 & 115.0$\pm$8.2 & 13.7$\pm$4.5\\
0.4 & 60.6$\pm$6.5 & 118.2$\pm$8.6 & 61.7$\pm$5.8 & $-$44.9$\pm$3.5 & 13.1$\pm$5.8 & 46.2$\pm$5.0 & 105.5$\pm$6.2 & 105.1$\pm$8.1 & 15.5$\pm$4.6\\
0.5 & 44.3$\pm$5.7 & 110.5$\pm$8.3 & 61.5$\pm$5.6 & $-$45.0$\pm$3.4 & 14.4$\pm$6.0 & 45.5$\pm$5.1 & 89.3$\pm$5.4 & 96.1$\pm$7.6 & 15.9$\pm$4.1\\
0.6 & 32.3$\pm$5.1 & 100.7$\pm$8.1 & 57.6$\pm$5.5 & $-$44.2$\pm$3.4 & 19.0$\pm$5.8 & 41.5$\pm$5.1 & 76.5$\pm$4.6 & 81.7$\pm$6.2 & 16.1$\pm$3.9\\
0.7 & 25.0$\pm$4.4 & 92.5$\pm$7.4 & 54.0$\pm$5.4 & $-$45.9$\pm$3.2 & 21.0$\pm$5.9 & 38.6$\pm$5.0 & 70.9$\pm$4.1 & 71.5$\pm$6.2 & 15.4$\pm$3.8\\
0.8 & 19.3$\pm$4.0 & 76.0$\pm$6.7 & 47.1$\pm$4.9 & $-$46.1$\pm$3.2 & 18.5$\pm$5.6 & 35.6$\pm$4.8 & 65.4$\pm$3.7 & 57.5$\pm$5.7 & 11.6$\pm$3.3\\
0.9 & 13.7$\pm$3.4 & 57.0$\pm$6.4 & 43.1$\pm$4.7 & $-$43.6$\pm$2.3 & 6.9$\pm$4.7 & 31.0$\pm$4.2 & 57.3$\pm$3.5 & 50.1$\pm$5.8 & 12.1$\pm$3.1\\
1 & 9.6$\pm$2.8 & 32.7$\pm$5.0 & 24.9$\pm$3.7 & $-$36.1$\pm$1.4 & $-$6.1$\pm$3.1 & 16.7$\pm$2.9 & 45.8$\pm$3.1 & 38.8$\pm$4.8 & 8.3$\pm$2.8\\
\midrule
Reason-only & 118.6$\pm$8.8 & 143.0$\pm$8.8 & 67.1$\pm$6.1 & $-$51.2$\pm$3.4 & 0.6$\pm$5.9 & 47.3$\pm$5.1 & 169.8$\pm$8.4 & 142.4$\pm$9.2 & 19.8$\pm$4.8\\
\bottomrule
\end{tabular*}
\end{table}
\begin{figure}[htbp]
\centering
\definecolor{cT}{RGB}{8,48,107}
\definecolor{cR}{RGB}{120,170,210}
\begin{tikzpicture}[font=\footnotesize]
\begin{groupplot}[group style={group size=3 by 1, horizontal sep=9mm, vertical sep=14mm}, width=0.36\linewidth, height=4.6cm, xmin=-0.05, xmax=1.05, xtick={0,0.2,0.4,0.6,0.8,1}, tick label style={font=\scriptsize}, label style={font=\footnotesize}, title style={font=\footnotesize}, axis line style={black!60}, axis x line*=bottom, axis y line*=left, ymajorgrids, grid style={black!8}, every axis plot/.append style={line width=0.8pt, mark size=1.4pt}, error bars/error bar style={line width=0.35pt, solid}, error bars/error mark options={rotate=90, mark size=1pt}, legend style={draw=none, font=\footnotesize, legend columns=2, /tikz/every even column/.append style={column sep=9pt}}]
\nextgroupplot[title={Tight ($\chi=0.5$)}, ylabel={Joint $-$ no inspection (MU/season)}, xlabel={Signal informativeness $\eta$}, legend to name=voileg]
\draw[black!45] (axis cs:-0.05,0) -- (axis cs:1.05,0);
\addplot[cT, solid, mark=*, mark options={solid}, error bars/.cd, y dir=both, y explicit] coordinates {(0,118.3) +- (0,8.8) (0.1,108.8) +- (0,8.5) (0.2,99.0) +- (0,8.4) (0.3,80.1) +- (0,7.7) (0.4,60.6) +- (0,6.5) (0.5,44.3) +- (0,5.7) (0.6,32.3) +- (0,5.1) (0.7,25.0) +- (0,4.4) (0.8,19.3) +- (0,4.0) (0.9,13.7) +- (0,3.4) (1,9.6) +- (0,2.8)};
\addlegendentry{True posterior}
\addplot[cR, dashed, mark=diamond*, mark options={solid}, error bars/.cd, y dir=both, y explicit] coordinates {(0,118.6) +- (0,8.8) (0.1,118.6) +- (0,8.8) (0.2,118.6) +- (0,8.8) (0.3,118.6) +- (0,8.8) (0.4,118.6) +- (0,8.8) (0.5,118.6) +- (0,8.8) (0.6,118.6) +- (0,8.8) (0.7,118.6) +- (0,8.8) (0.8,118.6) +- (0,8.8) (0.9,118.6) +- (0,8.8) (1,118.6) +- (0,8.8)};
\addlegendentry{Reason-only forecast}
\nextgroupplot[title={Baseline ($\chi=1$)}, xlabel={Signal informativeness $\eta$}]
\draw[black!45] (axis cs:-0.05,0) -- (axis cs:1.05,0);
\addplot[cT, solid, mark=*, mark options={solid}, error bars/.cd, y dir=both, y explicit] coordinates {(0,143.1) +- (0,8.8) (0.1,131.0) +- (0,8.5) (0.2,124.1) +- (0,8.5) (0.3,123.6) +- (0,8.1) (0.4,118.2) +- (0,8.6) (0.5,110.5) +- (0,8.3) (0.6,100.7) +- (0,8.1) (0.7,92.5) +- (0,7.4) (0.8,76.0) +- (0,6.7) (0.9,57.0) +- (0,6.4) (1,32.7) +- (0,5.0)};
\addplot[cR, dashed, mark=diamond*, mark options={solid}, error bars/.cd, y dir=both, y explicit] coordinates {(0,143.0) +- (0,8.8) (0.1,143.0) +- (0,8.8) (0.2,143.0) +- (0,8.8) (0.3,143.0) +- (0,8.8) (0.4,143.0) +- (0,8.8) (0.5,143.0) +- (0,8.8) (0.6,143.0) +- (0,8.8) (0.7,143.0) +- (0,8.8) (0.8,143.0) +- (0,8.8) (0.9,143.0) +- (0,8.8) (1,143.0) +- (0,8.8)};
\nextgroupplot[title={Loose ($\chi=2$)}, xlabel={Signal informativeness $\eta$}]
\draw[black!45] (axis cs:-0.05,0) -- (axis cs:1.05,0);
\addplot[cT, solid, mark=*, mark options={solid}, error bars/.cd, y dir=both, y explicit] coordinates {(0,67.1) +- (0,6.1) (0.1,63.9) +- (0,5.6) (0.2,59.7) +- (0,5.2) (0.3,61.8) +- (0,5.2) (0.4,61.7) +- (0,5.8) (0.5,61.5) +- (0,5.6) (0.6,57.6) +- (0,5.5) (0.7,54.0) +- (0,5.4) (0.8,47.1) +- (0,4.9) (0.9,43.1) +- (0,4.7) (1,24.9) +- (0,3.7)};
\addplot[cR, dashed, mark=diamond*, mark options={solid}, error bars/.cd, y dir=both, y explicit] coordinates {(0,67.1) +- (0,6.1) (0.1,67.1) +- (0,6.1) (0.2,67.1) +- (0,6.1) (0.3,67.1) +- (0,6.1) (0.4,67.1) +- (0,6.1) (0.5,67.1) +- (0,6.1) (0.6,67.1) +- (0,6.1) (0.7,67.1) +- (0,6.1) (0.8,67.1) +- (0,6.1) (0.9,67.1) +- (0,6.1) (1,67.1) +- (0,6.1)};
\end{groupplot}
\node[anchor=south] at ([yshift=8mm]group c2r1.north) {\pgfplotslegendfromname{voileg}};
\end{tikzpicture}
\caption{Value of Inspection under Each Forecast, across Signal Informativeness. Each point is the joint policy's gain in seasonal net recovery over no inspection when both plan with the same forecast (MU per season), with 95\% confidence intervals. The reason-only forecast ignores the signal, so its line is flat in $\eta$. The vertical distance between the reason-only and true-posterior lines equals the inspection effect plotted in Figure~\ref{fig:forecast_offset}. Values are reported in Table~\ref{tab:voi_data}. All results are over the same 200 test seasons.}
\label{fig:voi_eta}
\end{figure}
\begin{figure}[htbp]
\centering
\definecolor{cT}{RGB}{8,48,107}
\definecolor{cR}{RGB}{120,170,210}
\begin{tikzpicture}[font=\footnotesize]
\begin{groupplot}[group style={group size=3 by 2, horizontal sep=9mm, vertical sep=14mm}, width=0.36\linewidth, height=4.6cm, xmin=-0.05, xmax=1.05, xtick={0,0.2,0.4,0.6,0.8,1}, tick label style={font=\scriptsize}, label style={font=\footnotesize}, title style={font=\footnotesize}, axis line style={black!60}, axis x line*=bottom, axis y line*=left, ymajorgrids, grid style={black!8}, every axis plot/.append style={line width=0.8pt, mark size=1.4pt}, error bars/error bar style={line width=0.35pt, solid}, error bars/error mark options={rotate=90, mark size=1pt}, legend style={draw=none, font=\footnotesize, legend columns=2, /tikz/every even column/.append style={column sep=9pt}}]
\nextgroupplot[title={Tight ($\chi=0.5$)}, ylabel={(a) Itemwise $-$ no inspection}, legend to name=itemleg]
\draw[black!45] (axis cs:-0.05,0) -- (axis cs:1.05,0);
\addplot[cT, solid, mark=*, mark options={solid}, error bars/.cd, y dir=both, y explicit] coordinates {(0,-51.3) +- (0,3.4) (0.1,-49.6) +- (0,3.2) (0.2,-48.0) +- (0,3.3) (0.3,-48.4) +- (0,3.5) (0.4,-44.9) +- (0,3.5) (0.5,-45.0) +- (0,3.4) (0.6,-44.2) +- (0,3.4) (0.7,-45.9) +- (0,3.2) (0.8,-46.1) +- (0,3.2) (0.9,-43.6) +- (0,2.3) (1,-36.1) +- (0,1.4)};
\addlegendentry{True posterior}
\addplot[cR, dashed, mark=diamond*, mark options={solid}, error bars/.cd, y dir=both, y explicit] coordinates {(0,-51.2) +- (0,3.4) (0.1,-51.2) +- (0,3.4) (0.2,-51.2) +- (0,3.4) (0.3,-51.2) +- (0,3.4) (0.4,-51.2) +- (0,3.4) (0.5,-51.2) +- (0,3.4) (0.6,-51.2) +- (0,3.4) (0.7,-51.2) +- (0,3.4) (0.8,-51.2) +- (0,3.4) (0.9,-51.2) +- (0,3.4) (1,-51.2) +- (0,3.4)};
\addlegendentry{Reason-only forecast}
\nextgroupplot[title={Baseline ($\chi=1$)}]
\draw[black!45] (axis cs:-0.05,0) -- (axis cs:1.05,0);
\addplot[cT, solid, mark=*, mark options={solid}, error bars/.cd, y dir=both, y explicit] coordinates {(0,-0.0) +- (0,5.7) (0.1,0.4) +- (0,5.8) (0.2,4.5) +- (0,5.4) (0.3,8.6) +- (0,5.5) (0.4,13.1) +- (0,5.8) (0.5,14.4) +- (0,6.0) (0.6,19.0) +- (0,5.8) (0.7,21.0) +- (0,5.9) (0.8,18.5) +- (0,5.6) (0.9,6.9) +- (0,4.7) (1,-6.1) +- (0,3.1)};
\addplot[cR, dashed, mark=diamond*, mark options={solid}, error bars/.cd, y dir=both, y explicit] coordinates {(0,0.6) +- (0,5.9) (0.1,0.6) +- (0,5.9) (0.2,0.6) +- (0,5.9) (0.3,0.6) +- (0,5.9) (0.4,0.6) +- (0,5.9) (0.5,0.6) +- (0,5.9) (0.6,0.6) +- (0,5.9) (0.7,0.6) +- (0,5.9) (0.8,0.6) +- (0,5.9) (0.9,0.6) +- (0,5.9) (1,0.6) +- (0,5.9)};
\nextgroupplot[title={Loose ($\chi=2$)}]
\draw[black!45] (axis cs:-0.05,0) -- (axis cs:1.05,0);
\addplot[cT, solid, mark=*, mark options={solid}, error bars/.cd, y dir=both, y explicit] coordinates {(0,46.9) +- (0,5.0) (0.1,46.0) +- (0,5.1) (0.2,46.6) +- (0,5.0) (0.3,48.1) +- (0,5.0) (0.4,46.2) +- (0,5.0) (0.5,45.5) +- (0,5.1) (0.6,41.5) +- (0,5.1) (0.7,38.6) +- (0,5.0) (0.8,35.6) +- (0,4.8) (0.9,31.0) +- (0,4.2) (1,16.7) +- (0,2.9)};
\addplot[cR, dashed, mark=diamond*, mark options={solid}, error bars/.cd, y dir=both, y explicit] coordinates {(0,47.3) +- (0,5.1) (0.1,47.3) +- (0,5.1) (0.2,47.3) +- (0,5.1) (0.3,47.3) +- (0,5.1) (0.4,47.3) +- (0,5.1) (0.5,47.3) +- (0,5.1) (0.6,47.3) +- (0,5.1) (0.7,47.3) +- (0,5.1) (0.8,47.3) +- (0,5.1) (0.9,47.3) +- (0,5.1) (1,47.3) +- (0,5.1)};
\nextgroupplot[ylabel={(b) Joint $-$ itemwise}, xlabel={Signal informativeness $\eta$}]
\draw[black!45] (axis cs:-0.05,0) -- (axis cs:1.05,0);
\addplot[cT, solid, mark=*, mark options={solid}, error bars/.cd, y dir=both, y explicit] coordinates {(0,169.6) +- (0,8.3) (0.1,158.4) +- (0,8.2) (0.2,147.1) +- (0,8.2) (0.3,128.5) +- (0,7.5) (0.4,105.5) +- (0,6.2) (0.5,89.3) +- (0,5.4) (0.6,76.5) +- (0,4.6) (0.7,70.9) +- (0,4.1) (0.8,65.4) +- (0,3.7) (0.9,57.3) +- (0,3.5) (1,45.8) +- (0,3.1)};
\addplot[cR, dashed, mark=diamond*, mark options={solid}, error bars/.cd, y dir=both, y explicit] coordinates {(0,169.8) +- (0,8.4) (0.1,169.8) +- (0,8.4) (0.2,169.8) +- (0,8.4) (0.3,169.8) +- (0,8.4) (0.4,169.8) +- (0,8.4) (0.5,169.8) +- (0,8.4) (0.6,169.8) +- (0,8.4) (0.7,169.8) +- (0,8.4) (0.8,169.8) +- (0,8.4) (0.9,169.8) +- (0,8.4) (1,169.8) +- (0,8.4)};
\nextgroupplot[xlabel={Signal informativeness $\eta$}]
\draw[black!45] (axis cs:-0.05,0) -- (axis cs:1.05,0);
\addplot[cT, solid, mark=*, mark options={solid}, error bars/.cd, y dir=both, y explicit] coordinates {(0,143.1) +- (0,9.1) (0.1,130.6) +- (0,8.3) (0.2,119.6) +- (0,8.2) (0.3,115.0) +- (0,8.2) (0.4,105.1) +- (0,8.1) (0.5,96.1) +- (0,7.6) (0.6,81.7) +- (0,6.2) (0.7,71.5) +- (0,6.2) (0.8,57.5) +- (0,5.7) (0.9,50.1) +- (0,5.8) (1,38.8) +- (0,4.8)};
\addplot[cR, dashed, mark=diamond*, mark options={solid}, error bars/.cd, y dir=both, y explicit] coordinates {(0,142.4) +- (0,9.2) (0.1,142.4) +- (0,9.2) (0.2,142.4) +- (0,9.2) (0.3,142.4) +- (0,9.2) (0.4,142.4) +- (0,9.2) (0.5,142.4) +- (0,9.2) (0.6,142.4) +- (0,9.2) (0.7,142.4) +- (0,9.2) (0.8,142.4) +- (0,9.2) (0.9,142.4) +- (0,9.2) (1,142.4) +- (0,9.2)};
\nextgroupplot[xlabel={Signal informativeness $\eta$}]
\draw[black!45] (axis cs:-0.05,0) -- (axis cs:1.05,0);
\addplot[cT, solid, mark=*, mark options={solid}, error bars/.cd, y dir=both, y explicit] coordinates {(0,20.2) +- (0,5.0) (0.1,17.9) +- (0,4.5) (0.2,13.2) +- (0,4.6) (0.3,13.7) +- (0,4.5) (0.4,15.5) +- (0,4.6) (0.5,15.9) +- (0,4.1) (0.6,16.1) +- (0,3.9) (0.7,15.4) +- (0,3.8) (0.8,11.6) +- (0,3.3) (0.9,12.1) +- (0,3.1) (1,8.3) +- (0,2.8)};
\addplot[cR, dashed, mark=diamond*, mark options={solid}, error bars/.cd, y dir=both, y explicit] coordinates {(0,19.8) +- (0,4.8) (0.1,19.8) +- (0,4.8) (0.2,19.8) +- (0,4.8) (0.3,19.8) +- (0,4.8) (0.4,19.8) +- (0,4.8) (0.5,19.8) +- (0,4.8) (0.6,19.8) +- (0,4.8) (0.7,19.8) +- (0,4.8) (0.8,19.8) +- (0,4.8) (0.9,19.8) +- (0,4.8) (1,19.8) +- (0,4.8)};
\end{groupplot}
\node[anchor=south] at ([yshift=8mm]group c2r1.north) {\pgfplotslegendfromname{itemleg}};
\end{tikzpicture}
\caption{Uncoordinated Inspection and the Value of Coordination under Each Forecast. Row~(a): the itemwise policy's gain over no inspection; row~(b): the joint policy's gain over the itemwise policy (value of coordination), both planning with the same forecast (MU per season, 95\% confidence intervals). Values are reported in Table~\ref{tab:voi_data}. All results are over the same 200 test seasons.}
\label{fig:voi_itemwise_eta}
\end{figure}

\subsection{\texorpdfstring{\textsc{Direction of Forecast Errors}
(Observation~\ref{find:forecast})}{Direction of Forecast Errors}}
\label{sec:cs_direction}

Observation~\ref{find:forecast} concerns forecasts that miss
information. Here we ask a complementary question: when a forecast
error has a fixed size, does its direction matter? We use the four F2
variants at $\eta=0.5$ and $c^{\mathrm{ins}}=2$ and cross them with
$\chi\in\{0.5,1,2\}$. Forecasts $1\!\leftarrow\!2$ and
$3\!\leftarrow\!4$ shift probability toward the better grade
(optimistic errors), whereas $2\!\leftarrow\!1$ and $4\!\leftarrow\!3$
shift probability toward the worse grade (pessimistic errors). We use
two transfer sizes: the standard transfer in~\eqref{eq:cs_shift} and
a larger transfer,
\[
u_x=\min\left\{0.9\min_{q\le4}p_x(q),\;
0.45\bigl(p_x^{(1)}-p_x^{(2)}\bigr)\right\}.
\]

\paragraph{Matching forecast quality.}

Table~\ref{tab:d2_directions} confirms that the directional forecasts
are matched in quality. Within each transfer size, all four retain the
top-one accuracy of the true posterior (0.635) and have the same
$\ell_1$ error, 0.018 for the standard transfer and 0.058 for the
larger one. They also leave the joint policy's inspections almost
unchanged, within 3.2 garments per season of those under the true
posterior. Any difference in outcomes therefore comes from the
direction of the error alone.

\begin{table}[htbp]
\centering
\footnotesize
\setlength{\tabcolsep}{5pt}
\renewcommand{\arraystretch}{1.1}
\caption{Matched Directional Forecast Errors: Forecast Quality and Inspections. Forecast $i\!\leftarrow\!j$ moves probability $u_x$ from grade $j$ to grade $i$ for every record $x$. The $\ell_1$ error is the mean of $2u_x$ over records ($\epsilon_{\mathrm{post}}=\epsilon_{\mathrm{cal}}$ in every row). Inspections are per season under the joint policy. All cells use $\eta=0.5$ and $c^{\mathrm{ins}}=2$.}
\label{tab:d2_directions}
\begin{tabular*}{\linewidth}{@{\extracolsep{\fill}}l l cc ccc@{}}
\toprule
 & & & & \multicolumn{3}{c}{Joint-policy inspections per season}\\
\cmidrule(l){5-7}
Transfer & Forecast & Top-one accuracy & $\ell_1$ error & $\chi=0.5$ & $\chi=1$ & $\chi=2$\\
\midrule
None & True posterior & 0.635 & 0 & 30.8 & 46.1 & 45.7\\
\addlinespace[3pt]
Standard & $1\!\leftarrow\!2$ (better) & 0.635 & 0.018 & 30.6 & 46.3 & 46.0\\
 & $2\!\leftarrow\!1$ (worse)  & 0.635 & 0.018 & 30.9 & 45.9 & 45.4\\
 & $3\!\leftarrow\!4$ (better) & 0.635 & 0.018 & 30.1 & 45.7 & 45.3\\
 & $4\!\leftarrow\!3$ (worse)  & 0.635 & 0.018 & 31.4 & 46.5 & 46.0\\
\addlinespace[3pt]
Larger & $1\!\leftarrow\!2$ (better) & 0.635 & 0.058 & 30.2 & 46.7 & 46.3\\
 & $2\!\leftarrow\!1$ (worse)  & 0.635 & 0.058 & 31.1 & 45.5 & 45.0\\
 & $3\!\leftarrow\!4$ (better) & 0.635 & 0.058 & 27.6 & 44.1 & 44.1\\
 & $4\!\leftarrow\!3$ (worse)  & 0.635 & 0.058 & 33.4 & 47.5 & 47.2\\
\bottomrule
\end{tabular*}
\end{table}

\paragraph{Effect of error direction on policy performance.}

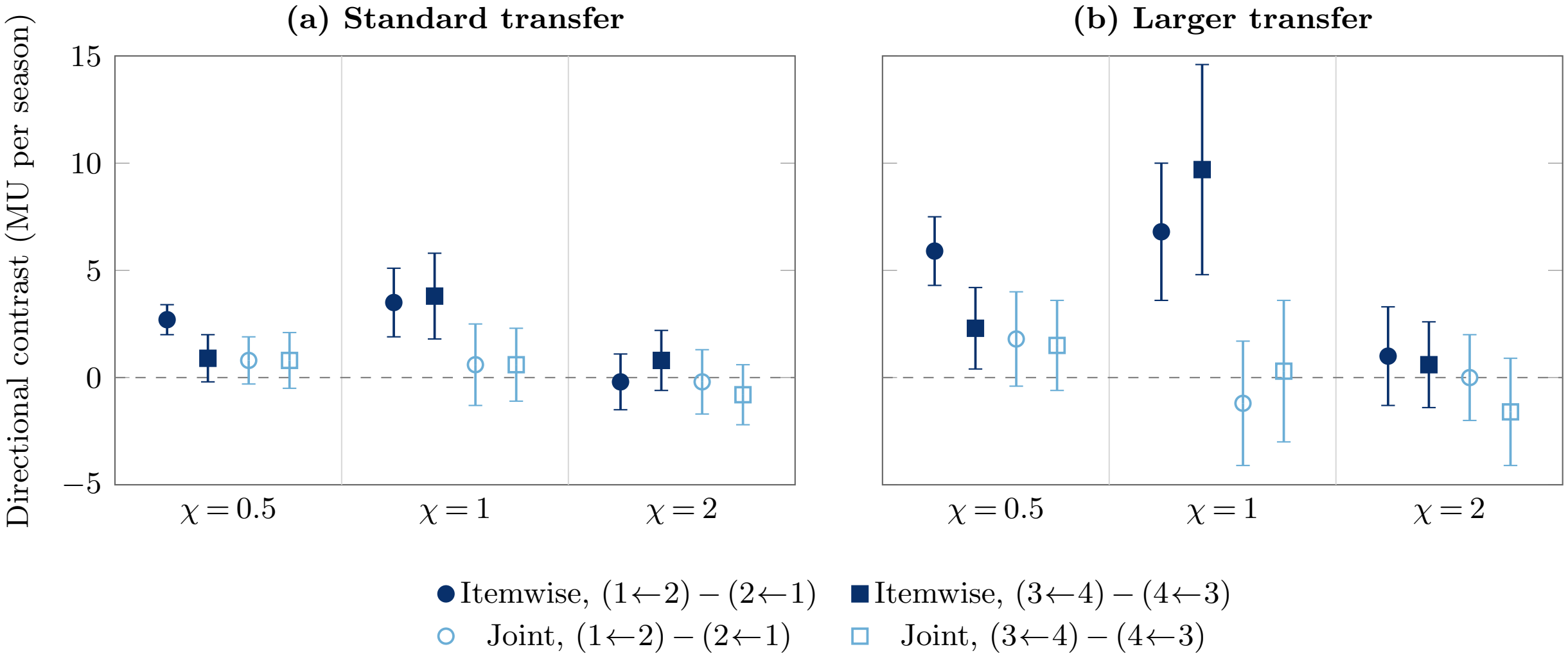
\begin{figure}[htbp]
\centering
\definecolor{bDark}{RGB}{8,48,107}
\definecolor{bMid}{RGB}{33,113,181}
\definecolor{bLight}{RGB}{107,174,214}
\definecolor{bPale}{RGB}{198,219,239}
\pgfplotsset{
  dc/.style={only marks, mark size=2.2pt, line width=0.7pt,
    error bars/y dir=both, error bars/y explicit,
    error bars/error bar style={line width=0.7pt},
    error bars/error mark options={rotate=90, mark size=2pt}},
  item12/.style={dc, bDark, mark=*, mark options={fill=bDark}},
  item34/.style={dc, bDark, mark=square*, mark options={fill=bDark}},
  joint12/.style={dc, bLight, mark=o, mark options={fill=white, draw=bLight}},
  joint34/.style={dc, bLight, mark=square, mark options={fill=white, draw=bLight}},
}
\begin{tikzpicture}
\begin{groupplot}[
  group style={group size=2 by 1, horizontal sep=0.9cm, y descriptions at=edge left},
  width=0.52\linewidth, height=6cm,
  xmin=0.5, xmax=3.5, ymin=-5, ymax=15,
  xtick={1,2,3}, xticklabels={$\chi=0.5$,$\chi=1$,$\chi=2$},
  xtick style={draw=none},
  ytick={-5,0,5,10,15},
  ylabel={Directional contrast (MU per season)},
  tick label style={font=\footnotesize}, label style={font=\footnotesize},
  title style={font=\footnotesize\bfseries, yshift=-4pt},
  axis line style={black!60},
  extra x ticks={1.5,2.5}, extra x tick labels={},
  extra x tick style={grid=major, major grid style={black!15}, tick style={draw=none}},
  legend columns=2, legend style={font=\footnotesize, draw=none, /tikz/every even column/.append style={column sep=8pt}},
]
\nextgroupplot[title={(a) Standard transfer},
  legend to name=dclegend]
\draw[black!50, dashed] (axis cs:0.5,0) -- (axis cs:3.5,0);
\addplot[item12] coordinates {(0.73,2.7)+-(0,0.7) (1.73,3.5)+-(0,1.6) (2.73,-0.2)+-(0,1.3)};
\addlegendentry{Itemwise, $(1\!\leftarrow\!2)-(2\!\leftarrow\!1)$}
\addplot[item34] coordinates {(0.91,0.9)+-(0,1.1) (1.91,3.8)+-(0,2.0) (2.91,0.8)+-(0,1.4)};
\addlegendentry{Itemwise, $(3\!\leftarrow\!4)-(4\!\leftarrow\!3)$}
\addplot[joint12] coordinates {(1.09,0.8)+-(0,1.1) (2.09,0.6)+-(0,1.9) (3.09,-0.2)+-(0,1.5)};
\addlegendentry{Joint, $(1\!\leftarrow\!2)-(2\!\leftarrow\!1)$}
\addplot[joint34] coordinates {(1.27,0.8)+-(0,1.3) (2.27,0.6)+-(0,1.7) (3.27,-0.8)+-(0,1.4)};
\addlegendentry{Joint, $(3\!\leftarrow\!4)-(4\!\leftarrow\!3)$}
\nextgroupplot[title={(b) Larger transfer}]
\draw[black!50, dashed] (axis cs:0.5,0) -- (axis cs:3.5,0);
\addplot[item12]  coordinates {(0.73,5.9)+-(0,1.6) (1.73,6.8)+-(0,3.2) (2.73,1.0)+-(0,2.3)};
\addplot[item34]  coordinates {(0.91,2.3)+-(0,1.9) (1.91,9.7)+-(0,4.9) (2.91,0.6)+-(0,2.0)};
\addplot[joint12] coordinates {(1.09,1.8)+-(0,2.2) (2.09,-1.2)+-(0,2.9) (3.09,0.0)+-(0,2.0)};
\addplot[joint34] coordinates {(1.27,1.5)+-(0,2.1) (2.27,0.3)+-(0,3.3) (3.27,-1.6)+-(0,2.5)};
\end{groupplot}
\node[anchor=north] at ($(group c1r1.south)!0.5!(group c2r1.south)+(0,-0.7cm)$) {\pgfplotslegendfromname{dclegend}};
\end{tikzpicture}
\caption{Directional Forecast-Error Contrasts. Each marker is the loss in seasonal net recovery (relative to the true posterior) under the better-grade forecast minus the loss under the matched worse-grade forecast, $(1\!\leftarrow\!2)-(2\!\leftarrow\!1)$ or $(3\!\leftarrow\!4)-(4\!\leftarrow\!3)$; bars are 95\% confidence intervals. A value of zero means the policy is indifferent to the direction of a forecast error of fixed size; positive values mean errors that overstate grade quality are costlier. Filled dark-blue markers: Itemwise policy; open light-blue markers: Joint policy. Forecasts are as defined in Table~\ref{tab:d2_directions}; $\eta=0.5$, $c^{\mathrm{ins}}=2$.}
\label{fig:d2_directions}
\end{figure}

Figure~\ref{fig:d2_directions} reports the paired contrasts
$(1\!\leftarrow\!2)-(2\!\leftarrow\!1)$ and
$(3\!\leftarrow\!4)-(4\!\leftarrow\!3)$, the net recovery under the
optimistic error minus that under the pessimistic error, for the
itemwise and joint policies.

\begin{finding}[Direction matters only without coordination.]
\label{find:direction}
\normalfont
Despite their matched accuracy and error size, optimistic and
pessimistic forecasts lead to different outcomes for the itemwise
policy when capacity binds. At $\chi\le1$, an optimistic error costs
the itemwise policy 2.3--9.7~MU per season more than the opposite
pessimistic error in seven of the eight contrasts. The gap grows with
the transfer size and vanishes at $\chi=2$. In contrast, none of the
joint policy's contrasts differs significantly from zero in any cell.
In the tested settings, coordinating inspection with
capacity-constrained disposition therefore protects against
systematically optimistic forecasts, not only against noisy ones.
\end{finding}

\FloatBarrier
\subsection{\texorpdfstring{\textsc{Solution Quality and Computation}
(Section~\ref{sec:cs_quality})}{Solution Quality and Computation}}
\label{sec:ec_quality}
We assess Algorithm~\ref{alg:saa_search} in three steps: against the exact optimum on small batches, against the upper bound~\eqref{eq:sa_upper_bound} on normal-size batches, and under different search settings. We then use exact planning to check the forecast results of Observation~\ref{find:forecast}.

\begin{finding}[The joint policy is near-optimal where capacity binds.]\label{find:quality}\normalfont
We first draw 900 small batches of 10 garments with at most three inspections, 50 in each of periods 1, 6, and 10 in six capacity environments, for which every inspection set can be valued exactly. Table~\ref{tab:a4_quality}, Panel~A, and Figure~\ref{fig:a4_quality} compare each policy with the exact optimum. When quotas bind, the joint policy loses only 0.6--1.0\% of the value of inspection and selects an optimal set in 71--88\% of the batches. The itemwise policy, by contrast, loses 92.8--239.8\%, often doing worse than no inspection, and almost never selects an optimal set. Under loose and nonbinding quotas, the joint policy's relative loss rises to 9.7\% and 9.4\%, but this is only about 0.3~MU per batch, because the value of inspection itself is small. When exact set values replace the scenario estimates, the search finds an optimal set in all 900 batches, so the remaining loss comes from sampling error rather than from the search. The greedy joint policy performs almost identically, within 0.1 percentage points of the joint policy in every environment.

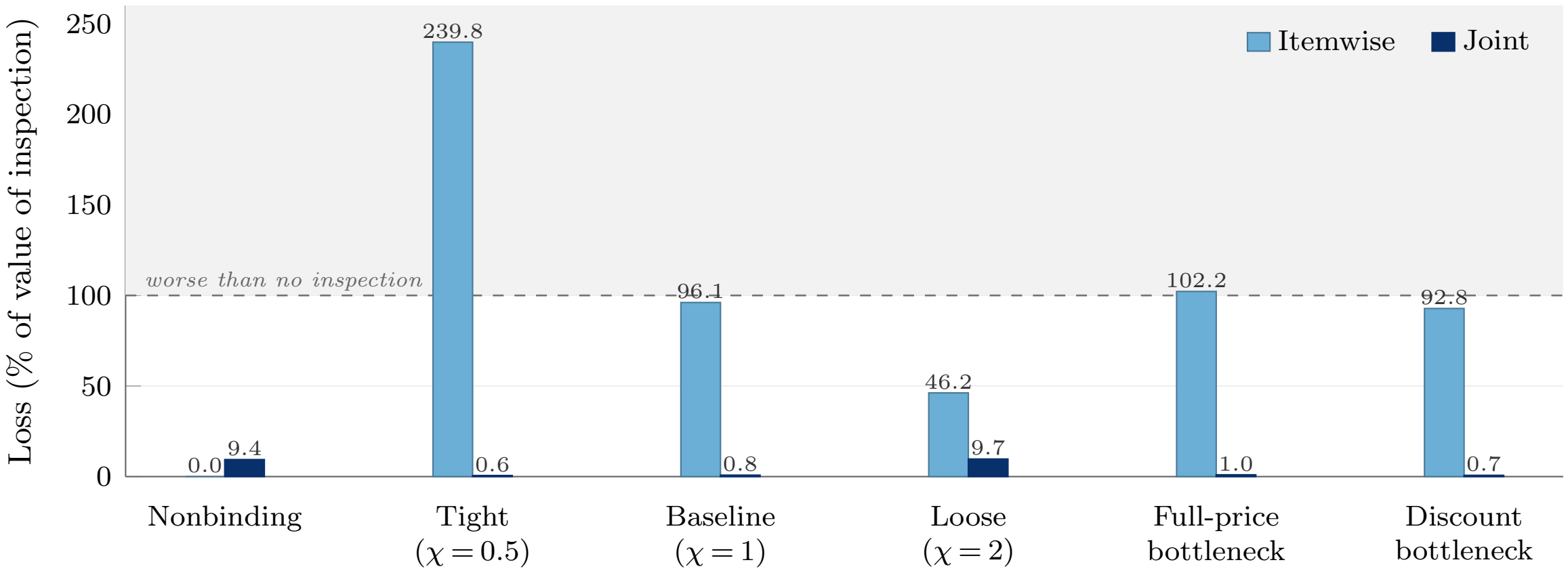
\begin{figure}[htbp]
\centering
\definecolor{cItem}{RGB}{107,174,214}
\definecolor{cJoint}{RGB}{8,48,107}
\begin{tikzpicture}
\begin{axis}[
  width=0.85\linewidth, height=4.6cm, scale only axis,
  ybar=0pt, bar width=11pt, enlarge x limits=0.08,
  ymin=0, ymax=260, ytick={0,50,100,150,200,250},
  ylabel={Loss (\% of value of inspection)},
  symbolic x coords={NB,Tight,Baseline,Loose,FP,DB},
  xtick=data,
  xticklabels={{Nonbinding},{Tight\\($\chi=0.5$)},{Baseline\\($\chi=1$)},{Loose\\($\chi=2$)},{Full-price\\bottleneck},{Discount\\bottleneck}},
  xticklabel style={align=center, font=\scriptsize},
  xtick style={draw=none},
  ymajorgrids, grid style={black!8, line width=0.3pt},
  nodes near coords, nodes near coords style={font=\tiny, text=black!80, anchor=south, inner sep=1pt,
    /pgf/number format/fixed, /pgf/number format/fixed zerofill, /pgf/number format/precision=1},
  clip=false,
  tick label style={font=\scriptsize}, label style={font=\footnotesize},
  legend style={font=\scriptsize, draw=none, fill=none, at={(0.99,0.98)}, anchor=north east},
  legend columns=2, /tikz/every even column/.append style={column sep=8pt},
  legend image code/.code={\draw[#1] (0cm,-0.08cm) rectangle (0.22cm,0.1cm);},
  axis line style={black!60}, axis x line*=bottom, axis y line*=left,
  set layers,
  execute at begin axis={
    \begin{pgfonlayer}{axis background}
    \fill[black!5] (rel axis cs:0,0.3846) rectangle (rel axis cs:1,1);
    \end{pgfonlayer}},
]
\draw[black!55, dashed, line width=0.5pt] (rel axis cs:0,0.3846) -- (rel axis cs:1,0.3846)
  node[pos=0.01, above right, font=\tiny\itshape, text=black!60, inner sep=1pt] {worse than no inspection};
\addplot[fill=cItem, draw=cItem!70!black, line width=0.4pt] coordinates {(NB,0.0) (Tight,239.8) (Baseline,96.1) (Loose,46.2) (FP,102.2) (DB,92.8)};
\addplot[fill=cJoint, draw=cJoint, line width=0.4pt] coordinates {(NB,9.4) (Tight,0.6) (Baseline,0.8) (Loose,9.7) (FP,1.0) (DB,0.7)};
\legend{Itemwise, Joint}
\end{axis}
\end{tikzpicture}
\caption{Loss Relative to the Exact Optimum on Small Batches. Each bar shows the share of the value of inspection (the optimal gain over no inspection) that a policy fails to capture, on the small batches of Table~\ref{tab:a4_quality}, Panel~A. A loss of 0\% means the policy is optimal; the shaded area above 100\% (dashed line) means it does worse than no inspection. The greedy joint policy, not shown, is within 0.1 percentage points of the joint policy in every environment.}
\label{fig:a4_quality}
\end{figure}

The same conclusion holds for batches of normal size, where the optimum cannot be computed. On 120 test batches, the first 10 test seasons in periods 1, 6, and 10 of the four environments of Table~\ref{tab:c1_policies}, the gap between the upper bound $U$ and the joint policy's estimated value $\overline W$ is 7.9--12.9~MU per batch under binding quotas, at most 2.5\% of $U$ (Table~\ref{tab:a4_quality}, Panel~B). This gap bounds how much better any inspection set could do. The certificate based on the empirical-Bernstein inequality is about three times tighter than the one based on Hoeffding's inequality.

\begin{table}[htbp]
\centering
\footnotesize
\setlength{\tabcolsep}{3pt}
\renewcommand{\arraystretch}{1.12}
\caption{Solution Quality of the Joint Policy. Panel~A: exact comparison on small batches of 10 garments with at most 3 inspections (50 batches in each of periods 1, 6, and 10). Value of inspection is the optimal gain over no inspection; loss is the share of this value a policy fails to capture (0\% is optimal, above 100\% is worse than no inspection); optimal set is the share of batches in which the policy selects an optimal inspection set. Panel~B: normal-size batches (first 10 test seasons, periods 1, 6, and 10). $U$ is the upper bound~\eqref{eq:sa_upper_bound}, $\overline W$ is the joint policy's estimated value on 2000 new outcomes, and the certificate gaps bound the joint policy's optimization loss using Hoeffding's inequality~\eqref{eq:sa_lower_confidence_bound} and the empirical-Bernstein inequality of \citet{maurer2009empirical}, both at $\alpha=0.05$. Quotas are the per-period slots for full-price resale, discounted resale, and donation. Bold marks the joint policy.}
\label{tab:a4_quality}
\begin{tabular*}{\linewidth}{@{\extracolsep{\fill}}l c c cc ccc@{}}
\toprule
\multicolumn{8}{@{}l}{\textbf{A.} Exact comparison on small batches}\\[2pt]
 & & Value of & \multicolumn{2}{c}{Loss (\% of value)} & \multicolumn{3}{c}{Optimal set selected (\% of batches)}\\
\cmidrule(lr){4-5}\cmidrule(l){6-8}
Environment & Quotas & inspection (MU) & Itemwise & Joint & Itemwise & Joint & Greedy joint\\
\midrule
\multicolumn{8}{@{}l}{\textit{Binding quotas}}\\
\quad Tight ($\chi=0.5$)    & $(1,1,1)$ & 1.92 & 239.8 & \textbf{0.6} & 4 & \textbf{88} & 87\\
\quad Baseline ($\chi=1$)   & $(2,3,2)$ & 6.25 & 96.1  & \textbf{0.8} & 1 & \textbf{71} & 72\\
\quad Full-price bottleneck & $(1,4,2)$ & 4.86 & 102.2 & \textbf{1.0} & 1 & \textbf{75} & 75\\
\quad Discount bottleneck   & $(3,2,2)$ & 7.56 & 92.8  & \textbf{0.7} & 0 & \textbf{74} & 75\\
\addlinespace[2pt]
\multicolumn{8}{@{}l}{\textit{Slack quotas}}\\
\quad Loose ($\chi=2$)      & $(4,7,5)$ & 2.77 & 46.2  & \textbf{9.7} & 21  & \textbf{42} & 42\\
\quad Nonbinding            & \textit{none} & 3.33 & 0.0 & \textbf{9.4} & 100 & \textbf{55} & 55\\
\midrule
\addlinespace[4pt]
\multicolumn{8}{@{}l}{\textbf{B.} Upper bound and certificate on normal-size batches (MU per batch)}\\[2pt]
 & & \multicolumn{4}{c}{Joint policy versus upper bound} & \multicolumn{2}{c}{Certificate gap}\\
\cmidrule(lr){3-6}\cmidrule(l){7-8}
Environment & Quotas & $U$ & $\overline W$ & $U-\overline W$ & \% of $U$ & Hoeffding & Bernstein\\
\midrule
\multicolumn{8}{@{}l}{\textit{Binding quotas}}\\
\quad Baseline              & $(4,7,5)$ & 492.7 & 481.9 & 10.8 & 2.2 & 46.2 & 17.1\\
\quad Full-price bottleneck & $(2,9,5)$ & 475.0 & 467.1 & 7.9  & 1.7 & 43.3 & 14.1\\
\quad Discount bottleneck   & $(6,5,5)$ & 508.2 & 495.3 & 12.9 & 2.5 & 48.3 & 19.2\\
\addlinespace[2pt]
\multicolumn{8}{@{}l}{\textit{Slack quotas}}\\
\quad Nonbinding            & \textit{none} & 686.2 & 685.6 & 0.5 & 0.1 & 36.0 & 8.1\\
\bottomrule
\end{tabular*}
\end{table}

Finally, the results do not depend on the search settings. Figure~\ref{fig:a4_search} varies the number of scenarios $S$ and the limit on the number of evaluated sets on the same normal-size batches. Raising the limit from 400 to 800 sets changes no selected set, and doubling $S$ from 512 to 1024 improves the value by only $0.16\pm0.10$~MU per batch while raising runtime from 1.40 to 2.04~s. The chosen setting is therefore sufficient.
\end{finding}

\begin{figure}[htbp]
\centering
\definecolor{s32}{RGB}{158,202,225}
\definecolor{s128}{RGB}{66,146,198}
\definecolor{s512}{RGB}{8,81,156}
\definecolor{s1024}{RGB}{8,48,107}
\begin{tikzpicture}
\begin{groupplot}[
  group style={group size=2 by 1, horizontal sep=1.6cm},
  width=0.48\linewidth, height=4.4cm,
  xmode=log, log basis x=2, xmin=40, xmax=1000,
  xtick={50,200,400,800}, xticklabels={50,200,400,800},
  xlabel={Candidate sets evaluated},
  tick label style={font=\scriptsize}, label style={font=\footnotesize},
  title style={font=\footnotesize},
  axis line style={black!60}, axis x line*=bottom, axis y line*=left,
  ymajorgrids, grid style={black!8, line width=0.3pt},
  every axis plot/.append style={line width=0.9pt, mark size=1.7pt},
]
\nextgroupplot[
  title={(a) Value of the joint policy},
  ylabel={Value relative to\\chosen setting (MU per batch)}, ylabel style={align=center},
  ymin=-5, ymax=1, ytick={-4,-2,0},
  every axis plot/.append style={error bars/y dir=both, error bars/y explicit,
    error bars/error bar style={line width=0.5pt}},
  legend to name=searchleg, legend columns=4,
  legend style={font=\footnotesize, draw=none, /tikz/every even column/.append style={column sep=10pt}},
]
\draw[black!50, dashed, line width=0.5pt] (axis cs:40,0) -- (axis cs:1000,0);
\addplot[s32, mark=triangle*] coordinates {(50,-3.94)+-(0,0.60) (200,-1.64)+-(0,0.41) (400,-1.64)+-(0,0.41) (800,-1.64)+-(0,0.41)};
\addlegendentry{$S=32$}
\addplot[s128, mark=diamond*] coordinates {(50,-3.11)+-(0,0.58) (200,-0.70)+-(0,0.23) (400,-0.70)+-(0,0.23) (800,-0.70)+-(0,0.23)};
\addlegendentry{$S=128$}
\addplot[s512, mark=*, line width=1.4pt] coordinates {(50,-2.58)+-(0,0.54) (200,0)+-(0,0) (400,0)+-(0,0) (800,0)+-(0,0)};
\addlegendentry{$S=512$ (chosen)}
\addplot[s1024, dashed, mark=o, mark options={solid, fill=white}] coordinates {(50,-2.53)+-(0,0.55) (200,0.16)+-(0,0.10) (400,0.16)+-(0,0.10) (800,0.16)+-(0,0.10)};
\addlegendentry{$S=1024$}
\node[draw, circle, minimum size=9pt, inner sep=0pt, black!70] at (axis cs:400,0) {};
\nextgroupplot[
  title={(b) Runtime of the joint policy},
  ylabel={Runtime (s per batch)},
  ymin=0, ymax=2.5, ytick={0,1,2},
]
\addplot[s32, mark=triangle*] coordinates {(50,0.02) (200,0.13) (400,0.22) (800,0.25)};
\addplot[s128, mark=diamond*] coordinates {(50,0.03) (200,0.37) (400,0.60) (800,0.66)};
\addplot[s512, mark=*, line width=1.4pt] coordinates {(50,0.05) (200,0.86) (400,1.40) (800,1.48)};
\addplot[s1024, dashed, mark=o, mark options={solid, fill=white}] coordinates {(50,0.06) (200,1.26) (400,2.04) (800,2.14)};
\node[draw, circle, minimum size=9pt, inner sep=0pt, black!70] at (axis cs:400,1.40) {};
\end{groupplot}
\node[anchor=south] at ([yshift=6mm]$(group c1r1.north)!0.5!(group c2r1.north)$) {\pgfplotslegendfromname{searchleg}};
\end{tikzpicture}
\caption{Sensitivity of the Joint Policy to Its Search Settings. Lines show the number of scenarios $S$; the horizontal axis is the maximum number of candidate inspection sets evaluated per batch. Panel~(a) shows the joint policy's value relative to the chosen setting ($S=512$, 400 sets; circled), evaluated on a common pool of outcomes, with 95\% confidence intervals; panel~(b) shows the runtime. Beyond 200 sets, the value no longer changes, and raising $S$ from 512 to 1024 adds only 0.16~MU per batch while increasing runtime by about 45\%. All results are on the normal-size batches of Table~\ref{tab:a4_quality}, Panel~B.}
\label{fig:a4_search}
\end{figure}

\begin{finding}[Forecast results hold without sampling or search error.]\label{find:quality_forecast}\normalfont
Observation~\ref{find:forecast} found that inspection substitutes for the missing condition signal, mainly when capacity binds. To confirm that this is not caused by sampling or search error, we plan exactly with the reason-only forecast of Table~\ref{tab:d1_forecasts} on small batches in four capacity environments, 30 batches in each of periods 1, 6, and 10, and evaluate the resulting policy exactly under the true posterior. Table~\ref{tab:a4_forecasts} confirms the pattern. The exact loss increases with $\eta$ in every environment, with and without inspection. Under tight and baseline capacity, exact inspection reduces the loss in all 20 cells with $\eta>0$; at $\eta=1$, it lowers the loss from $12.03\pm2.67$ to $6.70\pm0.85$~MU per batch under tight capacity and from $18.61\pm3.67$ to $11.80\pm2.04$~MU under baseline capacity. Under loose and nonbinding capacity, the losses with and without inspection are close for $\eta\le0.5$, and inspection reduces the loss only when the signal is strong, for example from $11.03\pm1.99$ to $9.76\pm1.49$~MU under loose capacity at $\eta=1$.
\end{finding}

\begin{table}[htbp]
\centering
\footnotesize
\setlength{\tabcolsep}{2pt}
\renewcommand{\arraystretch}{1.1}
\caption{Exact Losses of the Reason-Only Forecast on Small Batches (MU per batch). Batches of 10 garments with at most 3 inspections (30 batches in each of periods 1, 6, and 10) in the Tight ($\chi=0.5$), Baseline ($\chi=1$), Loose ($\chi=2$), and Nonbinding capacity environments of Table~\ref{tab:a4_quality}. The loss is the exact optimum under the true posterior minus the exact expected value, under the true posterior, of the policy that plans exactly with the reason-only forecast of Table~\ref{tab:d1_forecasts}; it therefore contains no sampling or search error. Entries are means $\pm$ 95\% half-widths. At $\eta=0$ the reason-only forecast coincides with the true posterior, so the loss is zero.}
\label{tab:a4_forecasts}
\begin{tabular*}{\linewidth}{@{\extracolsep{\fill}}c cccc cccc@{}}
\toprule
 & \multicolumn{4}{c}{No inspection} & \multicolumn{4}{c}{Exact inspection}\\
\cmidrule(lr){2-5}\cmidrule(l){6-9}
$\eta$ & Tight & Baseline & Loose & Nonbinding & Tight & Baseline & Loose & Nonbinding\\
\midrule
0 & 0.00\,$\pm$\,0.00 & 0.00\,$\pm$\,0.00 & 0.00\,$\pm$\,0.00 & 0.00\,$\pm$\,0.00 & 0.00\,$\pm$\,0.00 & 0.00\,$\pm$\,0.00 & 0.00\,$\pm$\,0.00 & 0.00\,$\pm$\,0.00\\
0.1 & 1.23\,$\pm$\,0.30 & 0.96\,$\pm$\,0.23 & 0.26\,$\pm$\,0.11 & 0.10\,$\pm$\,0.06 & 0.33\,$\pm$\,0.06 & 0.62\,$\pm$\,0.12 & 0.37\,$\pm$\,0.09 & 0.12\,$\pm$\,0.05\\
0.2 & 2.35\,$\pm$\,0.51 & 1.88\,$\pm$\,0.42 & 0.57\,$\pm$\,0.21 & 0.31\,$\pm$\,0.17 & 0.78\,$\pm$\,0.13 & 1.29\,$\pm$\,0.22 & 0.79\,$\pm$\,0.18 & 0.30\,$\pm$\,0.10\\
0.3 & 3.71\,$\pm$\,0.71 & 2.99\,$\pm$\,0.59 & 1.02\,$\pm$\,0.33 & 0.64\,$\pm$\,0.31 & 1.19\,$\pm$\,0.18 & 2.08\,$\pm$\,0.32 & 1.35\,$\pm$\,0.26 & 0.58\,$\pm$\,0.17\\
0.4 & 4.91\,$\pm$\,0.94 & 4.44\,$\pm$\,0.83 & 1.66\,$\pm$\,0.51 & 0.88\,$\pm$\,0.43 & 1.78\,$\pm$\,0.25 & 3.05\,$\pm$\,0.46 & 2.01\,$\pm$\,0.37 & 0.86\,$\pm$\,0.21\\
0.5 & 6.32\,$\pm$\,1.15 & 6.05\,$\pm$\,1.11 & 2.57\,$\pm$\,0.71 & 1.45\,$\pm$\,0.56 & 2.48\,$\pm$\,0.35 & 4.21\,$\pm$\,0.62 & 2.74\,$\pm$\,0.48 & 1.23\,$\pm$\,0.28\\
0.6 & 7.50\,$\pm$\,1.46 & 7.63\,$\pm$\,1.37 & 3.51\,$\pm$\,0.88 & 2.32\,$\pm$\,0.63 & 3.16\,$\pm$\,0.39 & 5.31\,$\pm$\,0.79 & 3.46\,$\pm$\,0.60 & 1.63\,$\pm$\,0.34\\
0.7 & 9.09\,$\pm$\,1.74 & 9.88\,$\pm$\,1.70 & 4.89\,$\pm$\,1.09 & 3.28\,$\pm$\,0.74 & 4.06\,$\pm$\,0.46 & 6.66\,$\pm$\,0.96 & 4.49\,$\pm$\,0.73 & 2.35\,$\pm$\,0.47\\
0.8 & 10.13\,$\pm$\,2.04 & 12.50\,$\pm$\,2.11 & 6.36\,$\pm$\,1.31 & 4.57\,$\pm$\,0.90 & 5.10\,$\pm$\,0.61 & 8.41\,$\pm$\,1.18 & 5.98\,$\pm$\,0.87 & 3.47\,$\pm$\,0.65\\
0.9 & 11.73\,$\pm$\,2.46 & 15.76\,$\pm$\,2.82 & 8.43\,$\pm$\,1.48 & 6.54\,$\pm$\,1.25 & 5.95\,$\pm$\,0.79 & 9.88\,$\pm$\,1.68 & 7.33\,$\pm$\,1.03 & 5.17\,$\pm$\,0.92\\
1 & 12.03\,$\pm$\,2.67 & 18.61\,$\pm$\,3.67 & 11.03\,$\pm$\,1.99 & 10.27\,$\pm$\,1.89 & 6.70\,$\pm$\,0.85 & 11.80\,$\pm$\,2.04 & 9.76\,$\pm$\,1.49 & 8.08\,$\pm$\,1.38\\
\bottomrule
\end{tabular*}
\end{table}

\end{document}